\documentclass[11pt,a4paper]{article}
\usepackage[T1]{fontenc}
\usepackage[utf8]{inputenc}
\usepackage{lmodern}
\usepackage[hmargin=27mm,vmargin=26mm]{geometry}
\usepackage{amsmath,amssymb,amsthm,mathtools,microtype}
\usepackage{needspace,etoolbox}
\usepackage[hidelinks,bookmarksnumbered]{hyperref}
\usepackage[nameinlink,noabbrev]{cleveref}
\theoremstyle{plain}
\newtheorem{theorem}{Theorem}[section]
\newtheorem{proposition}[theorem]{Proposition}
\newtheorem{lemma}[theorem]{Lemma}
\newtheorem{corollary}[theorem]{Corollary}
\theoremstyle{definition}
\newtheorem{definition}[theorem]{Definition}
\newtheorem{example}[theorem]{Example}
\theoremstyle{remark}
\newtheorem{remark}[theorem]{Remark}
\newcommand{\keepthmhead}[1]{\BeforeBeginEnvironment{#1}{\Needspace{3\baselineskip}}}
\forcsvlist{\keepthmhead}{theorem,proposition,lemma,corollary,definition,example,remark}
\crefname{theorem}{Theorem}{Theorems}
\crefname{proposition}{Proposition}{Propositions}
\crefname{lemma}{Lemma}{Lemmas}
\crefname{corollary}{Corollary}{Corollaries}
\crefname{definition}{Definition}{Definitions}
\crefname{example}{Example}{Examples}
\crefname{remark}{Remark}{Remarks}
\crefname{section}{Section}{Sections}
\crefname{subsection}{Subsection}{Subsections}
\newcommand{\Z}{\mathcal Z}
\newcommand{\rk}{\operatorname{rk}}
\newcommand{\cl}{\operatorname{cl}}
\newcommand{\cyc}{\operatorname{cyc}}
\newcommand{\Col}{\operatorname{Col}}
\newcommand{\lowpart}[2]{\left[#1\right]_{<#2}}
\DeclareMathOperator{\Tr}{Tr}
\numberwithin{equation}{section}
\allowdisplaybreaks[2]
\hypersetup{pdftitle={A bivariate refinement of Speyer's g-polynomial of a matroid},
 pdfauthor={Matthew H. Y. Xie; Ying Zhang; Michael X. X. Zhong},
 pdfsubject={Bivariate refinement of Speyer's g-polynomial, truncations, Chow rings, and Lorentzian polynomials},
 pdfkeywords={Speyer's g-polynomial, cyclic flat, valuation, Lorentzian polynomial, Ward number}}
\title{A bivariate refinement of Speyer's $g$-polynomial of a matroid}
\author{Matthew H.\ Y. Xie, Ying Zhang, and Michael X.\ X. Zhong\\[.5em]
  \small School of Mathematical Sciences\\
  \small Tianjin University of Technology, Tianjin 300384, China\\[.3em]
  \footnotesize\href{mailto:xie@email.tjut.edu.cn}{\texttt{xie@email.tjut.edu.cn}} (M.\ H.\ Y. Xie)\\
  \footnotesize\href{mailto:zying@stud.tjut.edu.cn}{\texttt{zying@stud.tjut.edu.cn}} (Y. Zhang)\\
  \footnotesize\href{mailto:zhong.m@tjut.edu.cn}{\texttt{zhong.m@tjut.edu.cn}} (M.\ X.\ X. Zhong)}
\date{}
\makeatletter
\renewcommand{\@maketitle}{%
  \begin{center}
  {\LARGE\@title\par}%
  \ifx\@author\@empty\else
    \vspace{1em}{\large\begin{tabular}[t]{c}\@author\end{tabular}\par}%
  \fi
  \ifx\@date\@empty\else\vspace{.5em}\@date\par\fi
  \end{center}\vspace{.5em}}
\makeatother
\begin{document}
\maketitle
\begin{abstract}
We introduce a bivariate polynomial $P_M(q,u)\in\mathbb Z_{\ge0}[q,u]$
for every finite matroid $M$.
When $M$ is loopless, $P_M(q,0)$ equals the $h$-polynomial $h_M(q)$
of the broken circuit complex of $M$.
If $M$ is nonempty and has neither loops nor coloops, then Speyer's
$g$-polynomial is given by
$g_M(t)=(-1)^{c(M)}(-t)^r P_M(-t^{-1},t)$,
where $r$ and $c(M)$ denote the rank and the number of connected
components of $M$, respectively.
For such a matroid $M$, let $M_k$ denote its rank-$k$ truncation.
We show that, for fixed $r$, the polynomial $P_M(q,u)$ and the
sequence of $g$-polynomials $g_{M_1}(t),\ldots,g_{M_r}(t)$
determine each other.

More generally, we associate a polynomial
$Q_{M,N}(q,u)\in\mathbb Z_{\ge0}[q,u]$ to each ordered pair of
matroids $(M,N)$ on a common ground set, with $Q_{M,M}(q,u)=P_M(q,u)$.
This extension leads to a deletion--contraction formula for $P_M(q,u)$.
When $N$ is nonempty and loopless, we interpret the coefficients of
$Q_{M,N}(q,u)$ as intersection numbers in the Chow ring of $N$.
We further show that the homogenization of $Q_{M,N}(q,u)$ in $q$
and $qu$ to degree $\rk(N)-1$ is Lorentzian after normalization.
As a consequence, for every nonempty loopless matroid $M$ of rank $r$,
the $g$-polynomials of its free extension and its truncations $M_k$
with $1\le k<r$ have nonnegative, log-concave coefficients with
no internal zeros.

Finally, we prove Panzer's conjecture on the recurrence for the
$g$-polynomials of the cycle matroids of complete graphs and
express their coefficients in terms of Ward numbers.
\end{abstract}

{\small\noindent\textbf{2020 Mathematics Subject Classification.} Primary 05B35, Secondary 05A15, 14C17, 52B40.\par}
\smallskip
{\small\noindent\textbf{Keywords.} Speyer's $g$-polynomial, cyclic flat, valuation, Lorentzian polynomial, Ward number.\par}

\section{Introduction}\label{sec:intro}

Speyer~\cite{Speyer2009} introduced the polynomial $g_M(t)$ in connection
with his $f$-vector conjecture for tropical linear spaces~\cite{Speyer2008}.
He proved that the coefficients of $g_M(t)$ are nonnegative when $M$ is
representable over $\mathbb C$~\cite[Proposition~3.3]{Speyer2009} and
conjectured in the arXiv version of the same paper that this nonnegativity
holds for all matroids. Fink and
Speyer~\cite{FinkSpeyer} extended the definition of $g_M(t)$ to arbitrary
matroids using equivariant $K$-theory of the Grassmannian. Speyer's
nonnegativity conjecture was proved for sparse paving matroids by Ferroni and
Schr\"oter~\cite{FerroniSchroeter}, for paving matroids by
Wang~\cite{WangPaving}, and for split matroids by Gao and
Xie~\cite{GaoXieSplit}. Berget and Fink~\cite[Theorem~E]{BergetFink} proved that
the invariant $\omega(M)=[t^{\rk(M)}]g_M(t)$ of Fink, Shaw, and
Speyer~\cite{FinkShawSpeyer} is nonnegative for all matroids, and Eur, Fink, and
Larson~\cite[Corollary~1.2]{EurFinkLarson} gave another proof of $\omega(M)\ge0$
for loopless matroids. In this paper, we introduce a bivariate polynomial
$P_M(q,u)\in\mathbb Z_{\ge0}[q,u]$ for every finite matroid $M$. The polynomial
$P_M(q,u)$ specializes to $g_M(t)$ up to sign and a power of $t$ whenever $M$
is nonempty and has neither loops nor coloops.

For a nonempty matroid $M$ on $E$ without loops or coloops, both $g_M(t)$ and
the $h$-polynomial $h_M(q)$ of the broken circuit complex can be expressed in
terms of tautological classes on the permutohedral variety $X_E$. Berget, Eur,
Spink, and Tseng~\cite[Theorem~10.12]{BEST} proved such a formula for $g_M(t)$,
while the corresponding formula for $h_M(q)=q^{\rk(M)}T_M(q^{-1},0)$ comes from
their expression for the Tutte polynomial $T_M(x,y)$~\cite[Theorem~A]{BEST}. We show that the coefficients of
$P_M(q,u)$ in $q$ and $qu$ are precisely the intersection numbers on $X_E$ from
which these two formulas arise. Since $g_M(t)$
is covaluative~\cite{FerroniSchroeter,FinkSpeyer}, Ferroni~\cite{Ferroni2023}
reduced the computation of $g_M(t)$ to Schubert matroids, and
Panzer~\cite{Panzer} derived a recursion for $g_M(t)$ on the lattice of cyclic
flats. For a loopless matroid $M$ of rank $r$, write $M_k=\Tr_k(M)$ for the rank-$k$
truncation of $M$ when $1\le k\le r$. When $M$ is nonempty and has neither
loops nor coloops, the linear coefficient $[t]g_M(t)$ is Crapo's beta
invariant $\beta(M)$~\cite{Crapo1967,FinkShawSpeyer}. The truncations
$M_1,\ldots,M_r$ also have neither loops nor coloops, and we have
\[
 [t]g_{M_k}(t)=\beta(M_k)=[q^{k-1}](1-q)^{k-r}h_M(q)\qquad(1\le k\le r).
\]
Because $(1-q)^{k-r}$ has constant term $1$ and $[q^r]h_M(q)=0$, the linear
coefficients of $g_{M_1}(t),\ldots,g_{M_r}(t)$ already determine $h_M(q)$.
To retain all coefficients of $g_{M_1}(t),\ldots,g_{M_r}(t)$ together with
$h_M(q)$, we set $P_M(q,u)=0$ if $M$ has a loop. When $M$ is loopless, we
define $P_M(q,u)$ by a recursion on the lattice of cyclic flats of $M$
modeled on Panzer's algorithm for
$g_M(t)$~\cite[Algorithm~2 and Proposition~3.24]{Panzer}.

\begin{theorem}\label[theorem]{thm:intro-recovery}
Let $M$ be a matroid of rank $r$ with $c(M)$ connected components, and write
$M_k=\Tr_k(M)$ for $1\le k\le r$.
\begin{enumerate}
\renewcommand{\labelenumi}{\textup{(\roman{enumi})}}
\item We have
\begin{equation}\label{eq:intro-tutte}
 P_M(q,0)=q^rT_M(q^{-1},0).
\end{equation}
When $M$ is loopless, $P_M(q,0)=h_M(q)$ and
$\deg_q P_M(q,u)=\deg h_M(q)=r-c(M)$.
\item If $M$ is nonempty and has neither loops nor coloops, then
\begin{equation}\label{eq:recovery}
 (-t)^rP_M(-t^{-1},t)=(-1)^{c(M)}g_M(t),
\end{equation}
and when $r$ is fixed, the polynomial $P_M(q,u)$ and the sequence
$(g_{M_k}(t))_{k=1}^r$ determine each other.
\end{enumerate}
\end{theorem}

By \eqref{eq:intro-tutte} and the deletion-contraction formula
$T_M(x,y)=T_{M\setminus e}(x,y)+T_{M/e}(x,y)$, we have
$P_M(q,0)=P_{M\setminus e}(q,0)+qP_{M/e}(q,0)$ whenever $e$ is neither a loop
nor a coloop of $M$. However, unlike $T_M(x,y)$ and
$h_M(q)$, the polynomial $g_M(t)$ cannot in general be recovered from
$g_{M\setminus e}(t)$ and $g_{M/e}(t)$, even for simple matroids of fixed rank
on the same ground set. When $M$ is a connected split matroid on at least four elements with
$M\setminus e$ and $M/e$ connected, Gao and Xie~\cite[Theorem~1.2]{GaoXieSplit}
expressed $g_M(t)-g_{M\setminus e}(t)-g_{M/e}(t)$ as $t\,g_K(t)$ for a
connected split matroid $K$ of rank $\rk(M)-1$. Likewise,
for any fixed $u\in\mathbb C\setminus\{0,-1\}$, the polynomial $P_M(q,u)$ is not
determined by $P_{M\setminus e}(q,u)$ and $P_{M/e}(q,u)$. In analogy with the
Kazhdan--Lusztig--Stanley polynomials of posets equipped with a weak rank
function~\cite{Brenti1999,Proudfoot2018,Stanley1992}, we study a recursion on
the intervals of a finite bounded poset. Here the poset is equipped with a
formal power series $w(q,u)$ and two functions $(x,y)\mapsto r_{xy}$ and
$(x,y)\mapsto\ell_{xy}$ on intervals $[x,y]$ with values in $\mathbb Z_{\ge0}$
such that $r_{xz}=r_{xy}+r_{yz}$ and $\ell_{xz}=\ell_{xy}+\ell_{yz}$ for
$x\le y\le z$. Our definition of $P_M(q,u)$ for a loopless matroid $M$ with
ground set $E$ extends to this recursion on the Boolean lattice on $E$ with
$r_{AB}=r_M(B)-r_M(A)$ and $\ell_{AB}=\ell_M(B)-\ell_M(A)$ for
$A\subseteq B\subseteq E$, where $\ell_M(A)=|A|-r_M(A)$. For any ordered pair
of matroids $(M,N)$ with ground set $E$, we take
$\ell_{AB}=\ell_M(B)-\ell_M(A)$ and $r_{AB}=r_N(B)-r_N(A)$ on the Boolean
lattice on $E$ to define a polynomial $Q_{M,N}(q,u)$. We have
$Q_{M,M}(q,u)=P_M(q,u)$. In particular,
$Q_{M\setminus e,M/e}(q,u)$ pairs the nullity of $M\setminus e$ with the rank
of $M/e$ on the Boolean lattice on $E\setminus\{e\}$ to account for
$P_M(q,u)-P_{M\setminus e}(q,u)-qP_{M/e}(q,u)$.

\begin{theorem}\label[theorem]{thm:intro-deletion}
Let $M$ and $N$ be matroids on a common ground set $E$.
\begin{enumerate}
\renewcommand{\labelenumi}{\textup{(\roman{enumi})}}
\item The polynomial $Q_{M,N}(q,u)$ lies in $\mathbb Z_{\ge0}[q,u]$.
\item If $e\in E$ is neither a loop nor a coloop of $M$, then
\begin{equation}\label{eq:deletion}
 P_M(q,u)=P_{M\setminus e}(q,u)+qP_{M/e}(q,u)+uqQ_{M\setminus e,M/e}(q,u).
\end{equation}
\end{enumerate}
\end{theorem}

We prove \cref{thm:intro-deletion} from a recurrence with
nonnegative coefficients relating $Q_{M,N}(q,u)$ to
$Q_{M\setminus e,N\setminus e}(q,u)$. At $N=M$, it follows that
$P_M(q,u)\in\mathbb Z_{\ge0}[q,u]$ for every matroid $M$.

Besides $Q_{M,M}(q,u)=P_M(q,u)$, we recover the Tutte polynomial
$T_M(x,y)$ when $N$ is the Boolean matroid $\mathcal B_E$ of rank $n$ on an
$n$-element set $E$. Every matroid $M$ of rank $r$ on $E$ satisfies
\[
 Q_{M,\mathcal B_E}(q,u)=q^r(1+uq)^{n-r}T_M\left(q^{-1},(1+uq)^{-1}\right).
\]
Thus $Q_{M,\mathcal B_E}(q,u)$ determines $T_M(x,y)$ once $n$ and $r$ are
fixed. Every
monomial $q^ju^b$ appearing in $Q_{M,N}(q,u)$ satisfies
$0\le b\le j<\rk(N)$ when $E$ is nonempty. We write
$I_{a,b}(M,N)=[q^{a+b}u^b]Q_{M,N}(q,u)$ and $I_{a,b}(M)=I_{a,b}(M,M)$ for
$a,b\ge0$. Columns $0$ and $n-r$ of $(I_{a,b}(M,\mathcal B_E))$ for
$0\le a\le r$ are the $h$-vectors of the independence and broken circuit
complexes of $M$ whenever $M$ is a loopless matroid of rank $r\ge1$. Huh~\cite[Theorem~3]{HuhH} proved that the $h$-vectors of both complexes are
log-concave for matroids representable over a field of characteristic zero, and
Ardila, Denham, and Huh~\cite[Theorem~1.4]{ADH} extended this result to
arbitrary matroids. On $X_E$ for a nonempty set $E$,
Berget, Eur, Spink, and Tseng~\cite[Theorem~B]{BEST} established a stronger
log-concavity property for a homogeneous polynomial that specializes to
$Q_{M,\mathcal B_E}(q,u)$. Their theorem implies that the entries of
$(I_{a,b}(M,\mathcal B_E))$ along each row, column, and diagonal of constant
$a+b$ are log-concave with no internal zeros. We extend this property from
$\mathcal B_E$ to any loopless matroid $N$ on $E$ via the theory of Lorentzian
polynomials of Br\"and\'en and Huh~\cite{BrandenHuh}. For a loopless matroid $N$
on a nonempty set $E$, let $\alpha\in A^1(N)$ be the hyperplane class in the
Chow ring $A(N)$, and let $\deg_N\colon A^{\rk(N)-1}(N)\to\mathbb R$ be the
degree map with $\deg_N(\alpha^{\rk(N)-1})=1$. The Chern classes
$c_a(\mathcal S_M^\vee)$ and $c_b(\mathcal V_M)$ of the tautological classes of
a matroid $M$ on $E$ are defined in the Chow ring $A(X_E)$~\cite{BEST}. We use
the same notation for their images under the natural quotient map
$A(X_E)\to A(N)$.

\begin{theorem}\label[theorem]{thm:pair-lorentzian}
Let $M$ and $N$ be matroids on a nonempty ground set $E$ with $N$ loopless,
and set $d=\rk(N)-1$.
\begin{enumerate}
\renewcommand{\labelenumi}{\textup{(\roman{enumi})}}
\item For all integers $a,b\ge0$ with $a+b\le d$, we have
\begin{equation}\label{eq:intersection}
 I_{a,b}(M,N)=\deg_N\!\bigl(\alpha^{d-a-b}
       c_a(\mathcal S_M^\vee)c_b(\mathcal V_M)\bigr).
\end{equation}
\item The homogeneous polynomial
\begin{equation}\label{eq:pair-normalized}
 \sum_{\substack{a,b\ge0\\a+b\le d}} I_{a,b}(M,N)
       \frac{x^{d-a-b}y^az^b}{(d-a-b)!\,a!\,b!}
\end{equation}
is Lorentzian. Consequently, the entries of $(I_{a,b}(M,N))$ along each
row, each column, and each diagonal of constant $a+b$ form a log-concave
sequence with no internal zeros.
\end{enumerate}
\end{theorem}

We prove
\eqref{eq:intersection} from the recurrence for $Q_{M,N}(q,u)$ under
deletion, and pair with the Bergman class of $N$ on $X_E$ to deduce
\cref{thm:pair-lorentzian}\textup{(ii)} from the theorems of Berget, Eur,
Spink, and Tseng~\cite[Theorems~C and~9.13]{BEST}. A sequence of polynomials
$(f_i(q))_{i\ge0}$ in $\mathbb R[q]$ is
\emph{$q$-log-concave}~\cite{Butler1990} if
$f_i(q)^2-f_{i-1}(q)f_{i+1}(q)\in\mathbb R_{\ge0}[q]$ for all $i\ge1$, and
\emph{strongly $q$-log-concave}~\cite{Sagan1992} if
$f_i(q)f_j(q)-f_{i-1}(q)f_{j+1}(q)\in\mathbb R_{\ge0}[q]$ for all
$1\le i\le j$. Under the hypotheses of \cref{thm:pair-lorentzian}, we further
show that the sequence $\bigl([q^i]Q_{M,N}(q,u)\bigr)_{i\ge0}$ is strongly
$u$-log-concave and that the sequence $\bigl([u^i]Q_{M,N}(q,u)\bigr)_{i\ge0}$
is strongly $q$-log-concave.

We substitute $(q,u)=(-t^{-1},t)$ into \eqref{eq:deletion} to obtain a
deletion-contraction formula for $g_M(t)$ whenever $M$ has neither loops nor
coloops. In particular, when $M$ has rank $r$ and $M$, $M\setminus e$, and
$M/e$ are all connected and have neither loops nor coloops, we obtain
\[
 g_M(t)=g_{M\setminus e}(t)+g_{M/e}(t)+(-t)^r Q_{M\setminus e,M/e}(-t^{-1},t).
\]
If $M$ is a nonempty matroid of rank $r$ without loops or coloops, then by
\eqref{eq:recovery} each coefficient $[t^j]g_M(t)$ for $1\le j\le r$ is an
alternating sum in row $r-j$ of $(I_{a,b}(M))$, namely
\[
 [t^j]g_M(t)=(-1)^{c(M)+j}\sum_{b=0}^{j-1}(-1)^b I_{r-j,b}(M).
\]
Because of the alternating signs in this sum, the nonnegativity of $I_{a,b}(M)$
does not directly imply that $[t^j]g_M(t)\ge0$. By contrast, we obtain nonnegativity and log-concavity for the truncations
$\Tr_k(M)$ of rank $1\le k<r$ and for the free extension $M+e$ of $M$.

\begin{theorem}\label[theorem]{thm:proper-truncations}
Let $M$ be a nonempty loopless matroid of rank $r$.
\begin{enumerate}
\renewcommand{\labelenumi}{\textup{(\roman{enumi})}}
\item For $1\le k<r$, the coefficients of $g_{\Tr_k(M)}(t)$ are nonnegative and
form a log-concave sequence with no internal zeros.
\item The coefficients of $g_{M+e}(t)$ for the free extension
$M+e=\Tr_r(M\oplus U_{1,1})$ of $M$ by a new element $e$ are nonnegative and
form a log-concave sequence with no internal zeros.
\end{enumerate}
\end{theorem}

We deduce \cref{thm:proper-truncations} from the identities
\[
 g_{\Tr_k(M)}(t)=tQ_{\Tr_{k+1}(M),\Tr_k(M)}(1,t)\quad(1\le k<r)
 \qquad\text{and}\qquad
 g_{M+e}(t)=tP_M(1,t).
\]
For $1\le k<r$, every proper flat $F$ of $M_k=\Tr_k(M)$ has rank $r_M(F)<k$, so
$M_k/F=\Tr_{k-r_M(F)}(M/F)$ is connected. Hence the nonnegativity of the coefficients of $g_{M_k}(t)$ also follows from a
theorem of Fink, Shaw, and Speyer~\cite[Theorem~1.5]{FinkShawSpeyer} combined
with the theorem of Berget and Fink~\cite[Theorem~E]{BergetFink}.

Finally, we apply $P_M(q,u)$ to the cycle matroids $M(K_n)$ of complete
graphs. The restriction of $M(K_n)$ to any proper flat is a direct sum of
cycle matroids of smaller complete graphs. On the partition lattice, we show
that
$P_{M(K_n)}(q,u)=P_{M(K_{n-1})}(q,u)+q(1+u)(n-2+u\partial_u)P_{M(K_{n-1})}(q,u)$
for $n\ge3$, with $P_{M(K_2)}(q,u)=1$. From this identity for
$P_{M(K_n)}(q,u)$, we prove the
recurrence for $g_n(t)=g_{M(K_n)}(t)$ conjectured by
Panzer~\cite[Conjecture~4.8]{Panzer}, namely
\[
 g_n(t)=\bigl(n-2+(n-3)t\bigr)g_{n-1}(t)+t(1+t)g'_{n-1}(t)
        +(1+t)(t-n+3)g_{n-2}(t)
\]
for $n\ge5$ with $g_3(t)=t$ and $g_4(t)=2t+2t^2+t^3$, and express all
coefficients of $g_n(t)$ in terms of Ward numbers~\cite{ElveyPriceSokal}.

The rest of the paper is organized as follows. In
\cref{sec:bivariate-posets}, we develop the recursion on intervals of a locally
finite poset, define $P_M(q,u)$ and $Q_{M,N}(q,u)$, and prove
\cref{thm:intro-recovery}.
We establish the recurrence for $Q_{M,N}(q,u)$ under deletion, prove
\cref{thm:intro-deletion} and valuativity, and relate
$Q_{M,\mathcal B_E}(q,u)$ to $T_M(x,y)$ in \cref{sec:recurrences}. In \cref{sec:lorentzian}, we prove \cref{thm:pair-lorentzian} together with
strong $u$-log-concavity and strong $q$-log-concavity for the coefficients of
$Q_{M,N}(q,u)$, and in \cref{sec:applications} we establish
\cref{thm:proper-truncations,thm:complete} along with bounds on
$|[t^k]g_M(t)|$.

\section{The bivariate polynomial and its specializations}\label{sec:bivariate-posets}

While Panzer~\cite{Panzer} computed $g_M(t)$ by a recursion on the lattice
of cyclic flats, the expansion of the Tutte polynomial $T_M(x,y)$ over
subsets of the ground set $E$ is indexed by the Boolean lattice on $E$. To pass between these
two lattices, we study a recursion on the intervals of a locally finite poset
and its reduction to subposets of fixed points. Through the lattice of all flats, we connect
the two formulas for $P_M(q,u)$ needed in the proof of
\cref{thm:intro-recovery} and compute $P_{\Tr_k(M)}(q,u)$ for
$1\le k\le\rk(M)$.

\subsection{Recursions on weighted intervals}\label{subsec:intervals}

Let $\mathcal P$ be a locally finite poset with M\"obius function
$\mu(x,y)$. Given two order-preserving functions $r(x)$ and $\ell(x)$ on
$\mathcal P$ with values in $\mathbb Z$, we write $r_{xy}=r(y)-r(x)$ and
$\ell_{xy}=\ell(y)-\ell(x)$ on each interval $[x,y]$ of $\mathcal P$, so
$r_{xz}=r_{xy}+r_{yz}$ and $\ell_{xz}=\ell_{xy}+\ell_{yz}$ for $x\le y\le z$. Note
that $r_{xy}$ or $\ell_{xy}$ may be zero even when $x<y$, unlike a weak rank
function in the theory of Kazhdan--Lusztig--Stanley
polynomials~\cite{Brenti1999,Proudfoot2018,Stanley1992}. In the recursion
that follows, $r_{xy}$ bounds the degree in $q$ of the polynomial on
$[x,y]$ for $x<y$, whereas $\ell_{zy}$ for $x\le z<y$ appears as an
exponent of the formal power series
\[
 w(q,u)=\frac{1+uq}{1-q}=1+\frac{(1+u)q}{1-q}.
\]

Given a series $f(q,u)\in\mathbb Z[u][[q]]$ and an integer $d\ge0$, we
write $\lowpart{f(q,u)}{d}$ for the sum of the terms of $f(q,u)$ of degree
less than $d$ in $q$, and write $f(q,u)=O(q^d)$ when $q^d$ divides $f(q,u)$
in $\mathbb Z[u][[q]]$.
An empty sum is $0$, an empty product is $1$, and
$\deg_q 0=\deg_u 0=-\infty$ throughout the paper. We set $\binom{n}{k}=0$ whenever $n\ge0$ and
$k\notin\{0,\ldots,n\}$.

The series $w(q,u)$ is a unit in $\mathbb Z[u][[q]]$. We expand $(1+uq)^b$
and $(1-q)^{-b}$ by the binomial theorem to obtain
\begin{equation}\label{eq:w-expansion}
 w(q,u)^b=1+\sum_{j\ge1}\sum_{k=0}^{\min(b,j)}
          \binom{b}{k}\binom{b+j-k-1}{j-k}q^ju^k
\end{equation}
for every integer $b\ge0$. The inner sum vanishes for all $j\ge1$ when
$b=0$.

\begin{proposition}\label[proposition]{prop:existence}
There exists a unique family of polynomials
$P_{xy}(q,u)\in\mathbb Z[q,u]$ indexed by intervals $[x,y]$ of
$\mathcal P$ such that $P_{xx}(q,u)=1$ and, for $x<y$,
$\deg_q P_{xy}(q,u)<r_{xy}$ and
\begin{equation}\label{eq:general-vanishing}
 \sum_{x\le z\le y}\mu(z,y)w(q,u)^{\ell_{zy}}P_{xz}(q,u)
     \equiv0\pmod{q^{r_{xy}}}.
\end{equation}
Then
\begin{equation}\label{eq:recursion}
 P_{xy}(q,u)=-\lowpart{\sum_{x\le z<y}
              \mu(z,y)w(q,u)^{\ell_{zy}}P_{xz}(q,u)}{r_{xy}}\qquad(x<y),
\end{equation}
and in particular $P_{xy}(q,u)=0$ when $x<y$ and $r_{xy}=0$. Every monomial $q^ju^k$
appearing in $P_{xy}(q,u)$ for $x<y$ satisfies
\begin{equation}\label{eq:support}
 0\le k\le j<r_{xy},
\end{equation}
and $P_{xy}(0,u)=P_{xy}(q,-1)=1$ whenever $r_{xz}>0$ for all $z\in(x,y]$.
\end{proposition}

\begin{proof}
All claims follow immediately from $P_{xx}(q,u)=1$ when $x=y$. Assume now
that $x<y$. The summand for $z=y$ in \eqref{eq:general-vanishing} equals
$P_{xy}(q,u)$, so the congruence \eqref{eq:general-vanishing} together with
$\deg_q P_{xy}(q,u)<r_{xy}$ is equivalent to \eqref{eq:recursion}. Since
$|[x,z]|<|[x,y]|$ for $z\in[x,y)$, both the existence and the
uniqueness of $P_{xy}(q,u)$ follow by induction on $|[x,y]|$, and
\eqref{eq:support} follows from \eqref{eq:w-expansion}. Finally, suppose
that $r_{xz}>0$ for all $z\in(x,y]$. Then the same condition holds on
$[x,z]$ for $z\in(x,y)$. Since $r_{xy}\ge1$ and $w(0,u)=w(q,-1)=1$, it
follows by induction on $|[x,y]|$ that
$P_{xy}(0,u)=P_{xy}(q,-1)=-\sum_{x\le z<y}\mu(z,y)=1$.
\end{proof}

\begin{definition}\label[definition]{def:interval}
For an interval $[x,y]$ of a poset $\mathcal P$ equipped with $r$ and
$\ell$, we denote the polynomial of \cref{prop:existence} by
$P^{\mathcal P}_{xy}(q,u)$. We omit the superscript and write
$P_{xy}(q,u)$ when the poset is clear from context.
\end{definition}

The coefficients of $P_{xy}(q,u)$ need not be nonnegative even when $r$ and
$\ell$ are strictly increasing. For example, take both $r$ and $\ell$ to be
the rank function on the diamond lattice with three atoms. Here
$P_{\hat 0,a}(q,u)=1$ for each atom $a$ and $\mu(\hat 0,\hat 1)=2$, so
\eqref{eq:recursion} yields
\[
 P_{\hat 0,\hat 1}(q,u)=\lowpart{3w(q,u)-2w(q,u)^2}{2}=1-(1+u)q.
\]

In \cref{sec:bivariate}, isomorphisms of intervals and direct products of
posets correspond to minors and direct sums of matroids.

\begin{proposition}\label[proposition]{prop:products}
Every poset isomorphism between intervals that preserves all differences of
$r$ and of $\ell$ also preserves $P_{xy}(q,u)$. Moreover, if
$\mathcal P_1$ and $\mathcal P_2$ are locally finite posets equipped with
$(r_1,\ell_1)$ and $(r_2,\ell_2)$, then on $\mathcal P_1\times\mathcal P_2$
with $r(x_1,x_2)=r_1(x_1)+r_2(x_2)$ and
$\ell(x_1,x_2)=\ell_1(x_1)+\ell_2(x_2)$ we have
\begin{equation}\label{eq:general-product}
 P_{(x_1,x_2),(y_1,y_2)}(q,u)=P_{x_1y_1}(q,u)P_{x_2y_2}(q,u).
\end{equation}
\end{proposition}

\begin{proof}
The first assertion follows directly from \eqref{eq:recursion}. Next, we
substitute $P_{x_1z_1}(q,u)P_{x_2z_2}(q,u)$ into the left-hand side of
\eqref{eq:general-vanishing} on $[(x_1,x_2),(y_1,y_2)]$. Because the M\"obius
function is multiplicative, the left-hand side of \eqref{eq:general-vanishing}
on $[(x_1,x_2),(y_1,y_2)]$ equals the product of the corresponding sums on
$[x_1,y_1]$ and $[x_2,y_2]$, and is divisible by
$q^{r_{x_1y_1}+r_{x_2y_2}}$. Each factor $P_{x_iy_i}(q,u)$ has degree at
most $r_{x_iy_i}$ in $q$, with strict inequality whenever $x_i<y_i$. Thus
$P_{x_1y_1}(q,u)P_{x_2y_2}(q,u)$ has degree in $q$ strictly less than
$r_{x_1y_1}+r_{x_2y_2}$
whenever $(x_1,x_2)<(y_1,y_2)$, and \eqref{eq:general-product} follows from
the uniqueness in \cref{prop:existence}.
\end{proof}

\subsection{Reduction to subposets of fixed points}\label{subsec:operators}

Let $M$ be a loopless matroid on $E$. Write $2^E$ for the Boolean lattice on
$E$ and $\Col(M)$ for the set of coloops of $M$. We consider the interval
$[\varnothing,E]$ in $2^E$ and in the lattice of flats $\mathcal L(M)$,
together with $[\varnothing,E\setminus\Col(M)]$ in the lattice of cyclic
flats $\Z(M)$.
For $r=r_M$ and $\ell=\ell_M$, the polynomial of \cref{prop:existence} is
the same on all three intervals, even though the M\"obius functions of the
three lattices differ in general. The closure map
$A\mapsto\cl_M(A)$ on $2^E$ preserves rank and has $\mathcal L(M)$ as its
set of fixed points. Similarly, the map $F\mapsto F\setminus\Col(M|F)$ on
$\mathcal L(M)$ preserves the nullity $\ell_M(F)$ and has $\Z(M)$ as its
set of fixed points.

Let $\mathcal P$ be a locally finite poset with a minimum element $\hat 0$.
We may assume that $r(\hat 0)=\ell(\hat 0)=0$ because
\eqref{eq:recursion} depends only on differences of $r$ and of $\ell$.
Write $p_x(q,u)=P_{\hat 0,x}(q,u)$ for $x\in\mathcal P$, and set
\begin{equation}\label{eq:normalized-mobius}
 R_x(q,u)=w(q,u)^{-\ell(x)}p_x(q,u)
 \qquad\text{and}\qquad
 b_x(q,u)=\sum_{y\le x}\mu(y,x)R_y(q,u).
\end{equation}
We divide \eqref{eq:general-vanishing} on $[\hat 0,x]$ by
$w(q,u)^{\ell(x)}$ and apply M\"obius inversion to see that the polynomials
$p_x(q,u)$ are uniquely determined by $p_{\hat 0}(q,u)=1$ and
\begin{equation}\label{eq:mobius-orders}
 R_x(q,u)=\sum_{y\le x}b_y(q,u)\quad(x\in\mathcal P),
 \qquad
 b_x(q,u)=O(q^{r(x)}),\quad\deg_q p_x(q,u)<r(x)\quad(x>\hat 0).
\end{equation}

\begin{lemma}\label[lemma]{lem:fixed-points}
Suppose that $\mathcal P$ is a locally finite poset with minimum element
$\hat 0$, and let $r,\ell\colon\mathcal P\to\mathbb Z$ be order-preserving
functions with $r(\hat 0)=\ell(\hat 0)=0$.
\begin{enumerate}
\renewcommand{\labelenumi}{\textup{(\roman{enumi})}}
\item Let $d\colon\mathcal P\to\mathcal P$ be an order-preserving map
satisfying $d(d(x))=d(x)\le x$ and $\ell(d(x))=\ell(x)$ for all
$x\in\mathcal P$, and write $\bar p_y(q,u)$ for the polynomials computed on
the subposet $\{y\in\mathcal P:d(y)=y\}$. If $r(x)>0$ whenever
$d(x)=\hat 0<x$, then $p_x(q,u)=\bar p_{d(x)}(q,u)$ for all
$x\in\mathcal P$.
\item Let $c\colon\mathcal P\to\mathcal P$ be an order-preserving map
satisfying $x\le c(x)=c(c(x))$ and $r(c(x))=r(x)$ for all
$x\in\mathcal P$, and write $\tilde p_Y(q,u)$ for the polynomials computed
on the subposet $\{Y\in\mathcal P:c(Y)=Y\}$. If $c(\hat 0)=\hat 0$, then
$p_Y(q,u)=\tilde p_Y(q,u)$ for every element $Y\in\mathcal P$ with
$c(Y)=Y$. Otherwise $c(\hat 0)>\hat 0$, and $p_F(q,u)=0$ for every element
$F\in\mathcal P$ with $c(F)=F$.
\end{enumerate}
\end{lemma}

\begin{proof}
To prove \textup{(i)}, we define $\bar R_y(q,u)$ and $\bar b_y(q,u)$ by
\eqref{eq:normalized-mobius} on $\{y\in\mathcal P:d(y)=y\}$ and set
$\bar b_y(q,u)=0$ when $d(y)\ne y$. An element $y\in\mathcal P$ with
$d(y)=y$ satisfies $y\le x$ if and only if
$y\le d(x)$, so $\ell(d(x))=\ell(x)$ gives
\[
 \sum_{y\le x}\bar b_y(q,u)=\bar R_{d(x)}(q,u)
    =w(q,u)^{-\ell(x)}\bar p_{d(x)}(q,u).
\]
For every element $x>\hat 0$ of $\mathcal P$, we have
$\bar b_x(q,u)=O(q^{r(x)})$. If
$d(x)>\hat 0$, then $\deg_q\bar p_{d(x)}(q,u)<r(d(x))\le r(x)$, whereas for
$d(x)=\hat 0<x$ the polynomial $\bar p_{d(x)}(q,u)=1$ also has degree in
$q$ less than $r(x)$ because $r(x)>0$. It follows from
\eqref{eq:mobius-orders} that $p_x(q,u)=\bar p_{d(x)}(q,u)$ for all
$x\in\mathcal P$.

For \textup{(ii)}, fix $F\in\mathcal P$ with $c(F)=F$. Since $x\le F$ holds
if and only if $c(x)\le F$, we group the summands of $R_F(q,u)$ according
to $Y=c(x)$ to obtain
\[
 R_F(q,u)=\sum_{\substack{Y\le F\\c(Y)=Y}}\tilde b_Y(q,u),
 \qquad \tilde b_Y(q,u)=\sum_{c(x)=Y}b_x(q,u).
\]
Every element $x$ in the fiber $c^{-1}(Y)$ belongs to $[\hat 0,Y]$ and
satisfies $r(x)=r(Y)$, so $\tilde b_Y(q,u)=O(q^{r(Y)})$. At $Y=c(\hat 0)$, we have
$\tilde b_Y(q,u)=O(q^{r(Y)})$ as well because $r(c(\hat 0))=r(\hat 0)=0$
and $b_{\hat 0}(q,u)=1$. If $c(\hat 0)=\hat 0$, then
$\tilde b_{\hat 0}(q,u)=b_{\hat 0}(q,u)=1$, so the polynomials $p_Y(q,u)$
satisfy \eqref{eq:mobius-orders} on $\{Y\in\mathcal P:c(Y)=Y\}$ and equal
$\tilde p_Y(q,u)$.

Suppose finally that $c(\hat 0)>\hat 0$, so every element $F\in\mathcal P$
with $c(F)=F$ satisfies $F>\hat 0$. We prove $p_F(q,u)=\tilde b_F(q,u)=0$
for all such elements $F$ by induction on $|[\hat 0,F]|$. Given an element
$F\in\mathcal P$ with $c(F)=F$, suppose that $\tilde b_Y(q,u)=0$ for every
element $Y<F$ with $c(Y)=Y$. No such element $Y$ exists when $F=c(\hat 0)$. Then $R_F(q,u)=\tilde b_F(q,u)=O(q^{r(F)})$,
so $p_F(q,u)=w(q,u)^{\ell(F)}R_F(q,u)$ is divisible by $q^{r(F)}$ and has
degree in $q$ less than $r(F)$. Hence $p_F(q,u)=0$, so $\tilde b_F(q,u)=0$.
\end{proof}

\begin{remark}\label[remark]{rem:general-ring}
Over any commutative ring $R$ with identity, the recursion
\eqref{eq:recursion} and \cref{prop:products} remain valid when $w(q,u)$ is
replaced by any nonzero power series $w(q)\in R[[q]]$, and define
polynomials $P_{xy}(q)\in R[q]$. When $c=w(0)$ is a unit in $R$ and
$\widetilde P_{xy}(q)$ denotes the polynomial for $c^{-1}w(q)$, we
substitute $c^{\ell_{xz}}\widetilde P_{xz}(q)$ for $P_{xz}(q)$ in
\eqref{eq:general-vanishing} to factor out $c^{\ell_{xy}}$ and deduce
$P_{xy}(q)=c^{\ell_{xy}}\widetilde P_{xy}(q)$. Both
\eqref{eq:mobius-orders} and \cref{lem:fixed-points} also hold whenever
$c=w(0)$ is a unit in $R$.
\end{remark}

\subsection{Three lattices associated with a matroid}\label{sec:bivariate}

We now apply \cref{prop:existence,lem:fixed-points} to matroids, first on the
lattice of cyclic flats and then on the lattice of flats and on the Boolean
lattice. Let
$M$ be a finite matroid on $E=E(M)$ with rank function $r_M(A)$, closure
$\cl_M(A)$, and nullity $\ell_M(A)=|A|-r_M(A)$ for $A\subseteq E$. We write
$r=\rk(M)=r_M(E)$ and $\ell=\ell_M(E)=|E|-r$ when $M$ is clear from
context. Recall that a flat $F$ of $M$ is \emph{cyclic} if $F$ is a union of
circuits, or equivalently if the restriction $M|F$ has no coloops. The cyclic
flats of $M$
ordered by inclusion form a lattice $\Z(M)$ with minimum element
$\cl_M(\varnothing)$ and maximum element
$E\setminus\Col(M)$~\cite{BoninDeMier}.

\begin{definition}\label[definition]{def:PM}
We define
\begin{equation}\label{eq:all-matroids}
 P_M(q,u)=
 \begin{cases}
  0,&\text{if $M$ has a loop},\\
  P^{\Z(M)}_{\varnothing,\,E\setminus\Col(M)}(q,u),
       &\text{if $M$ is loopless},
 \end{cases}
\end{equation}
for any finite matroid $M$ on $E$, using $r_M(F)$ and $\ell_M(F)$ on
$\Z(M)$.
\end{definition}

Coloops of $M$ do not belong to any cyclic flat, so
$\Z(M\setminus\Col(M))=\Z(M)$, and $r_{M\setminus\Col(M)}$ and
$\ell_{M\setminus\Col(M)}$ agree with $r_M$ and $\ell_M$ on $\Z(M)$. Hence
$P_M(q,u)=P_{M\setminus\Col(M)}(q,u)$ by \eqref{eq:all-matroids}. If $B\subsetneq F$ in $\Z(M)$, then
$r_M(B)<r_M(F)$ and $\ell_M(B)<\ell_M(F)$. Indeed, $\ell_M(F)=\ell_M(B)$
would imply $r_M(F)=r_M(B)+|F\setminus B|$, so every element
$e\in F\setminus B$ would satisfy
$r_M(F\setminus\{e\})\le r_M(B)+|F\setminus B|-1=r_M(F)-1$
and be a coloop of $M|F$.

The cyclic flats of $M|F$ form the interval $[\varnothing,F]$ in $\Z(M)$
whenever $M$ is loopless and $F\in\Z(M)$ is nonempty, and
\eqref{eq:recursion} takes the form
\begin{equation}\label{eq:matroid-recursion}
 P_{M|F}(q,u)=-\lowpart{\sum_{\substack{B\in\Z(M)\\B\subsetneq F}}
   \mu_{\Z(M)}(B,F)w(q,u)^{\ell_M(F)-\ell_M(B)}P_{M|B}(q,u)}{r_M(F)}.
\end{equation}
We may take $F=E$ in \eqref{eq:matroid-recursion} when $M$ is nonempty and
has neither loops nor coloops. For the empty matroid we have
$P_\varnothing(q,u)=1$, and by \cref{prop:existence} every loopless matroid
$M$ satisfies $P_M(0,u)=P_M(q,-1)=1$.

\begin{example}\label[example]{ex:uniform}
The uniform matroid $M=U_{r,r+\ell}$ with $r,\ell\ge1$ has only
two cyclic flats, $\varnothing$ and $E$. We have
$\mu_{\Z(M)}(\varnothing,E)=-1$, so \eqref{eq:matroid-recursion} and
\eqref{eq:w-expansion} give
\begin{equation}\label{eq:uniform-P}
 P_{U_{r,r+\ell}}(q,u)=\lowpart{w(q,u)^\ell}{r}
   =\sum_{j=0}^{r-1}\sum_{k=0}^{\min(j,\ell)}
      \binom{\ell}{k}\binom{\ell+j-k-1}{j-k}q^ju^k.
\end{equation}
The dual matroids $U_{2,3}$ and $U_{1,3}$ have the same $g$-polynomial
$g_{U_{2,3}}(t)=g_{U_{1,3}}(t)=t$, whereas $P_{U_{2,3}}(q,u)=1+(1+u)q$
and $P_{U_{1,3}}(q,u)=1$. Here the factor $(-t)^r$ in \eqref{eq:recovery}
reflects the difference between the ranks of $U_{2,3}$ and $U_{1,3}$.
\end{example}

We apply \cref{prop:products} to intervals of $\Z(M)$ and to direct
sums of matroids.

\begin{lemma}\label[lemma]{lem:cyclic-intervals}
Let $X\subseteq Y$ be cyclic flats of a matroid $M$. The minor
$K=(M|Y)/X$ has neither loops nor coloops, and the map
$F\mapsto F\setminus X$ is a lattice isomorphism from
$[X,Y]\subseteq\Z(M)$ onto $\Z(K)$ that preserves all differences of
rank and nullity. Thus $P^{\Z(M)}_{XY}(q,u)=P_K(q,u)$.

Moreover, any two matroids $M_1$ and $M_2$ satisfy
\begin{equation}\label{eq:direct-sum}
 P_{M_1\oplus M_2}(q,u)=P_{M_1}(q,u)P_{M_2}(q,u).
\end{equation}
\end{lemma}

\begin{proof}
The flats of $K$ are the sets $F\setminus X$ for flats $F$ of $M$ with
$X\subseteq F\subseteq Y$. For every element $e\in F\setminus X$, we have
\[
 \begin{aligned}
 r_K(F\setminus X)-r_K\bigl((F\setminus X)\setminus\{e\}\bigr)
   &=\bigl(r_M(F)-r_M(X)\bigr)-\bigl(r_M(F\setminus\{e\})-r_M(X)\bigr)\\
   &=r_M(F)-r_M(F\setminus\{e\}).
 \end{aligned}
\]
Thus an element $e\in F\setminus X$ is a coloop of $K|(F\setminus X)$ if and
only if $e$ is a coloop of $M|F$. Since every element of the cyclic flat
$X$ lies in a circuit of $M$ contained in $X$, no element of $X$ is a
coloop of $M|F$. Hence $F$ is cyclic in $M$ if and only if $F\setminus X$
is cyclic in $K$. The minor $K$ has neither loops nor coloops because $X$
is closed and $Y$ is cyclic. The map $F\mapsto F\setminus X$ preserves all
differences of rank and nullity on $[X,Y]$, so \cref{prop:products} gives
$P^{\Z(M)}_{XY}(q,u)=P_K(q,u)$.

If either $M_1$ or $M_2$ has a loop, then $M_1\oplus M_2$ also has a loop
and both sides of \eqref{eq:direct-sum} are zero. When $M_1$ and $M_2$ are
loopless, we have $\Z(M_1\oplus M_2)\cong\Z(M_1)\times\Z(M_2)$ with
$r_{M_1\oplus M_2}(F_1\sqcup F_2)=r_{M_1}(F_1)+r_{M_2}(F_2)$ and
$\ell_{M_1\oplus M_2}(F_1\sqcup F_2)=\ell_{M_1}(F_1)+\ell_{M_2}(F_2)$, so
\eqref{eq:direct-sum} follows from \cref{prop:products}.
\end{proof}

Let $\mathcal L(M)$ be the lattice of all flats of $M$, equipped with the
same functions $r_M(F)$ and $\ell_M(F)$ as on $\Z(M)$. We write
$\cyc_M(A)=A\setminus\Col(M|A)$ for the union of all circuits of $M$
contained in a subset $A\subseteq E$.

\begin{proposition}\label[proposition]{prop:full-flats}
Let $X\subseteq Y$ be flats of a matroid $M$ on $E$. Then the minor
$M_{XY}=(M|Y)/X$ is loopless, and
\begin{equation}\label{eq:flat-minor}
 P^{\mathcal L(M)}_{XY}(q,u)=P_{M_{XY}}(q,u)=P_{M_{XY}\setminus\Col(M_{XY})}(q,u).
\end{equation}
In particular, if $M$ is loopless, then
\[
 P^{\mathcal L(M)}_{\varnothing E}(q,u)
 =P^{\Z(M)}_{\varnothing,\,\cyc_M(E)}(q,u)
 =P_M(q,u).
\]
\end{proposition}

\begin{proof}
Because $X$ is a flat of $M$, we have $r_M(X\cup\{e\})>r_M(X)$ for every
element $e\in Y\setminus X$, so $M_{XY}$ is loopless even when $M$ has
loops. The second equality in \eqref{eq:flat-minor} holds because
$P_K(q,u)=P_{K\setminus\Col(K)}(q,u)$ for every matroid $K$. For the
first equality, the bijection $F\mapsto F\setminus X$ from
$[X,Y]\subseteq\mathcal L(M)$ onto $\mathcal L(M_{XY})$ preserves all
differences of rank and nullity. By \cref{prop:products}, it suffices to
prove $P^{\mathcal L(M)}_{\varnothing E}(q,u)=P_M(q,u)$ when $M$ is
loopless.

Each flat $F\in\mathcal L(M)$ satisfies $\cl_M(\cyc_M(F))\subseteq F$, and
no coloop of $M|F$ belongs to $\cl_M(\cyc_M(F))$. Thus $\cyc_M(F)$ is again
a flat of $M$, and $F\mapsto\cyc_M(F)$ is an order-preserving map on
$\mathcal L(M)$ with $\cyc_M(\cyc_M(F))=\cyc_M(F)\subseteq F$ whose set of
fixed points is $\Z(M)$. Since
$|\cyc_M(F)|=|F|-|\Col(M|F)|$ and $r_M(\cyc_M(F))=r_M(F)-|\Col(M|F)|$, we
have $\ell_M(\cyc_M(F))=\ell_M(F)$. When $M$ is loopless, every
nonempty flat $F$ satisfies $r_M(F)>0$, so
\cref{lem:fixed-points}\textup{(i)} gives
$P^{\mathcal L(M)}_{\varnothing E}(q,u)=P^{\Z(M)}_{\varnothing,\,\cyc_M(E)}(q,u)$.
The remaining equality follows from \eqref{eq:all-matroids} because
$\cyc_M(E)=E\setminus\Col(M)$.
\end{proof}

For cyclic flats $X\subseteq Y$ of $M$, we have
$P^{\mathcal L(M)}_{XY}(q,u)=P^{\Z(M)}_{XY}(q,u)$ by
\cref{lem:cyclic-intervals,prop:full-flats}.
Unlike $\Z(M)$ and $\mathcal L(M)$, the lattice $2^E$ depends only
on the ground set $E$, so we can take the rank function and the nullity
from two different matroids on $E$.

\begin{definition}\label[definition]{def:boolean}
Let $M$ and $N$ be matroids on a common ground set $E$. We define
$Q_{M,N}(q,u)=P^{2^E}_{\varnothing E}(q,u)$ using the functions
$r(A)=r_N(A)$ and $\ell(A)=\ell_M(A)$ for $A\subseteq E$, so $\ell_M$
appears in the exponents of $w(q,u)$ and $r_N$ bounds the degrees in $q$.
For integers $a,b\ge0$, set $I_{a,b}(M,N)=[q^{a+b}u^b]Q_{M,N}(q,u)$.
\end{definition}

\begin{corollary}\label[corollary]{cor:boolean}
Every matroid $M$ on $E$ satisfies $Q_{M,M}(q,u)=P_M(q,u)$, and hence
$I_{a,b}(M,M)=I_{a,b}(M)=[q^{a+b}u^b]P_M(q,u)$ for all $a,b\ge0$.
More generally, on $2^E$ with $r(B)=r_M(B)$ and $\ell(B)=\ell_M(B)$, we
have $P^{2^E}_{\varnothing A}(q,u)=P_{M|A}(q,u)$ for every subset
$A\subseteq E$.
\end{corollary}

\begin{proof}
The closure map $A\mapsto\cl_M(A)$ on $2^E$ preserves $r_M(A)$ and fixes
$E$. If $M$ is loopless, then $\cl_M(\varnothing)=\varnothing$, and we
obtain $Q_{M,M}(q,u)=P^{\mathcal L(M)}_{\varnothing E}(q,u)=P_M(q,u)$ from
\cref{lem:fixed-points}\textup{(ii)} and \cref{prop:full-flats}. When $M$
has a loop, $\cl_M(\varnothing)\supsetneq\varnothing$, so
$Q_{M,M}(q,u)=0=P_M(q,u)$ by \cref{lem:fixed-points}\textup{(ii)}. Thus
$Q_{M,M}(q,u)=P_M(q,u)$ holds for every matroid $M$, and we apply
$Q_{M|A,M|A}(q,u)=P_{M|A}(q,u)$ on $2^A$ to get
$P^{2^E}_{\varnothing A}(q,u)=P_{M|A}(q,u)$ for every subset $A\subseteq E$.
\end{proof}

For example, if $M=U_{2,3}$, then $\mu(\varnothing,E)=2$ in
$\mathcal L(M)$ while $\mu(\varnothing,E)=-1$ in both $2^E$ and $\Z(M)$,
yet $P_{U_{2,3}}(q,u)=1+(1+u)q$ on all three posets.

Every monomial $q^ju^b$ appearing in $Q_{M,N}(q,u)$ when $E\ne\varnothing$
satisfies $0\le b\le j<r_N(E)$ by \eqref{eq:support}. When $M$ is a
nonempty matroid of rank $r=\rk(M)$, we take $N=M$ and set $a=j-b$ to
obtain the expansion
\begin{equation}\label{eq:array}
 P_M(q,u)=\sum_{\substack{a,b\ge0\\a+b<r}}I_{a,b}(M)q^{a+b}u^b.
\end{equation}

\subsection{Speyer's \texorpdfstring{$g$}{g}-polynomial}\label{subsec:speyer}

For a nonempty matroid $M$ without loops or coloops,
Panzer~\cite[Definition~3.22]{Panzer} defined a family of polynomials
$\bar g_{M|F}^{<k}(z)$ indexed by nonempty cyclic flats $F\in\Z(M)$ and
integers $1\le k\le r_M(F)$. The polynomial $\bar g_M^{<\rk(M)}(1+t)$ at
$F=E$ and $k=\rk(M)$ determines $g_M(t)$ up to sign and a factor of $t$. We
prove \eqref{eq:recovery} in \cref{thm:intro-recovery}\textup{(ii)} by
showing that
$\bar g_{M|F}^{<k}(1+u)$ is the coefficient of $q^{k-1}$ in
$P_{M|F}(q,u)/(1+uq)$ for every nonempty cyclic flat $F$. Here we set
$c(\varnothing)=0$ and $g_\varnothing(t)=1$. Recall that $g_M(t)=0$
whenever $M$ has a loop or a coloop, whereas $g_M(t)=t$ for every connected
series-parallel matroid on at least two
elements~\cite{FerroniSchroeter,FinkSpeyer,Speyer2009}.

\begin{proposition}\label[proposition]{prop:speyer-intervals}
Let $M$ be a nonempty matroid without loops or coloops. Then
\begin{equation}\label{eq:Panzer-coefficients}
 \bar g_{M|F}^{<k}(1+u)=[q^{k-1}]\frac{P_{M|F}(q,u)}{1+uq}
\end{equation}
for every nonempty cyclic flat $F\in\Z(M)$ and every integer
$1\le k\le r_M(F)$.
Moreover, for any cyclic flats $X\subseteq Y$ of $M$, the minor
$K=(M|Y)/X$ satisfies
\[
 (-t)^{\rk(K)}P^{\Z(M)}_{XY}(-t^{-1},t)=(-1)^{c(K)}g_K(t).
\]
\end{proposition}

\begin{proof}
For any nonempty matroid $K$ without loops or coloops,
Panzer~\cite[Definition~3.22 and Remark~3.23]{Panzer} wrote
\begin{equation}\label{eq:Panzer-normalization}
 g_K(t)=(-1)^{c(K)-1}t\,\bar g_K^{<\rk(K)}(1+t).
\end{equation}
Given integers $a,b\ge0$, define the polynomials~\cite[Algorithm~2]{Panzer}
\[
 \Psi_{a,b}^{(1)}(z)=\sum_{i\ge0}\binom{a}{i}\binom{b}{i}z^i
 \qquad\text{and}\qquad
 \Psi_{a,b}^{(2)}(z)=\sum_{i\ge1}\binom{a}{i-1}\binom{b}{i}z^i.
\]
We use $\sum_{a\ge i}\binom{a}{i}q^a=q^i/(1-q)^{i+1}$ to obtain
\begin{equation}\label{eq:transition-gf}
 \frac{w(q,u)^b}{1+uq}=\sum_{a\ge0}\Psi_{a,b-1}^{(1)}(1+u)q^a,
 \qquad
 w(q,u)^b=1+\sum_{a\ge0}\Psi_{a,b}^{(2)}(1+u)q^{a+1}
\end{equation}
for every integer $b\ge1$.
The second identity also holds for $b=0$ since $\Psi^{(2)}_{a,0}(z)=0$.

Let $F$ be a nonempty cyclic flat of rank $s$. We first define a polynomial
of degree less than $s$ in $q$ that satisfies
\eqref{eq:Panzer-coefficients}. If we multiply
$\sum_{i=1}^s\bar g_{M|F}^{<i}(1+u)q^{i-1}$ by $1+uq$ and drop the term of
degree $s$ in $q$, we obtain
\begin{equation}\label{eq:Panzer-combination}
 \widetilde P_F(q,u)=(1+uq)\sum_{i=1}^{s-1}
                     \bar g_{M|F}^{<i}(1+u)q^{i-1}
                     +\bar g_{M|F}^{<s}(1+u)q^{s-1}.
\end{equation}
By construction, $\widetilde P_F(q,u)$ satisfies
\eqref{eq:Panzer-coefficients} in place of $P_{M|F}(q,u)$. Set
$\widetilde P_\varnothing(q,u)=1$. To prove
$\widetilde P_F(q,u)=P_{M|F}(q,u)$, we compare the contribution of each
cyclic flat $B\subsetneq F$ in Panzer's
recursion~\cite[Algorithm~2]{Panzer} with the corresponding summand of
\eqref{eq:matroid-recursion}.

Suppose first that $B\ne\varnothing$, and let $d=r_M(B)$ and
$b=\ell_M(F)-\ell_M(B)>0$. We multiply \eqref{eq:Panzer-combination} at $B$
by $w(q,u)^b/(1+uq)$ in $\mathbb Z[u][[q]]$ to find
\[
 \frac{w(q,u)^b\widetilde P_B(q,u)}{1+uq}
 =w(q,u)^b\sum_{i=1}^{d-1}\bar g_{M|B}^{<i}(1+u)q^{i-1}
   +\frac{w(q,u)^b}{1+uq}\bar g_{M|B}^{<d}(1+u)q^{d-1}.
\]
By \eqref{eq:transition-gf}, the coefficient of
$q^{k-1}$ in this series is the value at $z=1+u$ of
\[
 \begin{cases}
 \bar g_{M|B}^{<k}(z),& k\le d,\\
 \Psi^{(1)}_{k-d,b-1}(z)\bar g_{M|B}^{<d}(z),&k>d,
 \end{cases}
 \quad+\sum_{i=1}^{\min(k-1,d-1)}
 \Psi^{(2)}_{k-1-i,b}(z)\bar g_{M|B}^{<i}(z).
\]
Indeed, for $k<d$ the term $\bar g_{M|B}^{<k}(1+u)$ comes from the constant
term $1$ of $w(q,u)^b$, while for $k=d$ the term $\bar g_{M|B}^{<d}(1+u)$ comes
from $\Psi^{(1)}_{0,b-1}(1+u)=1$ in the last term. The coefficient of $q^{k-1}$
in $w(q,u)^{\ell_M(F)}/(1+uq)$ for $B=\varnothing$ is
$\Psi^{(1)}_{k-1,\ell_M(F)-1}(1+u)$.

For each cyclic flat $B\subsetneq F$, we multiply the resulting coefficient of
$q^{k-1}$ by $-\mu_{\Z(M)}(B,F)$ and sum over $B$ to recover
$\bar g_{M|F}^{<k}(1+u)$ by Panzer's recursive
formula~\cite[Algorithm~2 and Proposition~3.24]{Panzer}.
Consequently,
\[
 \frac{\widetilde P_F(q,u)}{1+uq}
 \equiv -\sum_{\substack{B\in\Z(M)\\B\subsetneq F}}\mu_{\Z(M)}(B,F)
    \frac{w(q,u)^{\ell_M(F)-\ell_M(B)}\widetilde P_B(q,u)}{1+uq}
       \pmod {q^s}.
\]
The series $1+uq$ is a unit in $\mathbb Z[u][[q]]$ and
$\deg_q\widetilde P_F(q,u)<s$, so $\widetilde P_F(q,u)$ satisfies
\eqref{eq:matroid-recursion}. We obtain $\widetilde P_F(q,u)=P_{M|F}(q,u)$
by induction on $|F|$, and \eqref{eq:Panzer-coefficients} follows.

At $(q,u)=(-t^{-1},t)$ we have $1+uq=0$, so only the last term of
\eqref{eq:Panzer-combination} remains, and \eqref{eq:Panzer-normalization}
for $K=M|F$ gives
\[
 (-t)^{r_M(F)}P_{M|F}(-t^{-1},t)
   =-t\,\bar g_{M|F}^{<r_M(F)}(1+t)=(-1)^{c(M|F)}g_{M|F}(t).
\]
In particular, \eqref{eq:recovery} holds at $F=E$. We deduce the formula for cyclic
flats $X\subsetneq Y$ by applying \eqref{eq:recovery} to $K=(M|Y)/X$
together with $P^{\Z(M)}_{XY}(q,u)=P_K(q,u)$ from
\cref{lem:cyclic-intervals}, while both sides equal $1$ when $X=Y$.
\end{proof}

For a nonempty matroid $M$ without loops or coloops, write
$g_M(t)/t=\sum_{i\ge0}N_i(M)z^i$ with $z=1+t$.
Panzer~\cite[Proposition~3.19]{Panzer} expressed the coefficient $N_1(M)$
of $z$ in terms of the cyclic flats of $M$. We use \eqref{eq:Panzer-coefficients} to determine the coefficient of $z$
in each polynomial $\bar g_M^{<k}(z)$ from the derivative of $P_M(q,u)$ at
$u=-1$, which can be expressed in terms of Mason's
$\alpha$-invariant~\cite{Mason}. On the lattice of flats $\mathcal L(M)$ of a loopless matroid $M$, Mason's
$\alpha$-invariant $\alpha_M(F)$ is defined recursively by
$\sum_{X\le F}\alpha_M(X)=\ell_M(F)$, and satisfies $\alpha_M(F)=0$ whenever
$F$ is not cyclic~\cite[Section~5, (5.3)--(5.4)]{BoninKungDeMier}.

\begin{proposition}\label[proposition]{prop:linear-u}
Let $M$ be a loopless matroid. Then
\begin{equation}\label{eq:linear-u}
 \sum_{b=1}^j(-1)^{b-1}b\,I_{j-b,b}(M)
   =\left.[q^j]\frac{\partial P_M(q,u)}{\partial u}\right|_{u=-1}
   =\sum_{\substack{F\in\mathcal L(M)\\ r_M(F)>j}} \alpha_M(F)\qquad(j\ge1).
\end{equation}
\end{proposition}

\begin{proof}
We have $[q^j]P_M(q,u)=\sum_{b=0}^j I_{j-b,b}(M)u^b$ by \eqref{eq:support}
and \cref{cor:boolean}, and we differentiate at $u=-1$ to obtain the first
equality. For each flat $F\in\mathcal L(M)$, let
$d_F=\left.[q^j]\partial_u P_{M|F}(q,u)\right|_{u=-1}$. Because
$P_{M|F}(q,-1)=w(q,-1)=1$ and $\partial_u w(q,u)=q/(1-q)=\sum_{i\ge1}q^i$,
we find
\[
 \left.[q^j]\partial_u\bigl(w(q,u)^{-\ell_M(F)}P_{M|F}(q,u)\bigr)
       \right|_{u=-1}=d_F-\ell_M(F).
\]
The series $w(q,u)^{-\ell_M(F)}P_{M|F}(q,u)$ equals $R_F(q,u)$ on
$\mathcal L(M)$ by \cref{prop:full-flats}. We differentiate
\eqref{eq:normalized-mobius} at $u=-1$ and apply \eqref{eq:mobius-orders} to
see that $\sum_{X\le F}\mu_{\mathcal L(M)}(X,F)(d_X-\ell_M(X))=0$ whenever
$r_M(F)>j$. When $r_M(F)\le j$, it follows from $P_\varnothing(q,u)=1$ and
\eqref{eq:support} that $d_X=0$ for every flat $X\le F$, so
$\sum_{X\le F}\mu_{\mathcal L(M)}(X,F)(d_X-\ell_M(X))=-\alpha_M(F)$. We
obtain $d_E=\ell_M(E)-\sum_{r_M(F)\le j}\alpha_M(F)=\sum_{r_M(F)>j}\alpha_M(F)$
by M\"obius inversion on $\mathcal L(M)$.
\end{proof}

Suppose now that $M$ is a nonempty matroid of rank $r$ without loops or
coloops. We differentiate \eqref{eq:Panzer-coefficients} at $u=-1$ and use
$P_M(q,-1)=1$ to obtain, for $1\le k\le r$,
\begin{align*}
 [z]\bar g_M^{<k}(z)
 &= [q^{k-1}]\left(
    \frac{\left.\partial_u P_M(q,u)\right|_{u=-1}}{1-q}
      -\frac{q}{(1-q)^2}\right)\\
 &=1-k+\sum_{F\in\Z(M)}\bigl(\min\{k,r_M(F)\}-1\bigr)\alpha_M(F).
\end{align*}
Here $-q/(1-q)^2$ has coefficient $1-k$ at $q^{k-1}$. We sum
\eqref{eq:linear-u} over $1\le j<k$ for the second term and note that
$\alpha_M(\varnothing)=0$, while each nonempty cyclic flat $F$ contributes
once for each integer $j$ with $1\le j<\min\{k,r_M(F)\}$. At $k=r$, it follows
from \eqref{eq:Panzer-normalization} and
$\sum_{F\in\Z(M)}\alpha_M(F)=\ell_M(E)$ that
\[
 (-1)^{c(M)-1}N_1(M)=1-|E|+\sum_{F\in\Z(M)}r_M(F)\alpha_M(F).
\]
We have $\alpha_M(F)=\sum_{B\le F}\mu_{\Z(M)}(B,F)\ell_M(B)$ for every
cyclic flat $F\in\Z(M)$ by M\"obius inversion on $\Z(M)$ because $\alpha_M(X)=0$ for
every flat $X\in\mathcal L(M)\setminus\Z(M)$. With this formula for $\alpha_M(F)$, we
recover Panzer's expression for $N_1(M)$~\cite[Proposition~3.19]{Panzer}.

\subsection{The \texorpdfstring{$h$}{h}-polynomial of the broken circuit complex}\label{sec:nbc}

At $u=0$ we have $w(q,0)=(1-q)^{-1}$. By \cref{cor:boolean}, we can compare
the recursion on $2^E$ for $P_M(q,0)$ directly with the expansion
\[
 T_M(x,y)=\sum_{A\subseteq E}(x-1)^{r-r_M(A)}(y-1)^{|A|-r_M(A)}
\]
of the Tutte polynomial of a matroid $M$ of rank $r$ on $E$.

To identify the resulting polynomial when $M$ is loopless, fix a linear
ordering of $E$ and recall that a broken circuit of $M$ is obtained by
deleting the least element from a circuit of $M$. The subsets of $E$ that contain no broken circuit of $M$ form the broken
circuit complex $\mathrm{BC}(M)$. Write $f_{i-1}$ for the number of faces of
$\mathrm{BC}(M)$ of cardinality $i$, with $f_{-1}=1$. The $h$-polynomial of
$\mathrm{BC}(M)$ satisfies
\begin{equation}\label{eq:nbc-fh}
 h_M(q)=\sum_{i=0}^r f_{i-1}q^i(1-q)^{r-i}
       =q^rT_M(q^{-1},0),
\end{equation}
which follows by evaluating the characteristic polynomial
$\chi_M(z)=\sum_{i=0}^r(-1)^if_{i-1}z^{r-i}=(-1)^rT_M(1-z,0)$ at
$z=1-q^{-1}$~\cite{ADH,HuhH}. If $\iota(B)$ and $\epsilon(B)$ denote the
internal and external activities of a basis $B$ of $M$, then
$h_M(q)=\sum_{B:\,\epsilon(B)=0}q^{r-\iota(B)}$~\cite{GordonTraldi}.
Crapo's beta invariant is the coefficient
$\beta(M)=[x^1y^0]T_M(x,y)$~\cite{Crapo1967}, which equals $1$ for a single
coloop and $0$ for a single loop.

\begin{proposition}\label[proposition]{prop:tutte}
Every matroid $M$ of rank $r$ satisfies
\begin{equation}\label{eq:tutte}
 P_M(q,0)=q^rT_M(q^{-1},0).
\end{equation}
When $M$ is loopless, $P_M(q,0)$ equals $h_M(q)=(-q)^r\chi_M(1-q^{-1})$ and
has nonnegative integer coefficients. The identity
$[q^{r-1}]P_M(q,0)=\beta(M)$ holds for $r\ge1$ whether or not $M$ has
loops.
\end{proposition}

\begin{proof}
Set $p_F(q)=q^{r_M(F)}T_{M|F}(q^{-1},0)$ for each subset $F\subseteq E$.
Then $p_\varnothing(q)=1$, whereas for $F\ne\varnothing$ we have
$T_{M|F}(0,0)=(-1)^{r_M(F)}\sum_{A\subseteq F}(-1)^{|A|}=0$ and hence
$\deg_q p_F(q)<r_M(F)$. We write $|F|-r_M(A)=|F\setminus A|+\ell_M(A)$ in
the expansion of $T_{M|F}(q^{-1},0)$ over $A\subseteq F$ to obtain
\[
 (1-q)^{\ell_M(F)}p_F(q)
 =\sum_{A\subseteq F}q^{r_M(A)}(q-1)^{\ell_M(A)}(1-q)^{|F\setminus A|}.
\]
For all subsets $A\subseteq S\subseteq E$, we have
$\sum_{A\subseteq F\subseteq S}(-1)^{|S\setminus F|}(1-q)^{|F\setminus A|}=(-q)^{|S\setminus A|}$.
Consequently,
\[
 \sum_{F\subseteq S}(-1)^{|S\setminus F|}(1-q)^{\ell_M(F)}p_F(q)
 =\sum_{A\subseteq S}q^{r_M(A)}(q-1)^{\ell_M(A)}(-q)^{|S\setminus A|}
 =O(q^{r_M(S)})
\]
because $r_M(A)+|S\setminus A|\ge r_M(S)$ for every subset $A\subseteq S$. Since
$w(q,0)^{-1}=1-q$, we obtain $P_M(q,0)=p_E(q)$ from \eqref{eq:mobius-orders}
at $u=0$ and \cref{cor:boolean}, which proves \eqref{eq:tutte}. When $M$ is
loopless, \eqref{eq:nbc-fh} and the formula
$h_M(q)=\sum_{B:\,\epsilon(B)=0}q^{r-\iota(B)}$ give
$P_M(q,0)=h_M(q)\in\mathbb Z_{\ge0}[q]$. The coefficient of $q^{r-1}$ in \eqref{eq:tutte} for $r\ge1$ is
$[x^1y^0]T_M(x,y)=\beta(M)$.
\end{proof}

For every interval $[X,Y]$ in $\mathcal L(M)$, we have
$P^{\mathcal L(M)}_{XY}(q,0)=h_{M_{XY}}(q)$ by
\cref{prop:full-flats,prop:tutte}.
When $M$ is loopless, we deduce $\deg_q P_M(q,u)$ from the positivity of
$\beta(K)$ on each connected component $K$ of $M$.

\begin{corollary}\label[corollary]{cor:degree-components}
Every loopless matroid $M$ satisfies
\begin{equation}\label{eq:degree-components}
 \deg_q P_M(q,u)=\deg h_M(q)=\rk(M)-c(M).
\end{equation}
\end{corollary}

\begin{proof}
When $M=\varnothing$, we have $P_\varnothing(q,u)=h_\varnothing(q)=1$ and
all three expressions in \eqref{eq:degree-components} equal $0$. Otherwise,
every connected component $K$ of $M$ has nonempty ground set and satisfies
$\beta(K)>0$~\cite{Crapo1967}. The bounds $\rk(K)-1\le\deg h_K(q)\le\deg_q P_K(q,u)\le\rk(K)-1$ follow
from \eqref{eq:support} and \cref{cor:boolean,prop:tutte}, so
$\deg h_K(q)=\deg_q P_K(q,u)=\rk(K)-1$. We sum over the connected components of $M$ and apply \eqref{eq:direct-sum}
to get \eqref{eq:degree-components}.
\end{proof}

\subsection{Truncations and recovery of the bivariate polynomial}\label{subsec:truncation-recovery}

For a nonempty matroid $M$ of fixed rank $r$ without loops or coloops,
$P_M(q,u)$ determines $c(M)=r-\deg_q P_M(q,u)$ by
\cref{cor:degree-components} and hence determines $g_M(t)$ by
\cref{prop:speyer-intervals}. We now turn to the truncations of $M$ of ranks
$1,\ldots,r$.

Let $M$ be a loopless matroid of rank $r\ge1$ on $E$. For $1\le k\le r$,
the rank-$k$ truncation $M_k=\Tr_k(M)$ has rank function
$r_{M_k}(A)=\min\{r_M(A),k\}$ for $A\subseteq E$. The matroid $M_k$ is
loopless because $r_{M_k}(\{e\})=r_M(\{e\})=1$ for every element $e\in E$.
If $k<r$, then $r_M(E\setminus\{e\})\ge r-1\ge k$ for every element
$e\in E$, so $M_k$ has no coloops.

\begin{proposition}\label[proposition]{prop:iterated-truncation}
Every loopless matroid $M$ of rank $r\ge1$ satisfies
\begin{equation}\label{eq:iterated-truncation}
 P_{\Tr_k(M)}(q,u)=\lowpart{w(q,u)^{r-k}P_M(q,u)}{k}
 \qquad(1\le k\le r).
\end{equation}
\end{proposition}

\begin{proof}
We compare the two sums in \eqref{eq:mobius-orders} at $E$ on
$\mathcal L(M)$ and $\mathcal L(M_k)$. Modulo $q^k$, only flats of rank
less than $k$ contribute. If $A\subseteq E$ satisfies $r_M(A)<k$, then
$r_M(A\cup\{e\})\le k$ for every element $e\in E$, so
$r_{M_k}(A\cup\{e\})=r_M(A\cup\{e\})$ and $A$ has the same closure in
$M_k$ and in $M$. Thus the two lattices have the same flats $F$ of rank
less than $k$. Each such flat $F$ satisfies $M_k|F=M|F$, so the interval
$[\varnothing,F]$ and the term $b_F(q,u)$ in \eqref{eq:normalized-mobius}
are the same in $\mathcal L(M_k)$ and in $\mathcal L(M)$. Since
$\ell_{M_k}(E)=\ell_M(E)+r-k$, \cref{prop:full-flats} yields
\[
 w(q,u)^{-\ell_M(E)-(r-k)}P_{M_k}(q,u)
       \equiv w(q,u)^{-\ell_M(E)}P_M(q,u)\pmod{q^k}.
\]
We multiply both sides by $w(q,u)^{\ell_M(E)+r-k}$ and use
$\deg_q P_{M_k}(q,u)<k$ to obtain \eqref{eq:iterated-truncation}.
\end{proof}

For a nonempty matroid $M$ without loops or coloops, we now combine
\eqref{eq:iterated-truncation} with \cref{prop:speyer-intervals} for
$M_k=\Tr_k(M)$ to express $g_{M_k}(u)$ in terms of $[q^j]P_M(q,u)$ for
$0\le j\le k-1$.

\begin{theorem}\label[theorem]{thm:intro-truncation}
Let $M$ be a nonempty matroid of rank $r$ without loops or coloops,
and write $M_k=\Tr_k(M)$ for $1\le k\le r$. Each of $P_M(q,u)$,
$(\bar g_M^{<k}(1+u))_{k=1}^r$, and $(g_{M_k}(t))_{k=1}^r$ determines the
other two when $r$ is fixed, and for $1\le k\le r$ we have
\begin{equation}\label{eq:triangular-formula}
\begin{aligned}
 -\frac{g_{M_k}(-1)g_{M_k}(u)}{u}
 &= [q^{k-1}]\frac{w(q,u)^{r-k}P_M(q,u)}{1+uq}\\
 &=\bar g_M^{<k}(1+u)+\sum_{i=1}^{k-1}
        \Psi^{(2)}_{k-1-i,r-k}(1+u)\bar g_M^{<i}(1+u).
\end{aligned}
\end{equation}
\end{theorem}

\begin{proof}
Fix $k$ and set $K=M_k$. Since $K$ is nonempty and has neither loops nor
coloops, we may set $t=-1$ in \eqref{eq:recovery} for $K$, and $P_K(1,-1)=1$
gives $g_K(-1)=(-1)^{c(K)}$. By \eqref{eq:Panzer-normalization} and
\eqref{eq:Panzer-coefficients}, we have
\[
 -\frac{g_K(-1)g_K(u)}{u}
 =\bar g_K^{<k}(1+u)
 =[q^{k-1}]\frac{P_K(q,u)}{1+uq}.
\]
We use \eqref{eq:iterated-truncation} to replace $P_K(q,u)$ in the last
expression by $w(q,u)^{r-k}P_M(q,u)$. For the second equality in
\eqref{eq:triangular-formula}, we expand $w(q,u)^{r-k}$ by
\eqref{eq:transition-gf} and apply \eqref{eq:Panzer-coefficients}
at $F=E$.

The multiplier $w(q,u)^{r-k}/(1+uq)$ has constant term $1$ in $q$, so the
first expression on the right-hand side of \eqref{eq:triangular-formula}
equals $[q^{k-1}]P_M(q,u)$ plus a $\mathbb Z[u]$-linear combination of
$[q^j]P_M(q,u)$ for $j<k-1$. Similarly, the second expression on the right-hand side of
\eqref{eq:triangular-formula} equals $\bar g_M^{<k}(1+u)$ plus a
$\mathbb Z[u]$-linear combination of $\bar g_M^{<i}(1+u)$ for $1\le i<k$. Hence we can determine $[q^{k-1}]P_M(q,u)$ recursively for
$k=1,\ldots,r$ from either $(g_{M_k}(t))_{k=1}^r$ or
$(\bar g_M^{<k}(1+u))_{k=1}^r$. Conversely, $P_M(q,u)$
determines $\bar g_M^{<k}(1+u)$ by \eqref{eq:Panzer-coefficients} and
$P_{M_k}(q,u)$ by \eqref{eq:iterated-truncation}, from which we read off
$c(M_k)=k-\deg_q P_{M_k}(q,u)$ via \eqref{eq:degree-components}
and recover $g_{M_k}(t)$ by \cref{prop:speyer-intervals}.
\end{proof}

\begin{proof}[Proof of \cref{thm:intro-recovery}]
We obtain part~\textup{(i)} from \cref{prop:tutte,cor:degree-components}, and
part~\textup{(ii)} from \cref{prop:speyer-intervals,thm:intro-truncation}.
\end{proof}

Although the sequences $(\bar g_M^{<k}(1+u))_{k=1}^r$ and
$(g_{M_k}(t))_{k=1}^r$ determine each other, $\bar g_M^{<k}(1+u)$ need not
equal $\bar g_{M_k}^{<k}(1+u)$ when $k<r$. For example, if $M=U_{3,5}$,
then $M_2=U_{2,5}$ and
\[
 \bar g_M^{<2}(1+u)=2+u,\qquad \bar g_{M_2}^{<2}(1+u)=3+2u.
\]
On Schubert matroids, Panzer~\cite[Remark~3.23]{Panzer} interpreted
$\bar g_M^{<k}(z)$ in terms of lattice paths by truncating $M$ to rank $k$
and deleting the last $r-k$ elements in the order of the lattice path
presentation. When $M=U_{3,5}$ and $k=2$, the resulting matroid is
$U_{2,4}$ rather than $U_{2,5}$.

Given any loopless matroid $M$ of rank $r\ge1$, we set $u=0$ in
\eqref{eq:iterated-truncation} and apply
\cref{thm:intro-recovery}\textup{(i)} to obtain
\[
 h_{M_k}(q)=\lowpart{(1-q)^{k-r}h_M(q)}{k}
 \qquad(1\le k\le r).
\]
Under the hypotheses of \cref{thm:intro-truncation}, the linear
coefficients of the $g$-polynomials of the truncations already determine
$h_M(q)$, since
\[
 [t]g_{M_k}(t)=\beta(M_k)=[q^{k-1}](1-q)^{k-r}h_M(q)
 \qquad(1\le k\le r).
\]
Indeed, when $M_k$ is connected, the first equality follows from
\eqref{eq:recovery} and \cref{prop:tutte}. If $M_k$ is disconnected, then
$\deg_q P_{M_k}(q,u)\le k-2$ by \eqref{eq:degree-components}, so $t^2$
divides $g_{M_k}(t)$ and $\beta(M_k)=[q^{k-1}]P_{M_k}(q,0)=0$. The second
equality follows by taking the coefficient of $q^{k-1}$ in the formula for
$h_{M_k}(q)$. Since $(1-q)^{k-r}$ has constant term $1$, we can recover
$[q^{k-1}]h_M(q)$ from $(\beta(M_k))_{k=1}^r$ for $k=1,\ldots,r$, while
$[q^r]h_M(q)=T_M(0,0)=0$ because $M$ is nonempty.

\begin{example}\label[example]{ex:theta-graphs}
To illustrate \cref{thm:intro-truncation}, let $G_1$ and $G_2$ be the
graphs obtained by joining two vertices with three
internally disjoint paths of lengths $(1,2,3)$ and $(2,2,2)$,
respectively. The cycle matroids $M(G_1)$ and $M(G_2)$ are connected
series-parallel matroids of rank $4$ on $6$ edges, so
$g_{M(G_1)}(t)=g_{M(G_2)}(t)=t$. The union of any two distinct cycles is the whole edge set, so every
proper nonempty cyclic subset of $M(G_1)$ or $M(G_2)$ is a single cycle
formed by two of the three paths. Such a cycle is closed when the third
path has at least two edges, because every edge outside the cycle has an
endpoint not on the cycle. If the third path consists of a single edge $e$,
then $e$ joins two vertices of the cycle and lies in the closure of that
cycle. Thus the proper nonempty cyclic flats are pairwise incomparable and have
sizes $3,4$ in $M(G_1)$ and $4,4,4$ in $M(G_2)$, so
$\mu_{\Z(M(G_1))}(\varnothing,E)=1$ and
$\mu_{\Z(M(G_2))}(\varnothing,E)=2$. Set $p_i(q,u)=P_{M(C_i)}(q,u)$ for the
$i$-cycle $C_i$. Then $p_3(q,u)=1+(1+u)q$ and $p_4(q,u)=1+(1+u)(q+q^2)$ by
\eqref{eq:uniform-P}, so \eqref{eq:matroid-recursion} gives
\begin{align*}
 P_{M(G_1)}(q,u)&=\lowpart{w(q,u)\bigl(p_3(q,u)+p_4(q,u)\bigr)-w(q,u)^2}{4},\\
 P_{M(G_2)}(q,u)&=\lowpart{3w(q,u)p_4(q,u)-2w(q,u)^2}{4}.
\end{align*}
Hence
\[
 P_{M(G_2)}(q,u)-P_{M(G_1)}(q,u)=q^2(1+u)(1+uq),
\]
which vanishes at $(q,u)=(-t^{-1},t)$ in agreement with
$g_{M(G_1)}(t)=g_{M(G_2)}(t)$. For $k\in\{1,2,4\}$ we have
$\bar g_{M(G_1)}^{<k}(1+u)=\bar g_{M(G_2)}^{<k}(1+u)$, whereas at $k=3$
\eqref{eq:Panzer-coefficients} gives
$\bar g_{M(G_2)}^{<3}(1+u)-\bar g_{M(G_1)}^{<3}(1+u)=1+u$.

We now compare the $g$-polynomials of the rank-$3$ truncations
$N_i=\Tr_3(M(G_i))$ for $i=1,2$. The values at $u=0$ of
$P_{M(G_i)}(q,u)$ together with \eqref{eq:iterated-truncation} give
\begin{align*}
 h_{M(G_1)}(q)&=1+2q+2q^2+q^3, & h_{N_1}(q)&=1+3q+5q^2,\\
 h_{M(G_2)}(q)&=1+2q+3q^2+q^3, & h_{N_2}(q)&=1+3q+6q^2.
\end{align*}
Both $N_1$ and $N_2$ are connected by \eqref{eq:degree-components}, so
$g_{N_1}(-1)=g_{N_2}(-1)=-1$. We subtract the two instances of
\eqref{eq:triangular-formula} at $k=3$ to obtain
\[
 \frac{g_{N_2}(u)-g_{N_1}(u)}{u}
 =[q^2]\frac{w(q,u)q^2(1+u)(1+uq)}{1+uq}=1+u,
\]
and hence $g_{N_2}(t)-g_{N_1}(t)=t(1+t)$.
\end{example}

\section{Recurrences and nonnegativity}\label{sec:recurrences}

The main tool of this section is a recurrence for $Q_{M,N}(q,u)$ under
deletion of an element from both matroids, proved in
\cref{prop:positive-recursion}. At $N=M$, we deduce \cref{thm:intro-deletion}\textup{(ii)} from this
recurrence, whereas at $N=\mathcal B_E$ we express $Q_{M,\mathcal B_E}(q,u)$
in terms of the Tutte polynomial $T_M(x,y)$. In \cref{sec:subdivisions}, we work on the Boolean lattice to
prove that $P_M(q,u)$ and $Q_{M,N}(q,u)$ are valuative. Finally, we use
\cref{prop:positive-recursion} in
\cref{subsec:divisibility,subsec:degree-u} to establish
\cref{thm:intro-deletion}\textup{(i)} and to determine
$\deg_u Q_{M,N}(q,u)$.

\subsection{A recurrence for \texorpdfstring{$Q_{M,N}(q,u)$}{Q\_\{M,N\}(q,u)} under deletion}\label{subsec:positive-recursion}

To compare $Q_{M,N}(q,u)$ with $Q_{M\setminus e,N\setminus e}(q,u)$, we keep
the rank function of $N$ fixed and modify the nullity of $M$. The
polynomial $Q_{M,N}(q,u)$ vanishes by \cref{lem:fixed-points}\textup{(ii)}
whenever $N$ has a loop, since the closure map of $N$ preserves $r_N$. When $N$ is
loopless, we compute $Q_{M,N}(q,u)$ on $\mathcal L(N)$ using $r_N(F)$ and
$\ell_M(F)$. If $M'$ is obtained from $M\setminus e$ by adjoining $e$ as a
coloop, then $Q_{M\setminus e,N\setminus e}(q,u)$ can also be computed on
$\mathcal L(N)$ from $r_N(F)$ and $\ell_{M'}(F)=\ell_M(F\setminus\{e\})$. Here
$\ell_M(F)$ exceeds $\ell_{M'}(F)$ by $1$ on flats $F$ containing a circuit of
$M$ through $e$ and equals $\ell_{M'}(F)$ elsewhere. When $e\notin\Col(M)$, the
difference
$Q_{M,N}(q,u)-Q_{M\setminus e,N\setminus e}(q,u)$ can be expressed as a sum
over the flats $X$ of $N$ in which $e$ is a coloop of $M|X$.

\Needspace{12\baselineskip}
\begin{proposition}\label[proposition]{prop:positive-recursion}
Let $M$ and $N$ be matroids on $E$ with $N$ loopless. Fix $e\in E$, and
let $M'$ be obtained from $M\setminus e$ by adjoining $e$ as a coloop. If $e\in\Col(M)$, then $M'=M$ and
$Q_{M,N}(q,u)=Q_{M\setminus e,N\setminus e}(q,u)$. Otherwise set
\[
 \mathcal X_e=\{X\in\mathcal L(N):e\in\Col(M|X)\},\qquad
 T_X(u)=[q^{r_N(X)-1}]Q_{M|X,N|X}(q,u).
\]
Then
\begin{equation}\label{eq:positive-recursion}
 \begin{aligned}
 Q_{M,N}(q,u)={}&Q_{M\setminus e,N\setminus e}(q,u)\\
 &+\sum_{X\in\mathcal X_e}q^{r_N(X)}T_X(u)
  \bigl(Q_{M/X,N/X}(q,u)+uQ_{M'/X,N/X}(q,u)\bigr),
 \end{aligned}
\end{equation}
where $M'/X=(M\setminus e)/(X\setminus\{e\})$ for each flat
$X\in\mathcal X_e$.
\end{proposition}

\begin{proof}
Write $r(F)=r_N(F)$, $d(F)=\ell_M(F)$, and
$d_0(F)=\ell_{M'}(F)=\ell_M(F\setminus\{e\})$ for each flat
$F\in\mathcal L(N)$. The pairs $(r,d)$ and $(r,d_0)$ define on
$[\varnothing,F]\subseteq\mathcal L(N)$ the polynomials
\[
 p_F(q,u)=Q_{M|F,N|F}(q,u)
 \qquad\text{and}\qquad
 p'_F(q,u)=Q_{M'|F,N|F}(q,u).
\]
The order-preserving map $\Phi(F)=\cl_N(F\setminus\{e\})$ on
$\mathcal L(N)$ satisfies $F\setminus\{e\}\subseteq\Phi(F)\subseteq F$, so
$\Phi(\Phi(F))=\Phi(F)\subseteq F$ and $d_0(\Phi(F))=d_0(F)$. Moreover,
because $\cl_{N\setminus e}(S)=\cl_N(S)\setminus\{e\}$ for all
$S\subseteq E\setminus\{e\}$, the maps $F\mapsto F\setminus\{e\}$ and
$S\mapsto\cl_N(S)$ identify $\{F\in\mathcal L(N):\Phi(F)=F\}$ with
$\mathcal L(N\setminus e)$ so that $r(F)=r_{N\setminus e}(F\setminus\{e\})$
and $d_0(F)=\ell_{M\setminus e}(F\setminus\{e\})$. Since $N$ is loopless,
every nonempty flat $F$ satisfies $r(F)>0$, and we obtain
$p'_E(q,u)=p'_{\Phi(E)}(q,u)=Q_{M\setminus e,N\setminus e}(q,u)$ from
\cref{lem:fixed-points}\textup{(i)}.

If $F$ contains a circuit $C$ of $M$ with $e\in C$, then
$d(F)-d_0(F)=1$. Otherwise $d(Y)=d_0(Y)$ throughout $[\varnothing,F]$, so
$p_F(q,u)=p'_F(q,u)$. At $F=E$, we obtain the assertion when
$e\in\Col(M)$. Assume henceforth that $e\notin\Col(M)$, so
$E\notin\mathcal X_e$.

Let $\mu(Y,F)$ denote the M\"obius function of $\mathcal L(N)$, and let
$\mathcal F=[\cl_N(\{e\}),E]$ be the interval of flats containing $e$. For
$F\in\mathcal L(N)$, we set
\[
 Z_F(q,u)=w(q,u)^{1-d(F)}p_F(q,u)-w(q,u)^{-d_0(F)}p'_F(q,u),
\]
so that the two powers of $w(q,u)$ coincide whenever $d(F)=d_0(F)+1$. A
flat $F\in\mathcal F$ satisfies $d(F)=d_0(F)$ precisely when
$F\in\mathcal X_e$.
Since $w(q,u)-1=q\bigl(w(q,u)+u\bigr)$, for every flat $F\in\mathcal F$ we
obtain
\[
 w(q,u)^{d_0(F)}Z_F(q,u)=
 \begin{cases}
 p_F(q,u)-p'_F(q,u),&F\notin\mathcal X_e,\\
 \bigl(w(q,u)+u\bigr)qp_F(q,u),&F\in\mathcal X_e.
 \end{cases}
\]
When $F\notin\mathcal X_e$, the polynomial $p_F(q,u)-p'_F(q,u)$ has degree in
$q$ less than $r(F)$ and is determined modulo $q^{r(F)}$. If
$F\in\mathcal X_e$, all terms of $qp_F(q,u)$ except possibly $q^{r(F)}T_F(u)$
have degree in $q$ less than $r(F)$.

For $Y\in\mathcal L(N)$, set
$\widehat Z_Y(q,u)=\sum_{G\le Y}\mu(G,Y)Z_G(q,u)$.
Every flat $Y\in\mathcal L(N)$ satisfies $\widehat Z_Y(q,u)=O(q^{r(Y)})$ by
\eqref{eq:mobius-orders}. If $e\notin Y$, then $d(G)=d_0(G)$ and
$p_G(q,u)=p'_G(q,u)$ for all $G\le Y$, so $w(q,u)-1=O(q)$ gives
\[
 \widehat Z_Y(q,u)=\bigl(w(q,u)-1\bigr)
   \sum_{G\le Y}\mu(G,Y)w(q,u)^{-d(G)}p_G(q,u)=O(q^{r(Y)+1}).
\]
Define $\psi(Y)=\cl_N(Y\cup\{e\})$. Given $F\in\mathcal F$, a flat
$Y\in\mathcal L(N)$ satisfies $Y\le F$ if and only if $\psi(Y)\le F$. We
group the terms of $Z_F(q,u)=\sum_{Y\le F}\widehat Z_Y(q,u)$ according to
$\psi(Y)$, and by M\"obius inversion on $\mathcal F$ we obtain
\[
 \sum_{\substack{G\in\mathcal F\\G\le F}}\mu(G,F)Z_G(q,u)
 =\sum_{\psi(Y)=F}\widehat Z_Y(q,u)
 =O(q^{r(F)}).
\]
Indeed, every flat $Y$ with $\psi(Y)=F$ either equals $F$ or does not
contain $e$. In the second case $r_N(Y\cup\{e\})=r(Y)+1$ implies
$r(Y)=r(F)-1$, so $\widehat Z_Y(q,u)=O(q^{r(Y)+1})=O(q^{r(F)})$.

We now determine how the term $q^{r(X)}T_X(u)$ at each flat
$X\in\mathcal X_e$ contributes at the flats $F$ containing $X$. Let
$C_{XF}(q,u)$ and $C'_{XF}(q,u)$ be the polynomials of
$[X,F]\subseteq\mathcal F$ for $(r,d)$ and $(r,d_0)$, respectively. Define
\[
 S_F(q,u)=\sum_{\substack{X\in\mathcal X_e\\X\le F}}
                 q^{r(X)}T_X(u) C_{XF}(q,u),
 \qquad
 S'_F(q,u)=\sum_{\substack{X\in\mathcal X_e\\X\le F}}
                 q^{r(X)}T_X(u) C'_{XF}(q,u)
\]
for $F\in\mathcal F$. We prove by induction on $r(F)$ that for every flat
$F\in\mathcal F$,
\begin{equation}\label{eq:compare-pairs}
 Z_F(q,u)=w(q,u)^{1-d(F)}S_F(q,u)+u w(q,u)^{-d_0(F)}S'_F(q,u).
\end{equation}
In the first term on the right-hand side, we factor out $w(q,u)$ and
reverse the order of summation to obtain
\begin{multline*}
 \sum_{\substack{Y\in\mathcal F\\Y\le F}}
       \mu(Y,F)w(q,u)^{-d(Y)}S_Y(q,u)\\
 =\sum_{\substack{X\in\mathcal X_e\\ X\le F}}q^{r(X)}T_X(u)
       \sum_{X\le Y\le F}\mu(Y,F)w(q,u)^{-d(Y)}C_{XY}(q,u)=O(q^{r(F)}).
\end{multline*}
The inner sum for $X<F$ is $O(q^{r(F)-r(X)})$ by
\eqref{eq:general-vanishing} divided by $w(q,u)^{d(F)}$, whereas at $X=F$
the inner sum equals $w(q,u)^{-d(F)}$. The same bound holds with $d_0(Y)$ and
$S'_Y(q,u)$ in place of $d(Y)$ and $S_Y(q,u)$.

Let $U_F(q,u)$ denote the difference between the two sides of
\eqref{eq:compare-pairs}. From these three bounds, we obtain
$\sum_{Y\in\mathcal F,\,Y\le F}\mu(Y,F)U_Y(q,u)=O(q^{r(F)})$ for every flat
$F\in\mathcal F$. Assume now
that $U_Y(q,u)=0$ for all $Y<F$ in $\mathcal F$, so $U_F(q,u)=O(q^{r(F)})$.
We multiply by $w(q,u)^{d_0(F)}$ when $F\notin\mathcal X_e$ to obtain
$p_F(q,u)-p'_F(q,u)\equiv S_F(q,u)+uS'_F(q,u)\pmod{q^{r(F)}}$. Every flat
$X\in\mathcal X_e$ with $X\le F$ satisfies $X<F$ because
$F\notin\mathcal X_e$, so both
$C_{XF}(q,u)$ and $C'_{XF}(q,u)$ have degree in $q$ less than $r(F)-r(X)$.
Thus $p_F(q,u)-p'_F(q,u)$ and $S_F(q,u)+uS'_F(q,u)$ both have degree in $q$
less than $r(F)$ and must be equal.

Suppose instead that $F\in\mathcal X_e$. Then $d(Y)=d_0(Y)$
throughout $[\varnothing,F]$, so $S_F(q,u)=S'_F(q,u)$ and
\[
 U_F(q,u)=w(q,u)^{-d(F)}\bigl(w(q,u)+u\bigr)
          \bigl(qp_F(q,u)-S_F(q,u)\bigr).
\]
The series $w(q,u)^{-d(F)}\bigl(w(q,u)+u\bigr)$ has constant term $1+u$ in
$q$. We deduce from $U_F(q,u)=O(q^{r(F)})$ that
$qp_F(q,u)\equiv S_F(q,u)\pmod{q^{r(F)}}$ because $1+u$ is not a zero
divisor in $\mathbb Z[u]$.
Both $qp_F(q,u)$ and $S_F(q,u)$ have degree at most $r(F)$ in $q$, and
the coefficient of $q^{r(F)}$ in each polynomial equals $T_F(u)$ because only
$X=F$ can contribute to $q^{r(F)}$ in $S_F(q,u)$. Hence $qp_F(q,u)=S_F(q,u)$ and
$U_F(q,u)=0$, which proves \eqref{eq:compare-pairs}.

At $F=E\notin\mathcal X_e$, \eqref{eq:compare-pairs} gives
$p_E(q,u)-p'_E(q,u)=S_E(q,u)+uS'_E(q,u)$. The map $F\mapsto F\setminus X$
is an isomorphism from $[X,E]$ onto $\mathcal L(N/X)$ for each flat
$X\in\mathcal X_e$, with $r(F)-r(X)=r_{N/X}(F\setminus X)$ and
$\ell_K(F)-\ell_K(X)=\ell_{K/X}(F\setminus X)$ for $K\in\{M,M'\}$. Since
$N/X$ is loopless, \cref{prop:products} and
\cref{lem:fixed-points}\textup{(ii)} give
$C_{XE}(q,u)=Q_{M/X,N/X}(q,u)$ and $C'_{XE}(q,u)=Q_{M'/X,N/X}(q,u)$, which
completes the proof of \eqref{eq:positive-recursion}.
\end{proof}

A flat with more than one element can contribute to
\eqref{eq:positive-recursion}. On $E=\{1,2,3\}$, let $M$ have a parallel
pair $\{1,3\}$ and a coloop $2$, and let $N$ have a parallel pair $\{1,2\}$
and a coloop $3$. The only flat in $\mathcal X_e$ for $e=1$ is
$X=\{1,2\}$. Both $M\setminus e$ and $N\setminus e$ are Boolean matroids, so
$Q_{M\setminus e,N\setminus e}(q,u)=1$. Since $N|X$ and $N/X$ both have
rank $1$ and no loops, \cref{prop:existence} gives $T_X(u)=1$ and
$Q_{M/X,N/X}(q,u)=Q_{M'/X,N/X}(q,u)=1$, and hence $Q_{M,N}(q,u)=1+q(1+u)$. By
contrast, when $N=M$, no flat in $\mathcal X_e$ with more than one element
contributes to \eqref{eq:positive-recursion}.

\subsection{Deletion and contraction for \texorpdfstring{$P_M(q,u)$}{P\_M(q,u)}}\label{sec:deletion}

When $e$ is neither a loop nor a coloop of $M$, we combine
$T_M(x,y)=T_{M\setminus e}(x,y)+T_{M/e}(x,y)$ with \eqref{eq:tutte} to
obtain
\[
 P_M(q,0)=P_{M\setminus e}(q,0)+qP_{M/e}(q,0).
\]
Only the singleton $\{e\}$ can contribute to the sum over
$\mathcal X_e$ in \cref{prop:positive-recursion} when $N=M$, and the
remaining term involves the pair $(M\setminus e,M/e)$.

\begin{definition}\label[definition]{def:marked}
Given a matroid $M$ and an element $e\in E(M)$ that is neither a loop
nor a coloop, set
\[
 \widehat P_{M,e}(q,u)=Q_{M\setminus e,M/e}(q,u).
\]
Thus $\widehat P_{M,e}(q,u)$ is computed on $2^{E(M)\setminus\{e\}}$ using
$r_{M/e}$ and $\ell_{M\setminus e}$.
\end{definition}

To deduce \cref{thm:intro-deletion}\textup{(ii)} from
\cref{prop:positive-recursion} at $N=M$, we verify that $T_X(u)$ vanishes
for every flat $X\in\mathcal X_e$ with more than one element.

\begin{proof}[Proof of \cref{thm:intro-deletion}\textup{(ii)}]
Suppose first that $M$ has a loop. Since $e$ is not a loop, both
$M\setminus e$ and $M/e$ also have a loop, so all four polynomials in
\eqref{eq:deletion} are zero by \cref{lem:fixed-points}\textup{(ii)}.

Assume now that $M$ is loopless, and let $X\in\mathcal X_e$, so that $e$ is
a coloop of $M|X$. The restriction $M|X$ has at least two connected
components whenever $|X|>1$, so \cref{cor:degree-components} yields
\[
 \deg_q P_{M|X}(q,u)=r_M(X)-c(M|X)\le r_M(X)-2
\]
and hence $T_X(u)=[q^{r_M(X)-1}]P_{M|X}(q,u)=0$ by \cref{cor:boolean}. Thus
only the singleton $\{e\}$ can contribute to \eqref{eq:positive-recursion}. When $\{e\}$ is a flat of $M$, we have
$T_{\{e\}}(u)=1$ and $M'/e=M\setminus e$, so the summand for $\{e\}$ equals
$q\bigl(P_{M/e}(q,u)+uQ_{M\setminus e,M/e}(q,u)\bigr)$. Otherwise $\{e\}$
is not closed, so $\mathcal X_e$ is empty and every element parallel to $e$
becomes a loop of $M/e$, which gives
$P_{M/e}(q,u)=Q_{M\setminus e,M/e}(q,u)=0$.
\end{proof}

We now compare the two orders of the minors in \cref{def:marked} on $\Z(M)$.
For $F\in\Z(M)$, write $\varepsilon_e(F)=\mathbf 1_{\{e\in F\}}$.

\begin{proposition}\label[proposition]{prop:boolean-minors}
Let $M$ be a matroid on $E$ without loops or coloops, and fix $e\in E$. The
polynomials $Q_{M/e,M\setminus e}(q,u)$ and
$\widehat P_{M,e}(q,u)=Q_{M\setminus e,M/e}(q,u)$ equal the polynomials
$P^{\Z(M)}_{\varnothing E}(q,u)$ of \cref{prop:existence} computed on
$\Z(M)$ with $(r,\ell)=(r_M,\ell_M)$ and
$(r,\ell)=(r_M-\varepsilon_e,\ell_M-\varepsilon_e)$, respectively. In
particular,
\begin{equation}\label{eq:boolean-minors}
 Q_{M/e,M\setminus e}(q,u)=P_M(q,u),
\end{equation}
and if we set $\widehat p_\varnothing(q,u)=1$ and define
\begin{equation}\label{eq:marked-recursion}
 \widehat p_F(q,u)=-\lowpart{\sum_{\substack{B\in\Z(M)\\B\subsetneq F}}
 \mu_{\Z(M)}(B,F)
 w(q,u)^{\ell_M(F)-\ell_M(B)-\varepsilon_e(F)+\varepsilon_e(B)}
 \widehat p_B(q,u)}{r_M(F)-\varepsilon_e(F)}
\end{equation}
for each nonempty cyclic flat $F\in\Z(M)$, then $\widehat P_{M,e}(q,u)=\widehat p_E(q,u)$.
\end{proposition}

\begin{proof}
Write $D=M\setminus e$ and $C=M/e$. We first reduce the computation of
$Q_{C,D}(q,u)$ and $Q_{D,C}(q,u)$ from $2^{E\setminus\{e\}}$ to the flats of
$D$ that are cyclic in $C$. For every subset $S\subseteq E\setminus\{e\}$,
we have
\[
 \cl_D(S)=\cl_M(S)\setminus\{e\}
 \subseteq\cl_M(S\cup\{e\})\setminus\{e\}=\cl_C(S).
\]
Thus $\cl_D$ preserves both $r_D$ and $r_C$. We have
$\cl_D(\varnothing)=\varnothing$ because $D$ is loopless, so we may compute
both polynomials on $\mathcal L(D)$ by \cref{lem:fixed-points}\textup{(ii)}.

Let $S\in\mathcal L(D)$. Each coloop $x$ of $C|S$ lies outside
$\cl_C(S\setminus\{x\})$ and hence outside $\cl_D(S\setminus\{x\})$, so $x$
is also a coloop of $D|S$. If we remove all coloops of $C|S$ from $S$, both
$\ell_C(S)$ and $\ell_D(S)$ are unchanged and the resulting set $\cyc_C(S)$
is a flat of $D|S$ and hence of $D$. Thus $S\mapsto\cyc_C(S)$ is an
order-preserving map on $\mathcal L(D)$ with
$\cyc_C(\cyc_C(S))=\cyc_C(S)\subseteq S$ that preserves both $\ell_C$ and
$\ell_D$. Every element of a nonempty flat $S$ with
$\cyc_C(S)=\varnothing$ is a coloop of both $C|S$ and $D|S$, so
$r_D(S)=r_C(S)=|S|>0$. Hence we may compute both polynomials on
$\{S\in\mathcal L(D):\cyc_C(S)=S\}$ by \cref{lem:fixed-points}\textup{(i)}.

To identify $\{S\in\mathcal L(D):\cyc_C(S)=S\}$ with $\Z(M)$, set
$F=\cl_M(S)$ for $S\in\mathcal L(D)$, so that $S=F\setminus\{e\}$. If
$e\notin F$, no subset of $S$ spans $e$ in $M$, so $S=F$ and
$C|S=M|F$. The set $S$ spans $e$ when $e\in F$, so $e$ is not a coloop of
$M|F$ and for every element $x\in S$ we have
\[
 r_C(S)-r_C(S\setminus\{x\})=r_M(F)-r_M(F\setminus\{x\}).
\]
In either case, $C|S$ is coloopless if and only if $M|F$ is coloopless.
Conversely, for $F\in\Z(M)$ the set $S=F\setminus\{e\}$ is a flat of $D$
and spans $F$ in $M$ because $M|F$ has no coloops. Hence the maps
$S\mapsto\cl_M(S)$ and $F\mapsto F\setminus\{e\}$ are inverse poset
isomorphisms between $\{S\in\mathcal L(D):\cyc_C(S)=S\}$ and $\Z(M)$. Under
this correspondence,
\[
 r_D(S)=r_M(F),\quad \ell_D(S)=\ell_M(F)-\varepsilon_e(F),
 \qquad
 r_C(S)=r_M(F)-\varepsilon_e(F),\quad \ell_C(S)=\ell_M(F).
\]
Thus $(r_D,\ell_C)$ and $(r_C,\ell_D)$ correspond to $(r_M,\ell_M)$ and
$(r_M-\varepsilon_e,\ell_M-\varepsilon_e)$ on $\Z(M)$, which gives
\eqref{eq:boolean-minors}, and \eqref{eq:marked-recursion} follows from
\eqref{eq:recursion}.
\end{proof}

We return to an arbitrary matroid $M$ and consider the effect of
parallel elements on \eqref{eq:deletion}.

\begin{corollary}\label[corollary]{cor:parallel}
Let $M$ be a matroid, and let $e\in E(M)$ be neither a loop nor a coloop of
$M$. If $e$ is parallel to another element, then $\widehat P_{M,e}(q,u)=0$
and $P_M(q,u)=P_{M\setminus e}(q,u)$. Consequently, every loopless matroid
$K$ satisfies $P_K(q,u)=P_{\operatorname{si}(K)}(q,u)$, where
$\operatorname{si}(K)$ denotes the simplification of $K$. If $M/e$ is
loopless, then
\begin{equation}\label{eq:marked-boundaries}
 \widehat P_{M,e}(0,u)=\widehat P_{M,e}(q,-1)=1
 \qquad\text{and}\qquad
 \deg_q\widehat P_{M,e}(q,u)\le\rk(M)-2.
\end{equation}
\end{corollary}

\begin{proof}
Suppose that an element $f\ne e$ is parallel to $e$ in $M$. Then $f$ is a loop
of $M/e$, so $P_{M/e}(q,u)=0$ and \cref{lem:fixed-points}\textup{(ii)} applied
to $\cl_{M/e}$ gives $\widehat P_{M,e}(q,u)=0$. Thus \eqref{eq:deletion}
reduces to $P_M(q,u)=P_{M\setminus e}(q,u)$. It follows by induction on
$|E(K)\setminus E(\operatorname{si}(K))|$ that
$P_K(q,u)=P_{\operatorname{si}(K)}(q,u)$ for every loopless matroid $K$. Finally, since $e$ is neither a loop nor a coloop of $M$, the ground set
$E(M)\setminus\{e\}$ of $M/e$ is nonempty. When $M/e$ is loopless, every
nonempty subset of $E(M)\setminus\{e\}$ has positive rank in $M/e$. We
obtain \eqref{eq:marked-boundaries} by applying \cref{prop:existence} to
$Q_{M\setminus e,M/e}(q,u)$ since $\rk(M/e)=\rk(M)-1$.
\end{proof}

\begin{remark}\label[remark]{rem:not-TG}
No rational functions $a(q,u)$ and $b(q,u)$ satisfy
$P_M(q,u)=a(q,u)P_{M\setminus e}(q,u)+b(q,u)P_{M/e}(q,u)$ for all matroids
$M$ and elements $e\in E(M)$ such that $M$, $M\setminus e$, and $M/e$ have
no loops or coloops.
Indeed, $M=U_{2,4}$ and $M=U_{2,5}$ force $a(q,u)=1$ and
$b(q,u)=(1+u)q$ by \eqref{eq:uniform-P}, whereas
\[
 P_{U_{3,5}}(q,u)-P_{U_{3,4}}(q,u)-(1+u)qP_{U_{2,4}}(q,u)
   =-u(1+u)q^2\ne0.
\]
Here \eqref{eq:marked-recursion} gives
$\widehat P_{U_{3,5},e}(q,u)=\lowpart{w(q,u)}{2}
=1+(1+u)q=P_{U_{2,3}}(q,u)$, which differs from
$P_{U_{3,5}/e}(q,u)=P_{U_{2,4}}(q,u)$.

In fact, $P_{M\setminus e}(q,u)$ and $P_{M/e}(q,u)$ do not determine
$P_M(q,u)$ or $\widehat P_{M,e}(q,u)$ even for simple matroids of fixed
rank on the same ground set. On $E=\{1,\ldots,6\}$, let $M_1$ be a simple
matroid of rank $3$ realized by vectors $v_1,\ldots,v_6\in\mathbb R^3$ such
that $\{v_1,v_4,v_5\}$ and $\{v_1,v_2,v_3,v_6\}$ span distinct planes meeting
in $\mathbb Rv_1$. Let $M_2$ on $E$ be the cycle matroid of $K_4$ with
triangles $\{1,2,3\}$, $\{1,4,5\}$, $\{2,4,6\}$, and $\{3,5,6\}$. Here
$M_1\setminus 6=M_2\setminus 6=D$, where $D$ is the simple matroid of rank
$3$ whose only circuits of size $3$ are $\{1,2,3\}$ and $\{1,4,5\}$, so
$P_D(q,u)=\bigl(1+(1+u)q\bigr)^2$ by \eqref{eq:matroid-recursion}. In
$M_1/6$ the parallel classes are $\{1,2,3\}$, $\{4\}$, and $\{5\}$, whereas
in $M_2/6$ the parallel classes are $\{1\}$, $\{2,4\}$, and $\{3,5\}$. Thus
$\operatorname{si}(M_1/6)\cong\operatorname{si}(M_2/6)\cong U_{2,3}$, so
$P_{M_1/6}(q,u)=P_{M_2/6}(q,u)=1+(1+u)q$ by \cref{cor:parallel}. The proper
nonempty cyclic flats of $M_1$ are $\{1,4,5\}$ and $\{1,2,3,6\}$, whereas
the proper nonempty cyclic flats of $M_2$ are the four triangles of $K_4$, so
by \eqref{eq:matroid-recursion} we have
\[
 \begin{aligned}
 P_{M_1}(q,u)&=\lowpart{w(q,u)^2\bigl(1+(1+u)q\bigr)
               +w(q,u)\bigl(1+2(1+u)q\bigr)-w(q,u)^3}{3}\\
             &=1+3(1+u)q+2(1+u)^2q^2,\\
 P_{M_2}(q,u)&=\lowpart{4w(q,u)^2\bigl(1+(1+u)q\bigr)-3w(q,u)^3}{3}\\
             &=1+3(1+u)q+(2+5u+3u^2)q^2.
 \end{aligned}
\]
Thus $P_{M_2}(q,u)-P_{M_1}(q,u)=u(1+u)q^2\ne0$, while
$\widehat P_{M_1,6}(q,u)=1+(1+u)q$ and
$\widehat P_{M_2,6}(q,u)=1+2(1+u)q$ by \eqref{eq:deletion}. Since $D$, $M_1/6$,
$M_2/6$, $M_1$, and $M_2$ are all connected and have neither loops nor coloops,
\eqref{eq:recovery} gives
$g_{M_1\setminus 6}(t)=g_{M_2\setminus 6}(t)=g_{M_1/6}(t)=g_{M_2/6}(t)=t$,
whereas $g_{M_1}(t)=2t+t^2$ and $g_{M_2}(t)=2t+2t^2+t^3$.
\end{remark}

\subsection{The Tutte polynomial and two \texorpdfstring{$h$}{h}-vectors}\label{subsec:free-tutte}

Write $\mathcal B_A$ for the Boolean matroid on a set $A$, in which every
subset of $A$ is independent. Although the last term of
\eqref{eq:deletion} cannot in general be expressed in terms of
$P_{M\setminus e}(q,u)$ and $P_{M/e}(q,u)$, we obtain a linear recurrence for
$Q_{M,\mathcal B_E}(q,u)$ from \cref{prop:positive-recursion} when
$N=\mathcal B_E$. When $e$ is neither
a loop nor a coloop of $M$, only the
singleton $\{e\}$ contributes to the sum in \eqref{eq:positive-recursion}.
Since $\mathcal B_E/e=\mathcal B_E\setminus e=\mathcal B_{E\setminus\{e\}}$,
the two terms involving
$Q_{M\setminus e,\mathcal B_{E\setminus\{e\}}}(q,u)$ have sum
$(1+uq)Q_{M\setminus e,\mathcal B_{E\setminus\{e\}}}(q,u)$.

\begin{proposition}\label[proposition]{prop:free-tutte}
Let $M$ be a matroid of rank $r$ on an $n$-element set $E$. Then
\begin{equation}\label{eq:free-tutte}
 Q_{M,\mathcal B_E}(q,u)=q^r(1+uq)^{n-r}
 T_M\left(q^{-1},(1+uq)^{-1}\right).
\end{equation}
\end{proposition}

\begin{proof}
Both sides equal $1$ when $E=\varnothing$. Fix $e\in E$ and write
$D=E\setminus\{e\}$. If $e$ is a loop or a coloop of $M$, then
$Q_{M,\mathcal B_E}(q,u)=Q_{M\setminus e,\mathcal B_D}(q,u)$ by
\cref{prop:positive-recursion}, since $\mathcal X_e=\varnothing$ when $e$ is
a loop of $M$.

Suppose now that $e$ is neither a loop nor a coloop of $M$. Every subset
$X\subseteq E$ is a flat of $\mathcal B_E$ of rank $|X|$. If
$X\in\mathcal X_e$ and $|X|>1$, then $e$ is a coloop of $M|X$ and
$Y=X\setminus\{e\}$ is nonempty. We have
$Q_{M|X,\mathcal B_X}(q,u)=Q_{M|Y,\mathcal B_Y}(q,u)$ because $e$ is a
coloop of $M|X$, so \eqref{eq:support} gives
\[
 \deg_q Q_{M|X,\mathcal B_X}(q,u)=\deg_q Q_{M|Y,\mathcal B_Y}(q,u)<|Y|=|X|-1
\]
and hence $T_X(u)=0$. At $X=\{e\}$ we have $T_X(u)=1$. Since
$M'/e=M\setminus e$ and
$\mathcal B_E/e=\mathcal B_E\setminus e=\mathcal B_D$,
\eqref{eq:positive-recursion} becomes
\[
 Q_{M,\mathcal B_E}(q,u)=(1+uq)Q_{M\setminus e,\mathcal B_D}(q,u)
   +qQ_{M/e,\mathcal B_D}(q,u).
\]
The right-hand side of \eqref{eq:free-tutte} satisfies the same recurrence
because $T_M(x,y)=T_{M\setminus e}(x,y)+T_{M/e}(x,y)$. Moreover,
$T_M(x,y)=yT_{M\setminus e}(x,y)$ for a loop $e$ and
$T_M(x,y)=xT_{M\setminus e}(x,y)$ for a coloop $e$ match
$Q_{M,\mathcal B_E}(q,u)=Q_{M\setminus e,\mathcal B_D}(q,u)$. The identity \eqref{eq:free-tutte}
follows by induction on $n$.
\end{proof}

Conversely, when $n$ and $r$ are fixed, we recover the entire Tutte
polynomial from $Q_{M,\mathcal B_E}(q,u)$ by
\[
 T_M(x,y)=x^ry^{n-r}Q_{M,\mathcal B_E}\left(x^{-1},x(1-y)/y\right).
\]

The columns of $(I_{a,b}(M,\mathcal B_E))$ indexed by $0$ and $n-r$ give two
$h$-vectors associated with $M$. Recall that the independence complex $\mathrm{IN}(M)$ consists of
the independent sets of $M$. The $h$-polynomial of $\mathrm{IN}(M)$ is
\[
 h_{\mathrm{IN}(M)}(q)
 =\sum_{A\in\mathrm{IN}(M)}q^{|A|}(1-q)^{r-|A|}
 =q^rT_M(q^{-1},1)=Q_{M,\mathcal B_E}(q,0)
\]
by the expansion of $T_M(x,y)$ over subsets of $E$~\cite{Bjorner} and
\eqref{eq:free-tutte}.

\begin{corollary}\label[corollary]{cor:free-columns}
Let $M$ be a loopless matroid of rank $r$ on $E$ and set $\ell=|E|-r$. Then
\[
 I_{a,0}(M,\mathcal B_E)=[q^a]h_{\mathrm{IN}(M)}(q),
 \qquad
 I_{a,\ell}(M,\mathcal B_E)=I_{a,0}(M,M)=[q^a]h_M(q)\qquad(a\ge0).
\]
\end{corollary}

\begin{proof}
Fix a linear ordering of $E$. We combine \eqref{eq:free-tutte} with the
expansion of $T_M(x,y)$ in terms of internal and external
activities~\cite{Crapo1969,GordonTraldi,Tutte1954} to
obtain
\begin{equation}\label{eq:free-activities}
 \sum_{a,b\ge0}I_{a,b}(M,\mathcal B_E)q^az^b
 =Q_{M,\mathcal B_E}(q,z/q)
 =\sum_{B\text{ basis of }M}q^{r-\iota(B)}(1+z)^{\ell-\epsilon(B)}.
\end{equation}
At $z=0$, this identity yields
$Q_{M,\mathcal B_E}(q,0)=\sum_B q^{r-\iota(B)}=q^rT_M(q^{-1},1)=h_{\mathrm{IN}(M)}(q)$.
Only bases $B$ with external activity $\epsilon(B)=0$ contribute to the
coefficient of $z^\ell$, so
$\sum_{a\ge0}I_{a,\ell}(M,\mathcal B_E)q^a=\sum_{B:\,\epsilon(B)=0}q^{r-\iota(B)}=h_M(q)=P_M(q,0)$.
\end{proof}

For example, when $M=U_{2,4}$, it follows from \eqref{eq:free-activities}
that
\[
 Q_{M,\mathcal B_E}(q,z/q)=(1+2q+3q^2)+2(1+q)^2z+(1+2q)z^2.
\]
Thus the $h$-vectors of the independence and broken circuit complexes are
$(1,2,3)$ and $(1,2,0)$, respectively.

\subsection{Valuativity}\label{sec:subdivisions}

For matroids $M$ and $N$ on $E$, we can expand the recursion for
$Q_{M,N}(q,u)$ over chains in the Boolean lattice on $E$ to study how
$P_M(q,u)$ and $Q_{M,N}(q,u)$ behave on matroid subdivisions.

Let $\mathcal P(M)\subseteq\mathbb R^E$ denote the base polytope of a
matroid $M$ on $E$, defined as the convex hull of the indicator vectors of
the bases of $M$. A function $f$ on the set of matroids with ground set $E$ is a
\emph{valuation} if every integer linear relation among the indicator
functions of the base polytopes $\mathcal P(M)$ also holds among the values
$f(M)$. In a matroid subdivision of $\mathcal P(M)$, each interior cell
contributes to $P_M(q,u)$ with a sign determined by the codimension of the
cell, and all alternating signs cancel when we pass to
$g_M(t)$.

\begin{theorem}\label[theorem]{thm:flag-valuation}
The polynomial $P_M(q,u)$ is a valuative matroid invariant. The polynomial
$Q_{M,N}(q,u)$ on a fixed ground set $E$ is valuative in $M$ and in $N$
separately, and is invariant under every permutation of $E$ applied to both
$M$ and $N$. For any matroid subdivision of $\mathcal P(M)$, let $K$
range over the matroids whose base polytopes are the interior cells of all
dimensions. Then
\[
 P_M(q,u)=\sum_K(-1)^{c(K)-c(M)}P_K(q,u)
 \qquad\text{and}\qquad
 g_M(t)=\sum_K g_K(t).
\]
If $e\in E$ is neither a loop nor a coloop of $M$, then
$\widehat P_{M,e}(q,u)=\sum_K(-1)^{c(K)-c(M)}\widehat P_{K,e}(q,u)$.
\end{theorem}

\begin{proof}
All claims follow from $P_\varnothing(q,u)=g_\varnothing(t)=1$ and
\cref{cor:boolean} when $E=\varnothing$. Assume now
that $E\ne\varnothing$. For each chain
$\mathcal A=(\varnothing=A_0\subsetneq A_1\subsetneq\cdots\subsetneq A_k=E)$
in $2^E$, set $D_0(\mathcal A;q,u)=1$ and define
\[
 D_i(\mathcal A;q,u)=
 \lowpart{w(q,u)^{\ell_M(A_i)-\ell_M(A_{i-1})}D_{i-1}(\mathcal A;q,u)}{r_N(A_i)}
 \qquad(1\le i\le k).
\]
The product of the $k$ factors
$-\mu_{2^E}(A_{i-1},A_i)=-(-1)^{|A_i\setminus A_{i-1}|}$ equals
$(-1)^{|E|-k}$. We iterate \eqref{eq:recursion} on $2^E$ to obtain
\[
 Q_{M,N}(q,u)=\sum_{\mathcal A}(-1)^{|E|-k}D_k(\mathcal A;q,u).
\]

Fix a chain $\mathcal A$, and let $K$ be one of $M$ and $N$ with the other
matroid fixed, or set $M=N=K$. In each case, $D_k(\mathcal A;q,u)$ depends
on $K$ only through $(r_K(A_1),\ldots,r_K(A_k))$ because
$\ell_K(A_i)=|A_i|-r_K(A_i)$. As a function of $K$, the polynomial $D_k(\mathcal A;q,u)$ is a
$\mathbb Z[q,u]$-linear combination of the indicator functions of the
conditions $(r_K(A_1),\ldots,r_K(A_k))=(r_1,\ldots,r_k)$. Derksen and
Fink~\cite[Proposition~5.3]{DerksenFink} proved that each
such indicator function is a valuation on matroids of fixed rank on $E$.
Since $\mathcal P(K)$ lies in the hyperplane $\sum_{e\in E}x_e=\rk(K)$, any
linear relation among the indicator functions of base polytopes holds within
each rank. Consequently, $P_M(q,u)$ is a
valuation, and $Q_{M,N}(q,u)$ is valuative in $M$ and in $N$ separately.
Every permutation of $E$ applied to both $M$ and $N$ permutes the chains
$\mathcal A$ while preserving $D_k(\mathcal A;q,u)$, so $Q_{M,N}(q,u)$ is
invariant.

For any valuation $f$, the value $f(M)$ is the signed sum of $f(K)$
over the interior cells $\mathcal P(K)$ of a matroid subdivision of
$\mathcal P(M)$~\cite[Definition~2.13 and Theorem~2.17]{FerroniSchroeter}.
The sign is
$(-1)^{\dim\mathcal P(M)-\dim\mathcal P(K)}=(-1)^{c(K)-c(M)}$ because
$\dim\mathcal P(K)=|E|-c(K)$~\cite[Section~2.3]{FerroniSchroeter}.
The formula for $P_M(q,u)$ follows.

Each matroid $K$ in the sum has the same rank as $M$ because
$\mathcal P(K)\subseteq\mathcal P(M)$ lies in the hyperplane
$\sum_{e\in E}x_e=\rk(M)$. For any point
$\mathbf x\in\operatorname{relint}\mathcal P(L)$ of the base polytope of a
matroid $L$ on $E$, the coordinate $x_e$ equals $0$ if $e$ is a loop,
equals $1$ if $e$ is a coloop, and satisfies $0<x_e<1$ otherwise. The loops
and coloops of $K$ are
precisely the loops and coloops of $M$ because
$\operatorname{relint}\mathcal P(K)\subseteq\operatorname{relint}\mathcal P(M)$. If $M$ has a loop
or a coloop, all terms in the formula for $g_M(t)$ vanish. Otherwise we
apply \eqref{eq:recovery} to the formula for $P_M(q,u)$, and the signs
cancel since $(-1)^{c(K)-c(M)}(-1)^{c(K)}=(-1)^{c(M)}$.

Finally, suppose that $e$ is neither a loop nor a coloop of $M$, so the
same holds for every matroid $K$ in the sum. The maps
$K'\mapsto P_{K'\setminus e}(q,u)$ and $K'\mapsto P_{K'/e}(q,u)$ are also
valuations on matroids with ground set $E$. Indeed, for any chain
$\varnothing=A_0\subsetneq\cdots\subsetneq A_k=E\setminus\{e\}$, the ranks
$r_{K'\setminus e}(A_i)=r_{K'}(A_i)$ and
$r_{K'/e}(A_i)=r_{K'}(A_i\cup\{e\})-r_{K'}(\{e\})$ are determined by the
chains $(A_0,\ldots,A_k,E)$ and $(\varnothing,\{e\},A_1\cup\{e\},\ldots,E)$
in $2^E$. The valuation $K'\mapsto P_{K'}(q,u)-P_{K'\setminus e}(q,u)-qP_{K'/e}(q,u)$
equals $uq\widehat P_{K',e}(q,u)$ at $M$ and at every interior cell
$\mathcal P(K)$ by \eqref{eq:deletion}, and we divide by $uq$ to obtain the
formula for $\widehat P_{M,e}(q,u)$.
\end{proof}

When $M=U_{r,n}$ with $0<r<n$, none of the matroids $K$ of the interior
cells of a matroid subdivision of $\mathcal P(M)$ has a loop or a coloop.
An interior cell $\mathcal P(K)$ of dimension $n-i$ has $c(K)=i$, and by
\eqref{eq:direct-sum} and \eqref{eq:recovery} the polynomial $g_K(t)$ is
the product of the $g$-polynomials of the $i$ connected components of $K$.
Each connected component $C$ of $K$ satisfies $g_C(0)=0$ and
$[t]g_C(t)=\beta(C)>0$ by \cref{prop:tutte} and Crapo's
theorem~\cite{Crapo1967}. Thus the lowest nonzero term of $g_K(t)$ is
$\bigl(\prod_C\beta(C)\bigr)t^i$, which has a positive coefficient. If $g_K(t)$ has nonnegative coefficients for every interior cell
$\mathcal P(K)$ of the subdivision, then each interior cell of dimension
$n-i$ contributes at least $1$ to $[t^i]g_{U_{r,n}}(t)$ in
$g_{U_{r,n}}(t)=\sum_K g_K(t)$. Hence the subdivision has at most
$[t^i]g_{U_{r,n}}(t)$ interior cells of dimension
$n-i$~\cite[Section~1]{FinkShawSpeyer}.

On the other hand, $Q_{M,N}(q,u)$ need not be preserved if we permute the
ground set of only one of the two matroids. For the pair $(M,N)$ on
$\{1,2,3\}$ at the end of \cref{subsec:positive-recursion}, $N$ is obtained
from $M$ by transposing $2$ and $3$, yet $Q_{M,N}(q,u)=1+q(1+u)$ whereas
$Q_{N,N}(q,u)=1$ by \cref{cor:boolean,cor:parallel}.

\subsection{Nonnegativity and divisibility}\label{subsec:divisibility}

The M\"obius function in the recursion on cyclic flats can take both positive
and negative values. By contrast, the right-hand side of
\eqref{eq:positive-recursion} involves only sums and products.

\begin{proof}[Proof of \cref{thm:intro-deletion}\textup{(i)}]
We induct on $|E|$. The polynomial $Q_{M,N}(q,u)$ equals $1$ when
$E=\varnothing$ and vanishes when $N$ has a loop. Assume now that
$E\ne\varnothing$ and $N$ is loopless, and fix $e\in E$. By the induction
hypothesis, $Q_{M\setminus e,N\setminus e}(q,u)$ has nonnegative
coefficients, so the claim holds when $e\in\Col(M)$. Each flat
$X\in\mathcal X_e$ in \eqref{eq:positive-recursion} satisfies
$\varnothing\subsetneq X\subsetneq E$ when $e\notin\Col(M)$. By the
induction hypothesis on $X$ and on $E\setminus X$, the polynomial $T_X(u)$
lies in $\mathbb Z_{\ge0}[u]$ and both $Q_{M/X,N/X}(q,u)$ and
$Q_{M'/X,N/X}(q,u)$ lie in $\mathbb Z_{\ge0}[q,u]$. It follows from
\eqref{eq:positive-recursion} that $Q_{M,N}(q,u)\in\mathbb Z_{\ge0}[q,u]$.
\end{proof}

We deduce from \cref{thm:intro-deletion}\textup{(i)} at $N=M$ that
$P_M(q,u)\in\mathbb Z_{\ge0}[q,u]$. Similarly,
$\widehat P_{M,e}(q,u)\in\mathbb Z_{\ge0}[q,u]$ whenever $e$ is neither a
loop nor a coloop of $M$.

Write $f_1(\mathbf z)\succeq f_2(\mathbf z)$ for polynomials
$f_1(\mathbf z)$ and $f_2(\mathbf z)$ in $\mathbf z=(z_1,\ldots,z_m)$
whenever $f_1(\mathbf z)-f_2(\mathbf z)\in\mathbb R_{\ge0}[z_1,\ldots,z_m]$.
From \eqref{eq:deletion} and \cref{thm:intro-deletion}\textup{(i)}, we obtain
\[
 P_M(q,u)\succeq P_{M\setminus e}(q,u)+qP_{M/e}(q,u)
\]
whenever $e\in E(M)$ is neither a loop nor a coloop of $M$.
More precisely, for $a,b\ge0$ we have
\[
 I_{a,b}(M)-I_{a,b}(M\setminus e)-I_{a-1,b}(M/e)
 =I_{a,b-1}(M\setminus e,M/e)\ge0,
\]
where $I_{a-1,b}(M/e)=0$ for $a=0$ and
$I_{a,b-1}(M\setminus e,M/e)=0$ for $b=0$. This identity at $b=0$ reduces to the deletion-contraction relation for
$h_M(q)$ whenever $M$ is loopless, where $I_{a-1,0}(M/e)=0$ if $M/e$ has a
loop.

If $N$ is loopless, every nonempty subset $A\subseteq E$ satisfies
$r_N(A)>0$, so $Q_{M,N}(q,-1)=1$ by \cref{prop:existence} and $1+u$ divides
$Q_{M,N}(q,u)-1$ in $\mathbb Z[q,u]$. We show by induction on $|E|$ that
the quotient also has nonnegative coefficients.

\begin{corollary}\label[corollary]{cor:algebraic-hooks}
Let $M$ and $N$ be matroids on the same ground set. If $N$ is loopless,
then $(Q_{M,N}(q,u)-1)/(1+u)$ lies in $\mathbb Z_{\ge0}[q,u]$.
\end{corollary}

\begin{proof}
We induct on $|E|$, starting from $Q_{\varnothing,\varnothing}(q,u)=1$ at
$E=\varnothing$. Assume now that $E\ne\varnothing$ and fix $e\in E$. Since
$N\setminus e$ is loopless, the induction hypothesis applies to
$Q_{M\setminus e,N\setminus e}(q,u)$ in \cref{prop:positive-recursion}, so
the claim holds when $e\in\Col(M)$. Suppose next that $e\notin\Col(M)$. For
every flat $X\in\mathcal X_e$, the contraction $N/X$ is loopless, so both
$Q_{M/X,N/X}(q,u)$ and $Q_{M'/X,N/X}(q,u)$ belong to
$1+(1+u)\mathbb Z_{\ge0}[q,u]$ by induction. Consequently,
$Q_{M/X,N/X}(q,u)+uQ_{M'/X,N/X}(q,u)$ belongs to
$(1+u)\mathbb Z_{\ge0}[q,u]$. Since
$q^{r_N(X)}T_X(u)\in\mathbb Z_{\ge0}[q,u]$ by
\cref{thm:intro-deletion}\textup{(i)}, \eqref{eq:positive-recursion} gives
$Q_{M,N}(q,u)\in 1+(1+u)\mathbb Z_{\ge0}[q,u]$.
\end{proof}

In particular, if $M$ is loopless, then
$(P_M(q,u)-1)/(1+u)\in\mathbb Z_{\ge0}[q,u]$.

\subsection{The degree in \texorpdfstring{$u$}{u}}\label{subsec:degree-u}

Because all terms on the right-hand side of \eqref{eq:positive-recursion}
have nonnegative coefficients by \cref{thm:intro-deletion}\textup{(i)},
terms of highest degree in $u$ cannot cancel. For matroids $M$ and $N$ on $E$ with $N$
loopless, we define
\begin{equation}\label{eq:dilworth-rank}
 s(M,N)=\min_{\pi}\sum_{A\in\pi}\bigl(r_M(A)+r_N(A)-1\bigr),
\end{equation}
where the minimum is taken over all partitions $\pi$ of $E$ into nonempty
blocks, with $s(M,N)=0$ when $E=\varnothing$. The minimum in
\eqref{eq:dilworth-rank} equals the rank of the diagonal Dilworth
truncation of Berget and Fink~\cite[Definition~4.1]{BergetFink}, defined as
the minimum of
$|E\setminus\bigcup_{A\in\mathcal C}A|+\sum_{A\in\mathcal C}(r_M(A)+r_N(A)-1)$
over all collections $\mathcal C$ of pairwise disjoint nonempty subsets of
$E$. Indeed, if we adjoin each element
$e\in E\setminus\bigcup_{A\in\mathcal C}A$ as a singleton block, the sum does
not increase because $r_M(\{e\})+r_N(\{e\})-1\le1$.

\begin{theorem}\label[theorem]{thm:pair-degree}
Let $M$ and $N$ be matroids on $E$ with $N$ loopless. Then
\[
 \deg_u Q_{M,N}(q,u)
 =\max\{b:I_{0,b}(M,N)>0\}
 =s(M,N)-r_M(E),
\]
and every loopless matroid $M$ of rank $r$ on $E$ satisfies
\begin{equation}\label{eq:degree-u}
 \deg_u P_M(q,u)=\min_{\pi}\sum_{A\in\pi}\bigl(2r_M(A)-1\bigr)-r.
\end{equation}
\end{theorem}

\begin{proof}
Set $f(A)=r_M(A)+r_N(A)-1$ for every nonempty subset $A\subseteq E$.
The function $f$ satisfies $f(A\cup B)+f(A\cap B)\le f(A)+f(B)$ whenever
$A,B\subseteq E$ have nonempty intersection, because $r_M$ and $r_N$ are
submodular. As in the work of Berget and Fink~\cite[Proposition~4.3]{BergetFink}, we first
show that $s=s(M,N)$ is the maximum size
of a subset $J\subseteq E$ satisfying
\begin{equation}\label{eq:feasible}
 |J\cap A|\le f(A)\qquad(\varnothing\ne A\subseteq E).
\end{equation}
Every partition $\pi$ of $E$ satisfies
$|J|=\sum_{A\in\pi}|J\cap A|\le\sum_{A\in\pi}f(A)$, so $|J|\le s$.
Conversely, let $J\subseteq E$ be a subset satisfying \eqref{eq:feasible}
of maximum size, and call a nonempty set $A\subseteq E$ tight if
$|J\cap A|=f(A)$. Every singleton $\{e\}\subseteq J$ is tight because
$1\le|J\cap\{e\}|\le f(\{e\})\le1$, and every element $e\in E\setminus J$
belongs to a tight set by maximality of $J$. If $A$ and $B$ are tight and
$A\cap B\ne\varnothing$, then \eqref{eq:feasible} gives
\[
 \begin{aligned}
 f(A)+f(B)
 &=|J\cap(A\cup B)|+|J\cap(A\cap B)|\\
 &\le f(A\cup B)+f(A\cap B)\le f(A)+f(B).
 \end{aligned}
\]
Thus both $A\cup B$ and $A\cap B$ are tight. The maximal tight sets
form a partition $\pi$ of $E$ with $\sum_{A\in\pi}f(A)=|J|$.

Set $p=r_M(E)$ and $m=s(M,N)-p$. Every basis of $M$ satisfies \eqref{eq:feasible} because
$f(A)\ge r_M(A)$ for every nonempty subset $A\subseteq E$, and hence
$m\ge0$. We prove by induction on $|E|$ that
\begin{equation}\label{eq:degree-corner}
 \deg_u Q_{M,N}(q,u)\le m\qquad\text{and}\qquad
 [q^mu^m]Q_{M,N}(q,u)>0.
\end{equation}
Both claims hold when $E=\varnothing$. If $e\in\Col(M)$ and
$J_0\subseteq E\setminus\{e\}$ satisfies \eqref{eq:feasible} on
$E\setminus\{e\}$, then $J_0\cup\{e\}$ satisfies \eqref{eq:feasible} on
$E$. Since $N$ is loopless, $f(\{e\})=1$. Every subset $A\subseteq E$ of
size at least $2$ containing $e$ satisfies
$f(A)\ge f(A\setminus\{e\})+1$ because $e$ is a coloop of $M$. Thus
$s(M\setminus e,N\setminus e)=s(M,N)-1$ and $\rk(M\setminus e)=p-1$, while
$Q_{M,N}(q,u)$ equals $Q_{M\setminus e,N\setminus e}(q,u)$ by
\cref{prop:positive-recursion}. Hence $m$ is unchanged when $e$ is deleted,
and both parts of \eqref{eq:degree-corner} follow by induction.

Assume henceforth that $\Col(M)=\varnothing$. For every element $e\in E$,
we have $\rk(M\setminus e)=p$ and
$s(M\setminus e,N\setminus e)\le s(M,N)$. Consider a summand of
\eqref{eq:positive-recursion} indexed by $X\in\mathcal X_e$, and write
$K=M/X$ and $L=M'/X=(M\setminus e)/(X\setminus\{e\})$. We claim that
\begin{equation}\label{eq:degree-split}
 s(M|X,N|X)+s(K,N/X)\le s(M|X,N|X)+s(L,N/X)\le s(M,N).
\end{equation}
Set $S=(X\cup A)\setminus\{e\}$ and
$\bar\delta_A=r_M(X\cup A)-r_M(S)=1-\mathbf 1_{\{e\in\cl_M(S)\}}$ for each
nonempty subset $A\subseteq E\setminus X$, so $\bar\delta_A=1$ precisely
when $e\in\Col(M|(X\cup A))$. Each nonempty subset
$A\subseteq E\setminus X$ satisfies
\[
 r_L(A)=r_K(A)+1-\bar\delta_A
 \qquad\text{and}\qquad
 r_L(A)+r_{N/X}(A)-1=f(X\cup A)-f(X)-\bar\delta_A
\]
because $e\in\Col(M|X)$. Thus $r_K(A)\le r_L(A)$ for every subset
$A\subseteq E\setminus X$, which gives
the first inequality in \eqref{eq:degree-split}. To prove the second inequality, we
choose subsets $J_1\subseteq X$ of size $s(M|X,N|X)$ and
$J_2\subseteq E\setminus X$ of size $s(L,N/X)$ satisfying
\eqref{eq:feasible} on $(M|X,N|X)$ and $(L,N/X)$, respectively. The union
$J_1\sqcup J_2$ satisfies \eqref{eq:feasible} on all nonempty subsets of
$X$ and of $E\setminus X$ because $r_L(A)\le r_M(A)$ and
$r_{N/X}(A)\le r_N(A)$ for every subset $A\subseteq E\setminus X$. If
$B\subseteq E$ meets both $X$ and $E\setminus X$, we take $A=B\setminus X$
in the identity for $r_L(A)+r_{N/X}(A)-1$. Because $B\cap X\ne\varnothing$, we have
\[
 |J_1\cap B|+|J_2\cap B|\le f(B\cap X)+f(B\cup X)-f(X)\le f(B)
\]
by the submodular inequality for $B$ and $X$. Thus $|J_1\sqcup J_2|\le s(M,N)$, which
establishes \eqref{eq:degree-split}. We have $\rk(L)=\rk(K)+1=p-r_M(X)+1$
because $e\in\Col(M|X)$ and $e\notin\Col(M)$. By the induction hypothesis,
$\deg_u T_X(u)\le s(M|X,N|X)-r_M(X)$, while the two summands inside
the parentheses in \eqref{eq:positive-recursion} have degrees in $u$ at
most $s(K,N/X)-\rk(K)$ and $1+s(L,N/X)-\rk(L)$. Both bounds are at most
$s(L,N/X)-\rk(K)$ by \eqref{eq:degree-split} because $\rk(L)=\rk(K)+1$. Thus the
degree in $u$ of the summand for $X$ in \eqref{eq:positive-recursion} is at
most $s(M|X,N|X)-r_M(X)+s(L,N/X)-\rk(K)\le s(M,N)-p=m$, and
$\deg_u Q_{M\setminus e,N\setminus e}(q,u)\le m$ holds by induction.

To establish the second part of \eqref{eq:degree-corner}, let
$J\subseteq E$ be a subset of size $s(M,N)$ satisfying \eqref{eq:feasible}.
If $s(M,N)<|E|$, we choose an element $e\in E\setminus J$. Then
$s(M\setminus e,N\setminus e)=s(M,N)$ and $\rk(M\setminus e)=p$, so
$[q^mu^m]Q_{M\setminus e,N\setminus e}(q,u)>0$ by induction. Since all
summands on the right-hand side of \eqref{eq:positive-recursion} have
nonnegative coefficients, it follows that $[q^mu^m]Q_{M,N}(q,u)>0$.

When $J=E$, we choose an element $e\in E$ and a flat
$X\in\mathcal X_e$ so that the term $q^{r_N(X)}uT_X(u)Q_{L,N/X}(q,u)$ in
\eqref{eq:positive-recursion} has a positive coefficient at $q^mu^m$. For every element $e\in E$, we have $f(\{e\})\ge1$ by \eqref{eq:feasible},
so $M$ is loopless and a nonempty set $X$ is tight if and only if
$f(X)=|X|$. Fix
$e\in E$ and choose $X\subseteq E$ maximal among the tight sets containing
$e$ such that $e\in\Col(M|X)$. The singleton $\{e\}$ satisfies both
conditions, whereas $E$ does not because $e\notin\Col(M)$. If there were an element $a\in\cl_N(X)\setminus X$, we would have
$|X|+1\le f(X\cup\{a\})\le f(X)+1=|X|+1$. Then
$r_M(X\cup\{a\})=r_M(X)+1$ and $e\in\Col(M|(X\cup\{a\}))$, contrary to
the maximality of $X$. Hence $X\in\mathcal L(N)$ and $X\in\mathcal X_e$.

With $e$ and $X$ fixed in this way, every nonempty subset
$A\subseteq E\setminus X$ satisfies $f(X\cup A)-f(X)\ge|A|$. In case of
equality, $X\cup A$ is tight and strictly contains $X$. Thus
$e\notin\Col(M|(X\cup A))$ by the maximality of $X$ and $\bar\delta_A=0$. We have $f(X\cup A)-f(X)\ge|A|+1\ge|A|+\bar\delta_A$ when strict inequality
holds, so in either case $r_L(A)+r_{N/X}(A)-1\ge|A|$ and hence
$s(L,N/X)=|E\setminus X|$.

Now set $h=r_N(X)$. We have $s(M|X,N|X)=|X|=r_M(X)+h-1$ as well as
$m-h=s(L,N/X)-\rk(L)\ge0$ because $J=E$ satisfies \eqref{eq:feasible} and
$X$ is tight. By the induction hypothesis on $X$ and on
$E\setminus X$, both $[u^{h-1}]T_X(u)$ and
$[q^{m-h}u^{m-h}]Q_{L,N/X}(q,u)$ are positive. Consequently,
$[q^mu^m]\bigl(q^huT_X(u)Q_{L,N/X}(q,u)\bigr)>0$. Since all summands in
\eqref{eq:positive-recursion} have nonnegative coefficients, we obtain
$[q^mu^m]Q_{M,N}(q,u)>0$.

We conclude from \eqref{eq:degree-corner} that
$m=\deg_u Q_{M,N}(q,u)=\max\{b:I_{0,b}(M,N)>0\}$, and \eqref{eq:degree-u}
follows at $N=M$.
\end{proof}

\begin{example}\label[example]{ex:u-degree}
For the uniform matroid $M=U_{r,r+\ell}$ with $r,\ell\ge1$, a block $A$
contributes $2|A|-1\ge|A|$ to the sum in $s(M,M)$ when
$|A|\le r$ and $2r-1$ when $|A|\ge r$. Thus
$s(M,M)=\min\{r+\ell,2r-1\}$ and
$\deg_u P_M(q,u)=s(M,M)-r=\min\{\ell,r-1\}$, attained by $\{E\}$ or by the
partition into singletons, in agreement with \eqref{eq:uniform-P}.

The partition $\{E\}$ and the partition into singletons can both fail
to attain the minimum in $s(M,M)$, even for a simple connected
matroid. Let $M$ be the $2$-sum of $U_{2,5}$ and $U_{3,4}$. Write $E=L\sqcup R$ with
$|L|=4$ and $|R|=3$, where $L$ and $R$ are the ground sets of the two
summands after deleting the basepoint. Then $\rk(M)=4$, and the circuits of $M$ are the $3$-element
subsets of $L$ together with all sets $R\cup X$ for $2$-element subsets
$X\subseteq L$, so $M$ is simple and connected and
$\Z(M)=\{\varnothing,L,E\}$. Both $\{E\}$ and the partition into singletons
give $7$ for the sum in $s(M,M)$, whereas the partition into $L$ and the
three singletons of $R$ gives $(2\cdot2-1)+3=6$, so $s(M,M)=6$ and
$\deg_u P_M(q,u)=6-4=2$. Indeed, $M|L\cong U_{2,4}$ and
$\ell_M(E)-\ell_M(L)=1$, so \eqref{eq:matroid-recursion} yields
\[
 P_M(q,u)=\lowpart{w(q,u)\bigl(1+2(1+u)q\bigr)}{4}
 =1+3(1+u)q+(1+u)(3+2u)(q^2+q^3).
\]
\end{example}

\section{Lorentzian polynomials and log-concavity}\label{sec:lorentzian}

For a loopless matroid $N$ on a nonempty set, we express $I_{a,b}(M,N)$ in the
Chow ring $A(N)$, prove that \eqref{eq:pair-normalized} is Lorentzian, and
deduce log-concavity inequalities for the coefficients of $Q_{M,N}(q,u)$. In \cref{subsec:chow}, we pass from the tautological classes of
$M$ to their Chern classes and use \cref{prop:positive-recursion} to prove
\cref{thm:pair-lorentzian}\textup{(i)}. From intersection numbers on the
permutohedral variety, we define a homogeneous polynomial
$\mathcal T_{M,N}(x,y,z,w)$ in \cref{subsec:mixed-pairs} and deduce
\cref{thm:pair-lorentzian}\textup{(ii)} from the results of Berget, Eur,
Spink, and Tseng~\cite{BEST}. Finally, we prove strong $u$-log-concavity and strong $q$-log-concavity for
the coefficients of $Q_{M,N}(q,u)$ in \cref{subsec:coeff-lc} and determine
the support of $P_M(q,u)$ in \cref{subsec:support}.

\subsection{A degree formula for the coefficients}\label{subsec:chow}

Let $N$ be a loopless matroid of rank $r\ge1$ on an $n$-element set $E$.
The Chow ring $A(N)$ over $\mathbb R$ is generated by classes $z_F$ of
degree one indexed by nonempty proper flats $F$ of $N$, modulo the
relations
\[
 z_Fz_G=0\quad\text{whenever $F$ and $G$ are incomparable},\qquad
 \sum_{F\ni i}z_F=\sum_{F\ni j}z_F\quad(i,j\in E).
\]
Write $\alpha=\alpha_N$ for the common value of the sums $\sum_{F\ni i}z_F$.
The ring $A(N)$
is graded in degrees $0$ through $r-1$, and the degree map
$\deg_N\colon A^{r-1}(N)\to\mathbb R$ is an isomorphism. The map $\deg_N$ takes
the value $1$ on $\alpha^{r-1}$ and on the product of the classes $z_F$ along each
maximal chain of nonempty proper flats of
$N$~\cite[Definition~5.9 and Proposition~5.10]{AHK}. We set $\deg_N(\gamma)=0$ for homogeneous elements $\gamma\in A^k(N)$ with
$k\ne r-1$, and extend $\deg_N$ coefficientwise to a map
$A(N)[q,u]\to\mathbb R[q,u]$.

To represent classes associated with a second matroid $M$ in $A(N)$, write
$\mathbf x=(x_i)_{i\in E}$ for the coordinates on $\mathbb R^E$. Each
ordering $\sigma=(\sigma_1,\ldots,\sigma_n)$ of $E$ determines a chamber
$x_{\sigma_1}\ge\cdots\ge x_{\sigma_n}$ of the braid fan. For each nonempty
proper subset $F\subsetneq E$, let $z_F(\mathbf x)$ be the piecewise linear
function that equals $x_{\sigma_j}-x_{\sigma_{j+1}}$ on the chamber of
$\sigma$ when $F=\{\sigma_1,\ldots,\sigma_j\}$ and equals $0$ otherwise.
On the chamber of $\sigma$, the functions
$z_{\{\sigma_1,\ldots,\sigma_j\}}(\mathbf x)=x_{\sigma_j}-x_{\sigma_{j+1}}$ for
$1\le j<n$ together with $\min_i x_i$ form a basis of linear forms. A
continuous piecewise polynomial on the braid fan has the same restriction to
any face from each chamber containing that face. Consequently, the coefficient
of a monomial in $\min_i x_i$ and $z_{\{\sigma_1,\ldots,\sigma_j\}}(\mathbf x)$
depends only on the chain of subsets and the exponents. Thus $\min_i x_i$ and the
functions $z_F(\mathbf x)$ generate the ring of continuous piecewise
polynomials on the braid fan, modulo the relations
$z_F(\mathbf x)z_G(\mathbf x)=0$ whenever $F$ and $G$ are incomparable.

The quotient by all global linear forms and all functions $z_F(\mathbf x)$
with $F\notin\mathcal L(N)$ is $A(N)$ because
$x_i=\min_j x_j+\sum_{F\ni i}z_F(\mathbf x)$. The image of $z_F(\mathbf x)$ for a nonempty proper flat $F$ is
$z_F$, and the image of $-\min_i x_i$ is $\alpha$. At $N=\mathcal B_E$, this
ring is the Chow ring $A(X_E)$ over $\mathbb R$, and the natural quotient map
$A(X_E)\to A(N)$ sends $z_F$ to $0$ when $F\notin\mathcal L(N)$.

Given a matroid $K$ on $E$, let $B_\sigma(K)$ denote the basis of $K$
selected by the greedy algorithm in the order $\sigma_1,\ldots,\sigma_n$. We write $\mathcal S_K$ and $\mathcal V_K$ for the tautological sub- and
quotient classes of Berget, Eur, Spink, and
Tseng~\cite[Definition~3.9]{BEST}. Their total Chern classes in $s$ are
represented on the chamber of $\sigma$ by
\[
 c(\mathcal S_K;s)=\prod_{i\in B_\sigma(K)}(1-sx_i)
 \qquad\text{and}\qquad
 c(\mathcal V_K;s)=\prod_{i\notin B_\sigma(K)}(1-sx_i).
\]
If we interchange two consecutive elements of $\sigma$ whose coordinates in
$\mathbf x$ are equal, both products remain unchanged, so
$c(\mathcal S_K;s)$ and $c(\mathcal V_K;s)$ are continuous piecewise
polynomials. We use the same
notation for these piecewise polynomials and their images in $A(N)[s]$.
Write $c(V^\vee;s)=c(V;-s)$ for $V\in\{\mathcal S_K,\mathcal V_K\}$ and set
$c_i(V)=[s^i]c(V;s)$ and $c_i(V^\vee)=[s^i]c(V^\vee;s)$. The coefficient of
$s^k$ in $\prod_{i\in E}(1-sx_i)$ is a global homogeneous polynomial of
degree $k$ in $\mathbf x$ and hence vanishes in $A(N)$ for $1\le k\le n$,
so $c(\mathcal S_K;s)c(\mathcal V_K;s)=1$ in $A(N)[s]$.

\begin{proof}[Proof of \cref{thm:pair-lorentzian}\textup{(i)}]
Write $C_K(q,u)=c(\mathcal S_K^\vee;q)c(\mathcal V_K;qu)$ for any
matroid $K$ on $E$.
We prove by induction on $(|E|,\ell_M(E))$ in lexicographic order that
\[
 Q_{M,N}(q,u)=\deg_N\!\left(\frac{C_M(q,u)}{1-\alpha}\right).
\]
Since $(1-\alpha)^{-1}=1+\alpha+\cdots+\alpha^{r-1}$ in $A(N)$,
\eqref{eq:intersection} is the coefficient of $q^{a+b}u^b$ in this
identity. If $\ell_M(E)=0$, then $M=\mathcal B_E$ and $C_M(q,u)=1$. We delete
the coloops of $M$ one by one in \cref{prop:positive-recursion} to obtain
$Q_{M,N}(q,u)=1=\deg_N(\alpha^{r-1})$.

Each summand indexed by $X$ in \eqref{eq:positive-recursion} when
$\ell_M(E)>0$ factors into a restriction to $X$ and a contraction by $X$. To obtain a corresponding factorization in $A(N)$, we
first express $\deg_N(z_X\gamma)$ for $\gamma\in A(N)$ in terms of $N|X$ and
$N/X$.

Fix a nonempty proper flat $X$ of $N$ and a continuous piecewise polynomial
$f(\mathbf x)$ on the braid fan. Consider any ordering $\sigma$ of $E$ in
which all elements of $X$ precede all elements of $E\setminus X$. We extend
$f(\mathbf x)$ from the chamber of $\sigma$ to the product of the chambers
on $X$ and on $E\setminus X$ by dropping the inequality between the last
element of $X$ and the first element of $E\setminus X$. If we add a
large constant to all coordinates in $X$, every common face of the product fan
meets the open set where $\min_{i\in X}x_i>\max_{j\notin X}x_j$ in a nonempty
relatively open subset. Hence any two such extensions agree on every common
face. The image in the tensor product of
the two Chow rings is a class $f_X\in A(N|X)\otimes A(N/X)$, and we extend
the map $f\mapsto f_X$ linearly to polynomials in $q$ and $u$. For a
nonempty proper flat $F$ of $N$, the function $z_F(\mathbf x)$ maps to
$z_F\otimes1$ if $F\subsetneq X$, to $1\otimes z_{F\setminus X}$ if
$F\supsetneq X$, and to $0$ if $F$ is incomparable with $X$. The image of
$z_X(\mathbf x)$ is represented by $\min_{i\in X}x_i-\max_{j\notin X}x_j$,
whereas global linear forms map to $0$. If $F$ is not a flat of $N$, then
$z_F(\mathbf x)$ also maps to $0$, since the flats of $N|X$ and $N/X$
correspond to the flats of $N$ contained in $X$ and containing $X$,
respectively. Let $\bar f\in A(N)$ denote the class of $f(\mathbf x)$. We
claim that
\begin{equation}\label{eq:degree-flat}
 \deg_N\bigl(z_X\bar f\bigr)
 =\bigl(\deg_{N|X}\otimes\deg_{N/X}\bigr)(f_X).
\end{equation}
Let $J_X$ be the ideal of $A(N)$ generated by the classes $z_F$ for flats
$F$ incomparable with $X$. The linear form $\bar f\mapsto\deg_N(z_X\bar f)$
factors through $A(N)/J_X$ because $z_XJ_X=0$, and
$\bar f+J_X\mapsto f_X$ is a well-defined homomorphism of graded rings
\[
 A(N)/J_X\longrightarrow A(N|X)\otimes A(N/X),\qquad
 \bar f+J_X\longmapsto f_X.
\]
In the opposite direction, we define a ring homomorphism
$\psi_X\colon A(N|X)\otimes A(N/X)\to A(N)/J_X$ sending
$z_F\otimes1$ to $z_F+J_X$ for nonempty proper flats $F\subsetneq X$ and
$1\otimes z_G$ to $z_{X\cup G}+J_X$ for nonempty proper flats $G$ of $N/X$.
The images of two incomparable flats from $N|X$ or from $N/X$ are
incomparable in $\mathcal L(N)$. The linear relations in each factor also
hold modulo $J_X$ when we compare two elements from $X$ or two elements from
$E\setminus X$ in the linear relations of $A(N)$, so $\psi_X$ is well defined.
By construction, $\psi_X$ is a right inverse to $\bar f+J_X\mapsto f_X$, and
$\psi_X$ is surjective because for $i\in X$ and
$j\notin X$ we have
\[
 z_X=-\sum_{i\in F\subsetneq X}z_F
     -\sum_{\substack{X\subsetneq F\subsetneq E\\j\notin F}}z_F
 \qquad\text{in } A(N)/J_X.
\]
Hence $\bar f+J_X\mapsto f_X$ is an isomorphism.

Both sides of \eqref{eq:degree-flat} are zero outside degree $r-2$, and in
total degree $r-2$ the tensor product $A(N|X)\otimes A(N/X)$ is concentrated in
bidegree $(r_N(X)-1,r-r_N(X)-1)$. Fix maximal chains of nonempty proper flats in
$N|X$ and in $N/X$, and let $u_1\in A^{r_N(X)-1}(N|X)$ and
$u_2\in A^{r-r_N(X)-1}(N/X)$ be the products of the corresponding generators.
The element $u_1\otimes u_2$ spans
$A^{r_N(X)-1}(N|X)\otimes A^{r-r_N(X)-1}(N/X)$, and
$(\deg_{N|X}\otimes\deg_{N/X})(u_1\otimes u_2)=1$. We lift each flat $G$ of the
second chain to $X\cup G$ and insert $X$ between the two chains to form a
maximal chain of nonempty proper flats of $N$, so
$\deg_N\bigl(z_X\psi_X(u_1\otimes u_2)\bigr)=1$ as well.

Consider the chamber of any ordering in which every element of $X$ precedes
every element of $E\setminus X$. The minimum of
$x_i$ over $i\in E$ is attained in $E\setminus X$, and the greedy algorithm
for a matroid $K$ on $E$ chooses a basis of $K|X$ followed by a basis of
$K/X$. Consequently,
\[
 (\alpha_N)_X=1\otimes\alpha_{N/X}
 \qquad\text{and}\qquad
 \bigl(C_K(q,u)\bigr)_X=C_{K|X}(q,u)\otimes C_{K/X}(q,u).
\]

Assume now that $\ell_M(E)>0$. Fix $e\in E\setminus\Col(M)$, and let $M'$,
$\mathcal X_e$, and $T_X(u)$ be as in \cref{prop:positive-recursion}. We
claim that in $A(N)[q,u]$,
\begin{equation}\label{eq:coloop-chow}
 C_M(q,u)-C_{M'}(q,u)
   =q\sum_{X\in\mathcal X_e}z_X\bigl(C_M(q,u)+uC_{M'}(q,u)\bigr).
\end{equation}
The difference $r_{M'}(F)-r_M(F)$ for any prefix $F$ of an ordering
$\sigma$ of $E$ equals $1$ if $e\in F$ and $e\in\cl_M(F\setminus\{e\})$ and
equals $0$ otherwise. This difference increases from $0$ to $1$ at a unique
position in $\sigma$ because $\cl_M$ is order-preserving and
$e\notin\Col(M)$. If $j(\sigma)$ denotes the element at that position,
then $B_\sigma(M')=B_\sigma(M)\sqcup\{j(\sigma)\}$.

Consider the piecewise linear function
\[
 \varphi(\mathbf x)=x_e-\sum_{\substack{F\subsetneq E\\e\in\Col(M|F)}}z_F(\mathbf x).
\]
The sum runs over the prefixes containing $e$ that do not contain
$j(\sigma)$ on the chamber of $\sigma$, so this sum telescopes to
$x_e-x_{j(\sigma)}$ and hence $\varphi(\mathbf x)=x_{j(\sigma)}$ on the chamber
of $\sigma$.
Consequently, $C_M(q,u)$ and $C_{M'}(q,u)$ satisfy
\[
 \bigl(1+q\varphi(\mathbf x)\bigr)C_M(q,u)
 =\bigl(1-qu\varphi(\mathbf x)\bigr)C_{M'}(q,u)
\]
on every chamber. The global coordinate $x_e$ and every function $z_F(\mathbf x)$
with $F\notin\mathcal L(N)$ vanish in $A(N)$, so the class of
$\varphi(\mathbf x)$ is $-\sum_{X\in\mathcal X_e}z_X$ and
\eqref{eq:coloop-chow} follows.

Every flat $X\in\mathcal X_e$ satisfies $M'|X=M|X$. When we apply
\eqref{eq:degree-flat} to $C_K(q,u)/(1-\alpha)$ for $K\in\{M,M'\}$, the class
$C_K(q,u)/(1-\alpha)$ maps to
$C_{M|X}(q,u)\otimes\bigl(C_{K/X}(q,u)/(1-\alpha_{N/X})\bigr)$, so
$\deg_N\bigl(z_XC_K(q,u)/(1-\alpha)\bigr)$ factors as
$\deg_{N|X}\bigl(C_{M|X}(q,u)\bigr)\,
\deg_{N/X}\bigl(C_{K/X}(q,u)/(1-\alpha_{N/X})\bigr)$. For all $j,b\ge0$, the
coefficient of $q^ju^b$ in $C_{M|X}(q,u)$ lies in $A^j(N|X)$. Since
$A^k(N|X)=0$ for $k>r_N(X)-1$ and $\deg_{N|X}$ is zero on $A^j(N|X)$ for
$j<r_N(X)-1$, we have
$[q^{r_N(X)-1}]\bigl(C_{M|X}(q,u)/(1-\alpha_{N|X})\bigr)
=[q^{r_N(X)-1}]C_{M|X}(q,u)$ and hence
$\deg_{N|X}\bigl(C_{M|X}(q,u)\bigr)
=q^{r_N(X)-1}[q^{r_N(X)-1}]Q_{M|X,N|X}(q,u)=q^{r_N(X)-1}T_X(u)$ by the
induction hypothesis on $X$. By the induction hypothesis on $E\setminus X$,
the second factor is $Q_{K/X,N/X}(q,u)$, so
\[
 \deg_N\!\left(z_X\frac{C_K(q,u)}{1-\alpha}\right)
   =q^{r_N(X)-1}T_X(u) Q_{K/X,N/X}(q,u)
 \qquad(K\in\{M,M'\}).
\]
Finally, $\ell_{M'}(E)=\ell_M(E)-1$, so the induction hypothesis for $M'$
on $E$ together with \cref{prop:positive-recursion} applied to the coloop
$e$ of $M'$ gives
\[
 \deg_N\!\left(\frac{C_{M'}(q,u)}{1-\alpha}\right)
   =Q_{M',N}(q,u)=Q_{M\setminus e,N\setminus e}(q,u).
\]
We divide \eqref{eq:coloop-chow} by $1-\alpha$ and apply $\deg_N$ to
recover \eqref{eq:positive-recursion} and complete the induction.
\end{proof}

\subsection{Intersection numbers on the permutohedral variety}\label{subsec:mixed-pairs}

Let $M$ and $N$ be matroids on an $n$-element set $E$ with $n\ge1$ and $N$
loopless, and set $r=\rk(M)$ and $d=\rk(N)-1$. We define the homogeneous polynomial
\[
 F_{M,N}(x,z,w)=x^d Q_{M,N}(z/x,w/z)
 =\sum_{\substack{a,b\ge0\\a+b\le d}}I_{a,b}(M,N)x^{d-a-b}z^aw^b,
\]
where the bound $a+b\le d$ follows from \eqref{eq:support}. Berget, Eur,
Spink, and Tseng~\cite[Theorem~A]{BEST} expressed the polynomial
\[
 t_M(x,y,z,w)=\frac{(y+z)^r(x+w)^{n-r}}{x+y}
 T_M\left(\frac{x+y}{y+z},\frac{x+y}{x+w}\right)
\]
in terms of intersection numbers on the permutohedral variety $X_E$. Here
the classes $\alpha$ and $\beta$ on $X_E$ are represented on the braid fan
by $-\min_i x_i$ and $\max_i x_i$, and
$t_M(1,0,q,qu)=Q_{M,\mathcal B_E}(q,u)$ by \eqref{eq:free-tutte}.

Set $h=n-\rk(N)$ and write $\Delta_N=c_h(\mathcal V_N)$ for the Bergman
class of $N$ on $X_E$~\cite[Theorem~C]{BEST}. Because $\Delta_N$ has weight
$1$ on maximal chains of nonempty proper flats of $N$ and $0$ elsewhere,
every class $\gamma$ of degree $d$ on $X_E$ satisfies
$\int_{X_E}\gamma\Delta_N=\deg_N(\gamma|_N)$, where $\gamma|_N$ denotes the
image of $\gamma$ in $A(N)$. We define
\[
 \mathcal T_{M,N}(x,y,z,w)=
 \sum_{i+j+a+b=d}
 \left(\int_{X_E}\alpha^i\beta^j
 c_a(\mathcal S_M^\vee)c_b(\mathcal V_M)\Delta_N\right)x^iy^jz^aw^b.
\]
For any finite set of variables, let $\mathcal N$ denote the linear
operator that divides each monomial by the product of the factorials of its
exponents.

\begin{proposition}\label[proposition]{prop:four-positive}
Let $M$ and $N$ be matroids on a nonempty set $E$ with $N$ loopless. The
polynomial $\mathcal T_{M,N}(x,y,z,w)$ has nonnegative integer coefficients
and $\mathcal N(\mathcal T_{M,N}(x,y,z,w))$ is Lorentzian. Moreover,
$\mathcal T_{M,N}(x,0,z,w)=F_{M,N}(x,z,w)$ and
$\mathcal T_{M,N}(1,0,q,qu)=Q_{M,N}(q,u)$, while
$\mathcal T_{M,\mathcal B_E}(x,y,z,w)=t_M(x,y,z,w)$.
\end{proposition}

\begin{proof}
We apply Theorem~9.13 of Berget, Eur, Spink, and Tseng~\cite{BEST} with
$M_1=M$, $M'_1=M$, and $M'_2=N$. Pushed forward to $X_E$, the homogeneous
polynomial of degree $d+h=n-1$ in that theorem is
\[
 R(x,y,z,w,s)=\sum_{i+j+a+b+k=n-1}
 \left(\int_{X_E}\alpha^i\beta^j
 c_a(\mathcal S_M^\vee)c_b(\mathcal V_M)c_k(\mathcal V_N)\right)
 x^iy^jz^aw^bs^k,
\]
and $\mathcal N(R(x,y,z,w,s))$ is Lorentzian. Since
$\Delta_N=c_h(\mathcal V_N)$ and $\partial_s^h(s^h/h!)=1$, we have
\[
 \mathcal N(\mathcal T_{M,N}(x,y,z,w))=
 \left.\partial_s^h\mathcal N(R(x,y,z,w,s))\right|_{s=0}.
\] The
Lorentzian property is preserved under $\partial_s^h$ and upon setting
$s=0$~\cite[Theorem~2.10 and Corollary~2.11]{BrandenHuh}, so
$\mathcal N(\mathcal T_{M,N}(x,y,z,w))$ is Lorentzian and the coefficients of
$\mathcal T_{M,N}(x,y,z,w)$ are nonnegative. Each factor in the integrand of $\mathcal T_{M,N}(x,y,z,w)$ is an integral
class in the Chow ring of $X_E$, so every coefficient of
$\mathcal T_{M,N}(x,y,z,w)$ is an integer. At $y=0$,
\cref{thm:pair-lorentzian}\textup{(i)} gives
$\mathcal T_{M,N}(x,0,z,w)=F_{M,N}(x,z,w)$ and hence
$\mathcal T_{M,N}(1,0,q,qu)=Q_{M,N}(q,u)$. Finally,
$\Delta_{\mathcal B_E}=1$, so $\mathcal T_{M,\mathcal B_E}(x,y,z,w)$
coincides with $t_M(x,y,z,w)$~\cite[Theorem~A]{BEST}.
\end{proof}

\begin{proof}[Proof of \cref{thm:pair-lorentzian}\textup{(ii)}]
Because $\mathcal N(\mathcal T_{M,N}(x,y,z,w))$ is Lorentzian by
\cref{prop:four-positive}, the specialization
$\mathcal N(\mathcal T_{M,N}(x,0,z,w))=\mathcal N(F_{M,N}(x,z,w))$ at $y=0$ is
Lorentzian~\cite[Theorem~2.10]{BrandenHuh}. We replace $(z,w)$ by $(y,z)$
in $\mathcal N(F_{M,N}(x,z,w))$ to obtain \eqref{eq:pair-normalized}. For each integer $j$ with
$0\le j\le d$, we apply $\partial_x^{d-j}$ to \eqref{eq:pair-normalized}
and set $x=0$. Both operations preserve the Lorentzian
property~\cite[Theorem~2.10 and Corollary~2.11]{BrandenHuh} and yield
\[
 \frac{1}{j!}\sum_{b=0}^j\binom{j}{b} I_{j-b,b}(M,N)y^{j-b}z^b.
\]
Hence $\bigl(I_{j-b,b}(M,N)\bigr)_{b=0}^j$ is log-concave with no internal
zeros~\cite[Example~2.26]{BrandenHuh}. The same argument with $y$ or $z$ in
place of $x$ establishes log-concavity without internal zeros along each
row and each column.
\end{proof}

For a nonempty loopless matroid $M$ of rank $r$ on an $n$-element set $E$,
consider columns $0$ and $n-r$ of $(I_{a,b}(M,\mathcal B_E))$ for
$0\le a\le r$, where $I_{a,b}(M,\mathcal B_E)=0$ when $a+b\ge n$. These two columns are the $h$-vectors of $\mathrm{IN}(M)$ and
$\mathrm{BC}(M)$ by \cref{cor:free-columns}. The two columns coincide when
$r=n$, and $h_{\mathrm{IN}(M)}(q)=h_M(q)=1$. Thus
\cref{thm:pair-lorentzian}\textup{(ii)} implies
that the $h$-vectors of $\mathrm{IN}(M)$ and $\mathrm{BC}(M)$ are
log-concave with no internal zeros.

\subsection{Log-concavity inequalities for the coefficients}\label{subsec:coeff-lc}

To study truncations and free extensions in
\cref{subsec:free-extensions}, we show that the column sums of
$(I_{a,b}(M,N))$ form a log-concave sequence with no internal zeros.
Log-concavity of each column alone does not imply that the sequence of
column sums is log-concave.

As in the work of Br\"and\'en, Leake, and
Pak~\cite[Section~4.3]{BrandenLeakePak}, a homogeneous polynomial in
$z_1,\ldots,z_k$ is called \emph{denormalized Lorentzian} if the polynomial
obtained by dividing each monomial $z_1^{a_1}\cdots z_k^{a_k}$ by
$a_1!\cdots a_k!$ is Lorentzian. The set of denormalized Lorentzian polynomials is
preserved when two variables are identified~\cite[Lemma~4.8]{BrandenLeakePak},
so the column sums of $(I_{a,b}(M,N))$ are log-concave. In the notation of
\cref{subsec:divisibility}, a sequence $(f_i(q))_{i\ge0}$ in $\mathbb R[q]$ is
strongly $q$-log-concave~\cite{Sagan1992} when
$f_i(q)f_j(q)\succeq f_{i-1}(q)f_{j+1}(q)$ for all $1\le i\le j$.

\begin{lemma}\label[lemma]{lem:dl-coefficientwise-lc}
Let $\mathbf z=(z_1,\ldots,z_m)$ be a tuple of variables, and suppose that
$H(x,\mathbf z)=\sum_{i=0}^d x^i h_i(\mathbf z)$ is a denormalized Lorentzian
polynomial of total degree $d\ge0$, with $h_k(\mathbf z)=0$ for $k<0$ or
$k>d$. Then
$h_i(\mathbf z)h_j(\mathbf z)\succeq h_{i-1}(\mathbf z)h_{j+1}(\mathbf z)$
for all integers $i\le j$.
\end{lemma}

\begin{proof}
The right-hand side vanishes when $i\le0$ or $j\ge d$, so we fix
$1\le i\le j\le d-1$ and set $k=i+j$. For any tuple
$\gamma=(\gamma_1,\ldots,\gamma_m)\in\mathbb Z_{\ge0}^m$ with
$\sum_s\gamma_s=2d-k$, write $\mathbf z^\gamma=\prod_s z_s^{\gamma_s}$ and
expand
\[
 [\mathbf z^\gamma]\bigl(H(X,\mathbf z)H(Y,\mathbf z)\bigr)
   =\sum_{p=0}^k f_p X^pY^{k-p}.
\]
Then $f_i=[\mathbf z^\gamma]\bigl(h_i(\mathbf z)h_j(\mathbf z)\bigr)$ and
$f_{i-1}=[\mathbf z^\gamma]\bigl(h_{i-1}(\mathbf z)h_{j+1}(\mathbf z)\bigr)$.
The product $H(X,\mathbf z)H(Y,\mathbf z)$ is denormalized
Lorentzian~\cite[Corollary~3.8]{BrandenHuh}. We divide each monomial of
this product by the factorials of its exponents, apply
$\partial_{z_1}^{\gamma_1}\cdots\partial_{z_m}^{\gamma_m}$, and set
$\mathbf z=0$ to obtain the Lorentzian polynomial
$\frac{1}{k!}\sum_{p=0}^k\binom{k}{p}f_pX^pY^{k-p}$~\cite[Lemma~4.7]{BrandenLeakePak}.
If this polynomial is nonzero, then $(f_p)_{p=0}^k$ is log-concave with no
internal zeros~\cite[Example~2.26]{BrandenHuh}. The sequence $(f_p)_{p=0}^k$ is nondecreasing for $p\le k/2$ because
$f_p=f_{k-p}$ for $0\le p\le k$. Because $i\le j$ implies $i\le k/2$, we obtain
\[
 [\mathbf z^\gamma]\bigl(h_i(\mathbf z)h_j(\mathbf z)\bigr)
   =f_i\ge f_{i-1}
   =[\mathbf z^\gamma]\bigl(h_{i-1}(\mathbf z)h_{j+1}(\mathbf z)\bigr),
\]
with equality when all $f_p$ vanish.
\end{proof}

We apply \cref{lem:dl-coefficientwise-lc} to
$x^{\rk(N)-1}Q_{M,N}(y/x,z/y)$ to compare the coefficients of
$Q_{M,N}(q,u)$ in powers of $q$ and in powers of $u$.

\begin{corollary}\label[corollary]{cor:pair-specialization-lc}
Let $M$ and $N$ be matroids on a nonempty set $E$ with $N$ loopless and
$\rk(N)=r$. Define $A_j(u)=[q^j]Q_{M,N}(q,u)$ and
$B_b(q)=[u^b]Q_{M,N}(q,u)$ for $0\le j,b\le r-1$, and set
$A_k(u)=0$ and $B_k(q)=0$ outside this range. Then
\[
 A_i(u)A_j(u)\succeq A_{i-1}(u)A_{j+1}(u)
 \qquad\text{and}\qquad
 B_i(q)B_j(q)\succeq B_{i-1}(q)B_{j+1}(q)\qquad(i\le j),
\]
so $(A_i(u))_{i\ge0}$ is strongly $u$-log-concave and $(B_i(q))_{i\ge0}$ is
strongly $q$-log-concave. In particular, for all real numbers $u_0,\lambda\ge0$, the coefficients in
$q$ of $Q_{M,N}(q,u_0)$ and the coefficients in $u$ of
$Q_{M,N}(\lambda,u)$ are nonnegative and form log-concave sequences with no
internal zeros.
\end{corollary}

\begin{proof}
By \cref{thm:pair-lorentzian}\textup{(ii)}, the polynomial
\[
 H(x,y,z)=\sum_{\substack{a,b\ge0\\a+b<r}}I_{a,b}(M,N)x^{r-1-a-b}y^az^b
\]
is denormalized Lorentzian. From $H(1,q,qu)=Q_{M,N}(q,u)$, we obtain
\[
 A_j(u)=[x^{r-1-j}]H(x,1,u)
 \qquad\text{and}\qquad
 B_b(q)=q^b[z^b]H(1,q,z).
\]
The right-hand sides of both inequalities are zero if $i\le0$ or
$j\ge r-1$. We apply \cref{lem:dl-coefficientwise-lc} in $x$ for
$1\le i\le j\le r-2$, set $(y,z)=(1,u)$, and reverse the indices to get
the inequality for $A_i(u)A_j(u)$. Similarly, we apply
\cref{lem:dl-coefficientwise-lc} in $z$ at $(x,y)=(1,q)$ and multiply both
sides by $q^{i+j}$ to deduce the inequality for $B_i(q)B_j(q)$.

Let $(a_k)$ be either $(A_k(u_0))$ or $(B_k(\lambda))$. The terms $a_k$ are
nonnegative and satisfy $a_i a_j\ge a_{i-1}a_{j+1}$ for $i\le j$. If
$a_p>0$ and $a_t>0$ with $t\ge p+2$, then the inequality for $i=p+1$ and
$j=t-1$ gives $a_{p+1}a_{t-1}\ge a_pa_t>0$. Hence there are no internal
zeros.
\end{proof}

The normalization in \eqref{eq:pair-normalized} is essential for the
Lorentzian property.
For $M=N=U_{3,4}$, \eqref{eq:uniform-P} gives
$P_M(q,u)=1+(1+u)(q+q^2)$. In the notation of the preceding proof,
$H(x,y,0)=x^2+xy+y^2$. The Hessian of $H(x,y,0)$ has eigenvalues $3$ and $1$, so
$H(x,y,z)$ is not Lorentzian. We divide each monomial $x^iy^a$ by $i!\,a!$
to obtain $(x+y)^2/2$, which is Lorentzian.

Let $M$ be a loopless matroid of rank $r\ge1$, take $N=M$, and write
$h_j=[q^j]h_M(q)$. Every coefficient of $A_j(u)^2-A_{j-1}(u)A_{j+1}(u)$ is
nonnegative by \cref{cor:pair-specialization-lc}. From the constant and
linear terms in $u$, we obtain $h_j^2\ge h_{j-1}h_{j+1}$ and
\[
 2h_j I_{j-1,1}(M)\ge h_{j-1}I_{j,1}(M)+h_{j+1}I_{j-2,1}(M)
 \qquad(1\le j\le r-2),
\]
where $I_{-1,1}(M)=0$.

\subsection{The support of \texorpdfstring{$P_M(q,u)$}{P\_M(q,u)}}\label{subsec:support}

For a nonempty loopless matroid $M$, we combine
\eqref{eq:degree-components} and \eqref{eq:degree-u} with M-convexity to
determine all monomials appearing with a positive coefficient in
$P_M(q,u)$.

\begin{proposition}\label[proposition]{prop:support}
Let $M$ be a nonempty loopless matroid of rank $r$, and set
$d_q=\deg_q P_M(q,u)=r-c(M)$ and $m=\deg_u P_M(q,u)$. We have
\[
 [q^ju^b]P_M(q,u)>0
 \quad\Longleftrightarrow\quad
 0\le j\le d_q\quad\text{and}\quad 0\le b\le\min\{j,m\}
\]
for all integers $j,b\ge0$.
\end{proposition}

\begin{proof}
The forward implication follows from \eqref{eq:support} together with
\eqref{eq:degree-components} and \eqref{eq:degree-u}. Conversely, take
$N=M$ in \eqref{eq:pair-normalized} and define
\[
 S=\bigl\{(d_q-a-b,a,b)\in\mathbb Z_{\ge0}^3:I_{a,b}(M)>0\bigr\},
\]
obtained from the support of \eqref{eq:pair-normalized} by subtracting
$c(M)-1=(r-1)-d_q$ from the first coordinate. The support of any Lorentzian
polynomial is M-convex~\cite[Theorem~2.25]{BrandenHuh}, and M-convexity is
preserved under translation, so $S$ is M-convex by
\cref{thm:pair-lorentzian}\textup{(ii)}. Whenever $\mathbf a,\mathbf b\in S$ satisfy
$a_i>b_i$, there exists an index $k$ with $a_k<b_k$ and
$\mathbf a-\mathbf e_i+\mathbf e_k\in S$, where
$\mathbf e_1,\mathbf e_2,\mathbf e_3$ are the standard basis vectors.

The set $S$ contains the three points $(d_q,0,0)$, $(0,d_q,0)$, and
$(d_q-m,0,m)$. Indeed, $(d_q,0,0)\in S$ because $P_M(0,0)=1$, while
$[q^{d_q}]P_M(q,0)=[q^{d_q}]h_M(q)>0$ by
\cref{prop:tutte,cor:degree-components} and hence $(0,d_q,0)\in S$.
Moreover, $(d_q-m,0,m)\in S$ by \cref{thm:pair-degree}.

We apply the exchange property of $S$ from $(d_q-m,0,m)$ toward $(d_q,0,0)$ to
obtain $(d_q-b,0,b)\in S$ for $0\le b\le m$. Fix an integer $b$ with
$0\le b\le m$. In any step from $(d_q-a-b,a,b)$ toward $(0,d_q,0)$ that
decreases the first coordinate by $1$, the third coordinate cannot
increase, so the second coordinate increases by $1$. It follows by
induction on $a$ that $(d_q-a-b,a,b)\in S$ for $0\le a\le d_q-b$. With $j=a+b$, these triples give all pairs $(j,b)$ with
$0\le j\le d_q$ and $0\le b\le\min\{j,m\}$.
\end{proof}

\section{Applications to Speyer's \texorpdfstring{$g$}{g}-polynomial}\label{sec:applications}

We now apply the preceding results to Speyer's $g$-polynomial. At
$(q,u)=(-t^{-1},t)$, we obtain a deletion-contraction formula for $g_M(t)$
from \eqref{eq:deletion}. From
\cref{thm:pair-lorentzian}\textup{(ii)} and
\cref{cor:pair-specialization-lc}, we prove
\cref{thm:proper-truncations} and bound $|[t^k]g_M(t)|$ for
$1\le k\le\rk(M)$ in terms of row $\rk(M)-k$ of $(I_{a,b}(M))$. We conclude in
\cref{subsec:complete-graphs} by deriving a differential recurrence for
$P_{M(K_n)}(q,u)$ on the partition lattice to prove Panzer's conjectured
recurrence and a formula for the coefficients of $g_{M(K_n)}(t)$.

\subsection{Deletion and contraction for \texorpdfstring{$g_M(t)$}{g\_M(t)}}\label{subsec:g-deletion}

Even when $M$ has no coloops, the deletion $M\setminus e$ may have coloops.
To account for coloops at $(q,u)=(-t^{-1},t)$, write
$\bar K=K\setminus\Col(K)$ for any matroid $K$. Then
\begin{equation}\label{eq:signed-specialization}
 (-t)^{\rk(K)}P_K(-t^{-1},t)
   =(-1)^{c(K)}t^{|\Col(K)|}g_{\bar K}(t).
\end{equation}
Both sides are zero when $K$ has a loop. For any loopless matroid $K$ and
any coloop $f\in\Col(K)$, we have
$P_K(q,u)=P_{K\setminus f}(q,u)$, $\rk(K)=\rk(K\setminus f)+1$, and
$c(K)=c(K\setminus f)+1$. Once all
coloops are deleted, \eqref{eq:signed-specialization} reduces to
\eqref{eq:recovery} if $\bar K\ne\varnothing$ and to
$P_\varnothing(q,u)=g_\varnothing(t)=1$ if $\bar K=\varnothing$.

\begin{corollary}\label[corollary]{cor:g-deletion}
Let $M$ be a matroid of rank $r$ without loops or coloops, and fix
$e\in E(M)$. Write $D=M\setminus e$, $C=M/e$, $\bar D=D\setminus\Col(D)$,
and $\kappa=|\Col(D)|$. Set
\[
 \widehat g_{M,e}(t)=(-1)^{c(M)}(-t)^{r-1}\widehat P_{M,e}(-t^{-1},t).
\]
Then $\widehat g_{M,e}(t)\in t\mathbb Z[t]$ and
\begin{equation}\label{eq:g-deletion}
 g_M(t)=(-1)^{c(D)-c(M)}t^\kappa g_{\bar D}(t)
        +(-1)^{c(C)-c(M)}g_C(t)+t\widehat g_{M,e}(t).
\end{equation}
If $M$, $M\setminus e$, and $M/e$ are all connected and have neither
loops nor coloops, then
\[
 g_M(t)=g_{M\setminus e}(t)+g_{M/e}(t)+t\widehat g_{M,e}(t)
       =g_{M\setminus e}(t)+g_{M/e}(t)+(-t)^r Q_{M\setminus e,M/e}(-t^{-1},t).
\]
\end{corollary}

\begin{proof}
By \cref{cor:parallel}, $\widehat P_{M,e}(q,u)$ is either zero or of degree
at most $r-2$ in $q$, so $\widehat g_{M,e}(t)\in t\mathbb Z[t]$. Here
$\rk(D)=r$ and $\rk(C)=r-1$, and $C$ has no coloops because its dual
$C^*=M^*\setminus e$ is loopless. We set $(q,u)=(-t^{-1},t)$ in
\eqref{eq:deletion} and multiply by $(-1)^{c(M)}(-t)^r$. The first two terms on the right-hand side equal the first two terms of
\eqref{eq:g-deletion} by \eqref{eq:signed-specialization} applied to $D$
and to $C$, and the third term equals $t\widehat g_{M,e}(t)$ because
$uq=-1$.
\end{proof}

For example, take $M=U_{2,3}$. Then $D$ consists of two coloops, so
$\kappa=c(D)=2$ and $\bar D=\varnothing$, while $C=U_{1,2}$. Since
$\widehat P_{M,e}(q,u)=1$ and $\widehat g_{M,e}(t)=t$,
\eqref{eq:g-deletion} gives $g_M(t)=-t^2+t+t^2=t$. Thus $g_M(t)$ and
$\widehat g_{M,e}(t)$ coincide even though $P_M(q,u)=1+(1+u)q$ differs from
$\widehat P_{M,e}(q,u)$.

When $M$, $M\setminus e$, and $M/e$ are all connected, the third term of
\eqref{eq:g-deletion} can be expressed in terms of $g$-polynomials in
several classes of matroids. For a paving matroid $M$ of rank $r\ge3$,
Wang~\cite[Proposition~2.5]{WangPaving} expressed $t\widehat g_{M,e}(t)$ in
terms of uniform matroids and hyperplanes of size at least $r$ containing
$e$. Independently, for a split matroid $M$ of rank $r$ with $|E|\ge4$,
Gao and Xie~\cite[Theorem~1.2]{GaoXieSplit} constructed for each element
$f\in E\setminus\{e\}$ a connected split matroid $N_{e,f}$ of rank $r-1$ on
$E\setminus\{e,f\}$ satisfying $\widehat g_{M,e}(t)=g_{N_{e,f}}(t)$.
For paving matroids of rank at least $3$, Gao and
Xie~\cite[Section~6.3]{GaoXieSplit} recovered the formula of
Wang~\cite[Proposition~2.5]{WangPaving}.

To illustrate \eqref{eq:g-deletion}, take $M=M(K_4)$ and fix an edge $e$ of
$K_4$. Here $M$ has rank $3$ and is both graphic and paving. The four
triangles of $K_4$ are the only proper nonempty cyclic flats of $M$, so
\eqref{eq:matroid-recursion} yields
\[
 \begin{aligned}
 P_M(q,u)&=\lowpart{4w(q,u)^2\bigl(1+(1+u)q\bigr)-3w(q,u)^3}{3}\\
         &=1+3(1+u)q+(2+5u+3u^2)q^2.
 \end{aligned}
\]
Both $D=M\setminus e$ and $C=M/e$ are connected. The only proper nonempty
cyclic flats of $D$ are two triangles, so \eqref{eq:matroid-recursion}
gives
\[
 P_D(q,u)=\lowpart{2w(q,u)\bigl(1+(1+u)q\bigr)-w(q,u)^2}{3}
         =\bigl(1+(1+u)q\bigr)^2.
\]
Since $\operatorname{si}(C)\cong U_{2,3}$, we have
$P_C(q,u)=1+(1+u)q$ by \cref{cor:parallel}. It follows from \eqref{eq:deletion} that
$\widehat P_{M,e}(q,u)=1+2(1+u)q=P_{U_{2,4}}(q,u)$, and hence
$\widehat g_{M,e}(t)=2t+t^2=g_{U_{2,4}}(t)$.

\subsection{Proper truncations and free extensions}\label{subsec:free-extensions}

To prove \cref{thm:proper-truncations}, we first determine the effect on
$Q_{A,B}(q,u)$ of truncating only the second matroid $B$.

\begin{lemma}\label[lemma]{lem:second-truncation}
Let $A$ and $B$ be matroids on a common ground set $E$. Then
\begin{equation}\label{eq:second-truncation}
 Q_{A,\Tr_k(B)}(q,u)=\lowpart{Q_{A,B}(q,u)}{k}\qquad(1\le k\le\rk(B)).
\end{equation}
\end{lemma}

\begin{proof}
If $B$ has a loop $e$, then $r_{\Tr_k(B)}(\{e\})=\min\{k,0\}=0$, so $e$ is
also a loop of $\Tr_k(B)$ and both sides of \eqref{eq:second-truncation}
vanish by \cref{lem:fixed-points}\textup{(ii)}. Assume now that $B$ is
loopless, and let $p_S(q,u)$ be the polynomial on
$[\varnothing,S]\subseteq 2^E$ in the recursion for $Q_{A,B}(q,u)$. For every
nonempty subset $S\subseteq E$, we have $\deg_q p_S(q,u)<r_B(S)$ and
\[
 \sum_{T\subseteq S}(-1)^{|S\setminus T|}
 w(q,u)^{\ell_A(S)-\ell_A(T)}p_T(q,u)\equiv0\pmod{q^{r_B(S)}}
\]
by \eqref{eq:general-vanishing}. Because $w(q,u)$ has no negative powers of
$q$, we may replace each polynomial $p_T(q,u)$ by $\lowpart{p_T(q,u)}{k}$ after
reducing modulo $q^{\min\{k,r_B(S)\}}$. Since $\lowpart{p_\varnothing(q,u)}{k}=1$
and $\deg_q\lowpart{p_S(q,u)}{k}<\min\{k,r_B(S)\}=r_{\Tr_k(B)}(S)$ for
every nonempty subset $S\subseteq E$, \eqref{eq:second-truncation} holds by
uniqueness in \cref{prop:existence}.
\end{proof}

We express $g_{\Tr_k(M)}(t)$ for $1\le k<\rk(M)$ and $g_{M+e}(t)$ in terms of
$Q_{M,N}(q,u)$ and $P_M(q,u)$ and determine their degrees in terms of
$s(M,M)$ from \eqref{eq:dilworth-rank}.

\begin{proposition}\label[proposition]{prop:truncation-identities}
Let $M$ be a nonempty loopless matroid of rank $r$ on $E$, and write
$M_k=\Tr_k(M)$ for $1\le k\le r$.
\begin{enumerate}
\renewcommand{\labelenumi}{\textup{(\roman{enumi})}}
\item For $1\le k<r$, the truncation $M_k$ is connected and has neither loops
nor coloops, with $\deg g_{M_k}(t)=\min\{k,s(M,M)-k\}$ and
\[
 \frac{g_{M_k}(t)}{t}
 =\sum_{\ell=0}^{k-1}[q^\ell]P_{M_{k+1}}(q,t)
 =Q_{M_{k+1},M_k}(1,t).
\]
\item The free extension $M+e=\Tr_r(M\oplus U_{1,1})$ of $M$ by a new element
$e$ satisfies $\deg g_{M+e}(t)=1+s(M,M)-r$ and
\[
 P_{M+e}(q,u)=\lowpart{w(q,u)P_M(q,u)}{r},
 \qquad
 g_{M+e}(t)=tP_M(1,t).
\]
\end{enumerate}
\end{proposition}

\begin{proof}
For \textup{(i)}, set $L=M_{k+1}$ and $K=M_k=\Tr_k(L)$, so $\rk(L)=k+1\ge2$ and
$|E|\ge2$. Both $L$ and $K$ are loopless. Let $x$ and $y$ be distinct elements
of $E$. If $r_L(\{x,y\})=1$, then $\{x,y\}$ is a circuit of $L$ and remains a
circuit of $K$. Otherwise $\{x,y\}$ is independent in $L$ and extends to a
basis $B_0$ of $L$ of size $k+1$, which becomes a circuit of $K$. Thus any two
distinct elements of $E$ lie in a common circuit of $K$, so $K$ is connected
and has neither loops nor coloops. Because $c(K)=1$ and $\deg_q P_K(q,t)<k$,
\eqref{eq:Panzer-coefficients}, \eqref{eq:Panzer-normalization}, and
\cref{prop:iterated-truncation} applied to $K=\Tr_k(L)$ yield
\[
 \frac{g_K(t)}{t}
 =[q^{k-1}]\frac{P_K(q,t)}{1+tq}
 =[q^{k-1}]\frac{w(q,t)P_L(q,t)}{1+tq}
 =[q^{k-1}]\frac{P_L(q,t)}{1-q}.
\]
The last expression equals $\sum_{\ell=0}^{k-1}[q^\ell]P_L(q,t)$, which equals
$Q_{L,K}(1,t)$ by \cref{cor:boolean,lem:second-truncation}.
Since $Q_{L,K}(q,t)$ has nonnegative coefficients by
\cref{thm:intro-deletion}\textup{(i)}, $Q_{L,K}(1,t)$ has the same degree in
$t$ as $Q_{L,K}(q,t)$, and $Q_{L,K}(0,t)=1$ gives $[t]g_K(t)\ge1$. By
\cref{thm:pair-degree}, we obtain
\[
 \deg g_K(t)=1+s(L,K)-\rk(L)=s(L,K)-k.
\]
The partition $\{E\}$ gives $s(L,K)\le(k+1)+k-1=2k$, while $r_L(A)\le r_M(A)$
and $r_K(A)\le r_M(A)$ on every block $A$ give $s(L,K)\le s(M,M)$. Conversely,
let $\pi$ be any partition of $E$ into nonempty blocks. Each block $A\in\pi$
satisfies $r_L(A)+r_K(A)-1\ge1$ because $M$ is loopless. If some block
$A_0\in\pi$ satisfies $r_M(A_0)\ge k+1$, then $A_0$ alone contributes $2k$ to
the sum for $(L,K)$. Otherwise $r_M(A)\le k$ for every block $A\in\pi$, so
$r_L(A)=r_K(A)=r_M(A)$ and the sums for $(L,K)$ and $(M,M)$ coincide. Hence
$s(L,K)=\min\{2k,s(M,M)\}$ and $\deg g_K(t)=\min\{k,s(M,M)-k\}$.

For \textup{(ii)}, set $L'=M\oplus U_{1,1}$ on $E\sqcup\{e\}$, so $\rk(L')=r+1$
and $P_{L'}(q,u)=P_M(q,u)$ because $e$ is a coloop of $L'$. At rank $r$, we
obtain $P_{M+e}(q,u)=\lowpart{w(q,u)P_M(q,u)}{r}$ from
\eqref{eq:iterated-truncation} applied to $L'$. Since $\deg_q P_M(q,t)<r$, we
obtain $g_{M+e}(t)=tP_M(1,t)$ from \textup{(i)} applied to $L'$ at $k=r$. If a
block $A\subseteq E\sqcup\{e\}$ properly contains $\{e\}$, then
$\bigl(2r_{L'}(A\setminus\{e\})-1\bigr)+\bigl(2r_{L'}(\{e\})-1\bigr)
=2r_{L'}(A)-2$, so $\{e\}$ is a singleton block in an optimal partition for
$s(L',L')$ and $s(L',L')=s(M,M)+1$. Because the partition $\{E\}$ gives
$s(M,M)\le 2r-1$, we have $1+s(M,M)-r\le r$, and \textup{(i)} applied to $L'$
at $k=r$ gives $\deg g_{M+e}(t)=\min\{r,s(L',L')-r\}=1+s(M,M)-r$.
\end{proof}

\begin{proof}[Proof of \cref{thm:proper-truncations}]
For \textup{(i)}, write $L=\Tr_{k+1}(M)$ and $K=\Tr_k(M)$. Since $L$ and $K$ are loopless matroids, we combine
\cref{prop:truncation-identities}\textup{(i)} with
\cref{cor:pair-specialization-lc} at $\lambda=1$ to conclude that the
coefficients of $g_K(t)$ are nonnegative and form a log-concave sequence with
no internal zeros. Part~\textup{(ii)} follows from \textup{(i)} applied to
$M\oplus U_{1,1}$ at $k=r$.
\end{proof}

In both parts of \cref{thm:proper-truncations}, the coefficient of $t$ is
positive and there are no internal zeros, so $[t^j]g_{\Tr_k(M)}(t)>0$ for
$1\le j\le\deg g_{\Tr_k(M)}(t)$ and $[t^j]g_{M+e}(t)>0$ for
$1\le j\le 1+s(M,M)-r$ by \cref{prop:truncation-identities}.
For example, when $M=M(K_4)$, the formula for $P_M(q,u)$ in
\cref{subsec:g-deletion} gives $g_{M+e}(t)=tP_M(1,t)=6t+8t^2+3t^3$.

\Needspace{10\baselineskip}
\subsection{Bounds on the coefficients of \texorpdfstring{$g_M(t)$}{g\_M(t)}}\label{subsec:row-bounds}

Whereas the coefficients of $g_{M+e}(t)/t$ are the sums along the columns
of $(I_{a,b}(M))$, the coefficients of $g_M(t)$ are alternating sums along
the rows. Let $M$ be a nonempty matroid of rank $r$ without loops or
coloops. Each monomial $q^{a+b}u^b$ of $P_M(q,u)$ contributes
$(-t)^r(-t^{-1})^{a+b}t^b=(-1)^{r+a+b}t^{r-a}$ to the left-hand side of
\eqref{eq:recovery}, so the power of $t$ depends only on $a$ while the sign
is $(-1)^{r+a+b}$. It follows from \eqref{eq:array} that
\begin{equation}\label{eq:speyer-coeff}
 [t^k]g_M(t)=(-1)^{c(M)+k}
 \sum_{b=0}^{k-1}(-1)^b I_{r-k,b}(M)
 \qquad(1\le k\le r).
\end{equation}

At $k=r$, we see from \eqref{eq:speyer-coeff} that the $\omega$-invariant
$\omega(M)=[t^r]g_M(t)$ of Fink, Shaw, and
Speyer~\cite{FinkShawSpeyer} is an alternating sum in row
$0$ of $(I_{a,b}(M))$. Fink, Shaw, and
Speyer~\cite[Theorem~1.5]{FinkShawSpeyer} proved that all coefficients of
$g_M(t)$ are nonnegative if $M/F$ is connected for every proper flat $F$ of
$M$ and $\omega(N)\ge0$ for every minor $N$ of $M$. Berget and
Fink~\cite[Theorem~E]{BergetFink} proved $\omega(M)\ge0$ for all
matroids, and Eur, Fink, and Larson~\cite[Corollary~1.2]{EurFinkLarson} gave
another proof of $\omega(M)\ge0$ for loopless matroids. When $M$ is a loopless matroid of rank $r$ and $1\le k<r$, every proper flat
$F$ of $M_k=\Tr_k(M)$ satisfies $r_M(F)=r_{M_k}(F)<k$ and
$M_k/F=\Tr_{k-r_M(F)}(M/F)$. Thus $M_k/F$ is connected, and the preceding two
theorems give another proof that $g_{M_k}(t)$ has nonnegative coefficients.

The alternating sum of a nonnegative unimodal sequence is bounded in
absolute value by the maximum entry of the sequence. We apply this
observation to each row of $(I_{a,b}(M))$ in \eqref{eq:array}.

\begin{corollary}\label[corollary]{cor:row-bound}
Let $M$ be a nonempty matroid of rank $r$ without loops or coloops. Then
\[
 \bigl|[t^k]g_M(t)\bigr|\le\max_{0\le b<k} I_{r-k,b}(M)\qquad(1\le k\le r).
\]
In particular, $|\omega(M)|\le\max_{0\le b<r}I_{0,b}(M)$.
\end{corollary}

\begin{proof}
Write $a_b=I_{r-k,b}(M)$ for $0\le b<k$ and $L=\max_b a_b$.
The nonnegative integers $a_b$ form a log-concave sequence with no internal
zeros by \cref{thm:pair-lorentzian}\textup{(ii)} and hence are unimodal.
For each integer $j$ with $1\le j\le L$, the indices $b$ satisfying
$a_b\ge j$ form an interval. The sum of $(-1)^b$ over each interval is $0$
or $\pm1$, so
\[
 \left|\sum_{b=0}^{k-1}(-1)^ba_b\right|
 =\left|\sum_{j=1}^{L}\ \sum_{\substack{0\le b<k\\a_b\ge j}}(-1)^b\right|
 \le L.
\]
We apply \eqref{eq:speyer-coeff} and take $k=r$ for $\omega(M)$.
\end{proof}

For $M=M(K_4)$, row $0$ of $(I_{a,b}(M))$ has entries $(1,3,3)$ by the
computation in \cref{subsec:g-deletion}, so \cref{cor:row-bound} gives
$|\omega(M)|\le3$ while $\omega(M)=1-3+3=1$ by \eqref{eq:speyer-coeff}.

\subsection{Complete graphs and Panzer's conjecture}\label{subsec:complete-graphs}

On the basis of computations through $n=40$,
Panzer~\cite[Conjecture~4.8]{Panzer} conjectured a differential recurrence
for the $g$-polynomials of the cycle matroids of complete graphs. The Ward number $W(i,k)$
counts partitions of an $(i+k)$-element set into $k$ blocks of size at
least two~\cite{ElveyPriceSokal}, with $W(0,0)=1$. We establish Panzer's
recurrence together with an explicit formula for the coefficients of
$g_{M(K_n)}(t)$ in terms of Ward numbers.

\begin{theorem}\label[theorem]{thm:complete}
Let $g_n(t)=g_{M(K_n)}(t)$, where $M(K_n)$ is the cycle matroid of
the complete graph $K_n$.
\begin{enumerate}
\renewcommand{\labelenumi}{\textup{(\roman{enumi})}}
\item The polynomials $g_n(t)$ satisfy the recurrence
\begin{equation}\label{eq:complete-panzer}
 \begin{aligned}
 g_n(t)={}&\bigl(n-2+(n-3)t\bigr)g_{n-1}(t)+t(1+t)g'_{n-1}(t)\\
           &+(1+t)(t-n+3)g_{n-2}(t)
 \end{aligned}
\end{equation}
for $n\ge5$, with initial values $g_3(t)=t$ and $g_4(t)=2t+2t^2+t^3$.
\item For $n\ge3$ and $1\le s\le n-1$, we have
\begin{equation}\label{eq:complete-g-explicit}
 [t^s]g_n(t)=\sum_{0\le k\le i\le n-2}(-1)^{n+k}
   \binom{n+k-2}{i+k}W(i,k)\binom{k}{s-n+1+i}.
\end{equation}
\end{enumerate}
\end{theorem}

When $n\ge3$, the connected matroid $M(K_n)$ has rank $n-1$ and has neither
loops nor coloops, so \eqref{eq:recovery} gives
\[
 g_{M(K_n)}(t)=t(-t)^{n-2}P_{M(K_n)}(-t^{-1},t).
\]
The restriction of $M(K_n)$ to any proper flat is a direct sum of cycle
matroids of smaller complete graphs. We use this decomposition to derive a
recurrence for $P_{M(K_n)}(q,u)$ on the partition lattice and prove
\cref{thm:complete}.

\subsubsection{The recurrence on the partition lattice}\label{subsubsec:partition-lattice}

Let $\Pi_n$ be the lattice of partitions of $[n]=\{1,\ldots,n\}$ ordered
by refinement, with greatest element $\hat 1=\{[n]\}$. The map sending
$\pi\in\Pi_n$ to the set of edges with both endpoints in the same block of
$\pi$ identifies $\Pi_n$ with $\mathcal L(M(K_n))$. The restriction of $M(K_n)$ to the flat of $\pi$ under this identification
is isomorphic to $\bigoplus_{B\in\pi}M(K_{|B|})$. Although the recursive formula on $\mathcal L(M(K_n))$ sums over all
partitions of $[n]$, we can express $P_{M(K_n)}(q,u)$ directly in terms of
$P_{M(K_{n-1})}(q,u)$ and $\partial_u P_{M(K_{n-1})}(q,u)$.

\begin{theorem}\label[theorem]{thm:complete-P}
We have $P_{M(K_1)}(q,u)=P_{M(K_2)}(q,u)=1$ and, for $n\ge3$,
\begin{equation}\label{eq:complete-rec}
 P_{M(K_n)}(q,u)=P_{M(K_{n-1})}(q,u)
   +q(1+u)\bigl(n-2+u\partial_u\bigr)P_{M(K_{n-1})}(q,u).
\end{equation}
\end{theorem}

\begin{proof}
Set $\widetilde P_1(q,u)=\widetilde P_2(q,u)=1$ and define
$\widetilde P_n(q,u)$ recursively from $\widetilde P_{n-1}(q,u)$ by
\eqref{eq:complete-rec} for $n\ge3$, so that
$\deg_q\widetilde P_n(q,u)\le n-2$ for all $n\ge2$. Write $w=w(q,u)$, and let $\nu_m=\binom{m}{2}-m+1$ denote the nullity of
$M(K_m)$ for $m\ge1$. We claim that
\begin{equation}\label{eq:complete-vanish}
 \sum_{\pi\in\Pi_n}\mu_{\Pi_n}(\pi,\hat 1)
       \prod_{B\in\pi}w^{-\nu_{|B|}}\widetilde P_{|B|}(q,u)
       =O(q^{n-1})\qquad(n\ge2).
\end{equation}
Once \eqref{eq:complete-vanish} is established, it follows by induction on
$n$ that $\widetilde P_n(q,u)=P_{M(K_n)}(q,u)$. Indeed, every block of
$\pi<\hat 1$ has size strictly less than $n$, so by the induction
hypothesis and \eqref{eq:direct-sum} the product
$\prod_{B\in\pi}\widetilde P_{|B|}(q,u)$ equals $P_{M(K_n)|F_\pi}(q,u)$ on
the flat $F_\pi$ corresponding to $\pi$. We multiply
\eqref{eq:complete-vanish} by $w^{\nu_n}$ and apply \cref{prop:full-flats}
to obtain \eqref{eq:general-vanishing} on $\mathcal L(M(K_n))$. The
polynomial $\widetilde P_n(q,u)$ appears with coefficient $1$ and has
degree at most $n-2$ in $q$, so $\widetilde P_n(q,u)=P_{M(K_n)}(q,u)$ by
the uniqueness in \cref{prop:existence}.

To prove \eqref{eq:complete-vanish}, we separate the factor $w^{-1}$
contributed by each pair of vertices in the same block. Set
$D_m(q,u)=w^{m-1}\widetilde P_m(q,u)$, so that
$w^{-\nu_m}\widetilde P_m(q,u)=w^{-\binom{m}{2}}D_m(q,u)$. Since
$q(1+u)(w-u\partial_u w)=w-1$, the recurrence for $\widetilde P_{m+1}(q,u)$
gives
\[
 D_{m+1}(q,u)=\bigl(1+m(w-1)\bigr)D_m(q,u)+qu(1+u)w\partial_u D_m(q,u)
 \qquad(m\ge1),
\]
where the equality for $m=1$ follows from $D_1(q,u)=1$ and $D_2(q,u)=w$.

We expand $D_m(q,u)$ as a sum over partitions of $[m]$, with one factor
$C_s(q,u)$ for each block of size $s$. Define $C_1(q,u)=1$ and
\[
 C_{s+1}(q,u)=s(w-1)C_s(q,u)+qu(1+u)w\partial_u C_s(q,u)\qquad(s\ge1).
\]
Both $w-1$ and $qu(1+u)w$ are divisible by $q$, so $C_s(q,u)=O(q^{s-1})$ by
induction. With $C_\sigma(q,u)=\prod_{B\in\sigma}C_{|B|}(q,u)$ for
$\sigma\in\Pi_m$, we claim that
\[
 D_m(q,u)=\sum_{\sigma\in\Pi_m}C_\sigma(q,u)\qquad(m\ge1).
\]
Equality holds for $m=1$. Every partition $\tau\in\Pi_{m+1}$ arises
from a unique partition $\sigma\in\Pi_m$ either by adding the singleton
block $\{m+1\}$ or by inserting $m+1$ into a block $B\in\sigma$ of size
$s$. In the first case $C_\tau(q,u)=C_\sigma(q,u)$, and in the second case
$C_\tau(q,u)$ is obtained from $C_\sigma(q,u)$ by replacing the factor
for $B$ with $C_{s+1}(q,u)$. By the product rule, the sum over all blocks $B\in\sigma$
equals
\[
 m(w-1)C_\sigma(q,u)+qu(1+u)w\partial_u C_\sigma(q,u),
\]
so $\sum_{\sigma\in\Pi_m}C_\sigma(q,u)$ satisfies the same recurrence as
$D_m(q,u)$.

It remains to sum over the pairs of vertices. We expand
$\prod_{B\in\pi}D_{|B|}(q,u)$ as a sum of $C_\sigma(q,u)$ over refinements
$\sigma\le\pi$. Each pair of vertices in the same block of $\pi$
contributes a factor $w^{-1}=1+(w^{-1}-1)$. Let $R$ be the set of pairs for
which we take the second summand. Given $\sigma\in\Pi_n$ and
$R\subseteq\binom{[n]}{2}$, let $\tau(\sigma,R)$ be the least partition
$\tau\ge\sigma$ in $\Pi_n$ such that both vertices of every pair in $R$
belong to the same block of $\tau$. A partition $\pi\in\Pi_n$ contributes to the term for $(\sigma,R)$ if and only
if $\pi\ge\tau(\sigma,R)$. Thus the
left-hand side of \eqref{eq:complete-vanish} equals
\[
 \sum_{\sigma\in\Pi_n} C_\sigma(q,u)
 \sum_{R\subseteq\binom{[n]}{2}}
 (w^{-1}-1)^{|R|}
 \sum_{\pi\ge\tau(\sigma,R)}\mu_{\Pi_n}(\pi,\hat 1).
\]
The inner sum $\sum_{\pi\ge\tau(\sigma,R)}\mu_{\Pi_n}(\pi,\hat 1)$ vanishes
unless $\tau(\sigma,R)=\hat 1$, where the inner sum equals $1$. When
$\tau(\sigma,R)=\hat 1$, the pairs in $R$ connect the $k=|\sigma|$ blocks
of $\sigma$, so $|R|\ge k-1$. Each remaining term is $O(q^{n-1})$ because $C_\sigma(q,u)=O(q^{n-k})$ and
$w^{-1}-1=O(q)$, which proves \eqref{eq:complete-vanish}.
\end{proof}

\subsubsection{Proof of Panzer's recurrence}\label{subsubsec:panzer-kn}

For $m\ge0$, set
\[
 H_m(x,u)=x^mP_{M(K_{m+2})}(x^{-1},u).
\]
Then $H_0(x,u)=1$, and $H_m(0,u)$ equals the coefficient of
$q^m$ in $P_{M(K_{m+2})}(q,u)$. We combine $(1+uq)^{-1}=\sum_{j\ge0}(-u)^jq^j$ with
\eqref{eq:Panzer-coefficients} to obtain
\[
 H_m(-u,u)=[q^m]\frac{P_{M(K_{m+2})}(q,u)}{1+uq}
           =\bar g_{M(K_{m+2})}^{<m+1}(1+u)\qquad(m\ge1),
\]
and in particular $g_{M(K_{m+2})}(t)=tH_m(-t,t)$ for $m\ge1$.

Define the differential operators $R_m=m+(1+u)\partial_u$ and
$L_m=x+m+uR_m$, so that \eqref{eq:complete-rec} takes the form
$H_m=L_m H_{m-1}$ for $m\ge1$. To differentiate $H_m(-t,t)$, we compute $\partial_x H_m$.

\begin{lemma}\label[lemma]{lem:kn-derivative}
For every integer $m\ge1$,
\begin{equation}\label{eq:kn-derivative}
 \partial_x H_m=R_mH_{m-1},
 \qquad H_m=(x+m)H_{m-1}+u\partial_x H_m.
\end{equation}
\end{lemma}

\begin{proof}
The operators $R_m$ and $L_m$ satisfy $R_m\circ L_m=L_{m+1}\circ R_m$ and
$\partial_x\circ L_m=\mathrm{id}+L_m\circ\partial_x$ by the product rule.
Since $H_1(x,u)=x+1+u$, we have $\partial_x H_1=1=R_1H_0$. For $m\ge2$, it
follows by induction on $m$ and $L_mR_{m-1}=R_{m-1}L_{m-1}$ that
\[
 \partial_x H_m
 =H_{m-1}+L_m R_{m-1}H_{m-2}
 =(1+R_{m-1})H_{m-1}
 =R_m H_{m-1}.
\]
We substitute $\partial_x H_m=R_m H_{m-1}$ into $H_m=L_m H_{m-1}$ to obtain
the second identity.
\end{proof}

\begin{proof}[Proof of \cref{thm:complete}\textup{(i)}]
Set $f_m(t)=H_m(-t,t)$ for $m\ge0$. It follows from the chain rule and the
second identity in \eqref{eq:kn-derivative} that
\[
 \begin{aligned}
 t(\partial_u H_{m-1})(-t,t)
   &=tf'_{m-1}(t)+t(\partial_x H_{m-1})(-t,t)\\
   &=tf'_{m-1}(t)+f_{m-1}(t)+(t-m+1)f_{m-2}(t)
 \end{aligned}
\]
for $m\ge2$.
We substitute this expression into $H_m=L_m H_{m-1}$ at $(x,u)=(-t,t)$ to obtain
\[
 f_m(t)=(m+1+mt)f_{m-1}(t)+t(1+t)f'_{m-1}(t)
        +(1+t)(t-m+1)f_{m-2}(t).
\]
Here $tf_i(t)=g_{M(K_{i+2})}(t)$ for $i\ge1$, whereas $f_0(t)=1$ and
$g_{M(K_2)}(t)=0$ because the single edge of $K_2$ is a coloop. For $m\ge3$, we multiply the recurrence by
$t$ and use $t^2f'_{m-1}(t)=tg'_{M(K_{m+1})}(t)-g_{M(K_{m+1})}(t)$
to obtain \eqref{eq:complete-panzer} with $n=m+2$. Finally, $H_1(x,u)=x+1+u$ gives $f_1(t)=1$, and at $m=2$ the recurrence for
$f_m(t)$ gives $f_2(t)=2+2t+t^2$, so $g_3(t)=t$ and
$g_4(t)=2t+2t^2+t^3$.
\end{proof}

\subsubsection{Ward numbers and the coefficient formula}\label{subsubsec:ward-numbers}

The coefficient of $q^i$ in $P_{M(K_{m+2})}(q,u)$ equals the coefficient of
$x^{m-i}$ in $H_m(x,u)$ for $0\le i\le m$, which is $1/(m-i)!$ times
$\partial_x^{m-i}H_m(x,u)$ evaluated at $x=0$. We iterate
\eqref{eq:kn-derivative} to express these derivatives in terms of the
leading coefficients
\[
 F_i(u)=[q^i]P_{M(K_{i+2})}(q,u)=H_i(0,u),
\]
which satisfy $F_0(u)=1$ from $P_{M(K_2)}(q,u)=1$ and
\begin{equation}\label{eq:ward-top}
 F_i(u)=(1+u)\bigl(iF_{i-1}(u)+uF'_{i-1}(u)\bigr)\qquad(i\ge1)
\end{equation}
by \eqref{eq:complete-rec}. Let $W_i(x)=\sum_{k=0}^i W(i,k)x^k$ denote the
Ward polynomials as in Elvey Price and Sokal~\cite{ElveyPriceSokal}. The
Ward numbers $W(i,k)$ satisfy
\[
 W(i,k)=kW(i-1,k)+(i+k-1)W(i-1,k-1)
\]
for $i\ge1$, with $W(0,0)=1$ and $W(i,k)=0$ unless $0\le k\le i$. For $1\le k\le i$, fix an element $v$ of an $(i+k)$-element set. If $v$ lies in
a block of size at least three, we delete $v$ to obtain one of $W(i-1,k)$
partitions, with $k$ choices for the block into which $v$ is inserted. Otherwise $v$ belongs to a block of size two, with
$i+k-1$ choices for the other element of the pair and $W(i-1,k-1)$
partitions of the remaining elements. We multiply this recurrence by $x^k$ and sum over $k$ to get
$W_i(x)=ixW_{i-1}(x)+x(1+x)W'_{i-1}(x)$ for $i\ge1$. From
$F_0(u)=W_0(-1-u)=1$ and \eqref{eq:ward-top}, it follows by induction on
$i$ that $F_i(u)=(-1)^iW_i(-1-u)$ for $i\ge0$.

\begin{corollary}\label[corollary]{cor:complete-Ward}
For all integers $0\le k\le i\le m$, we have
\begin{equation}\label{eq:complete-Ward}
 [q^iz^k]P_{M(K_{m+2})}(q,z-1)=(-1)^{i-k}\binom{m+k}{i+k}W(i,k).
\end{equation}
\end{corollary}

\begin{proof}
To extract the coefficient of $x^{m-i}$ in $H_m(x,u)$, we apply
\eqref{eq:kn-derivative} repeatedly and obtain
\begin{equation}\label{eq:ward-rolle}
 [q^i]P_{M(K_{m+2})}(q,u)
 =\frac{R_m\cdots R_{i+1}}{(m-i)!}F_i(u)
 =\frac{(1+u)^{-i}}{(m-i)!}\left(\frac{d}{du}\right)^{m-i}\!
       \bigl((1+u)^m F_i(u)\bigr).
\end{equation}
Both operators on the right-hand side of \eqref{eq:ward-rolle} multiply
$(1+u)^k$ by $\binom{m+k}{i+k}$, so the derivative in the last expression is
divisible by $(1+u)^i$. The polynomial $F_i(z-1)$
equals $(-1)^iW_i(-z)$, which gives \eqref{eq:complete-Ward} at $u=z-1$.
\end{proof}

\begin{proof}[Proof of \cref{thm:complete}\textup{(ii)}]
Set $m=n-2$ and $z=1+t$ in \eqref{eq:complete-Ward}, so that
$g_{M(K_n)}(t)=t(-t)^{n-2}P_{M(K_n)}(-t^{-1},t)$ expands as
\[
 \sum_{0\le k\le i\le n-2}(-1)^{n+k}
 \binom{n+k-2}{i+k}W(i,k)t^{n-1-i}(1+t)^k.
\]
The coefficient of $t^s$ in $t^{n-1-i}(1+t)^k$ equals
$\binom{k}{s-n+1+i}$, which vanishes unless $0\le s-n+1+i\le k$, and we sum
over $i$ and $k$ to obtain \eqref{eq:complete-g-explicit}.
\end{proof}

From \eqref{eq:complete-Ward} at $k=1$, we obtain the coefficient
$N_1(M)$ of \cref{subsec:speyer} for $M=M(K_n)$ with $n\ge3$. By \eqref{eq:recovery}, we
have
\[
 \frac{g_M(z-1)}{z-1}=(1-z)^{n-2}P_M\bigl((1-z)^{-1},z-1\bigr).
\]
Hence the coefficient of $z$ on the right-hand side is
\[
 N_1(M)=-(n-2)+\sum_{i=1}^{n-2}(-1)^{i-1}\binom{n-1}{i+1}=0
\]
by \eqref{eq:complete-Ward}, since $P_M(q,-1)=1$ and $W(i,1)=1$ for
$i\ge1$.

\section*{Declaration of Generative AI}

In the preparation of this work, the authors used generative artificial
intelligence tools to assist with the development of proofs, algebraic
calculations, scripts for computation and verification, and editing of the
manuscript. The authors have verified the mathematical arguments and
computations and take full responsibility for the content of this paper.

\end{document}